\documentclass[12pt]{article}

\usepackage[english]{babel}
\usepackage{subfiles}

\usepackage[letterpaper,top=3cm,bottom=3cm,left=3cm,right=3cm,marginparwidth=1.75cm]{geometry}

\usepackage{tocloft}
\usepackage[T1]{fontenc}
\usepackage{newtxtext}
\usepackage{amsmath,amsthm}
\usepackage{newtxmath}
\usepackage{microtype}

\usepackage{titlesec}
\titleformat{\section}
  {\normalfont\large\bfseries}
  {\thesection}{0.8em}{}
\titlespacing*{\section}
  {0pt}{2.5ex plus 1ex minus .2ex}{1.2ex}
\titleformat{\subsection}
  {\normalfont\normalsize\bfseries}
  {\thesubsection}{0.8em}{}
\titlespacing*{\subsection}
  {0pt}{1.5ex plus .5ex minus .2ex}{0.6ex}
\usepackage{bbm}
\usepackage{array}
\usepackage{enumerate}
\usepackage{mathtools}
\usepackage{graphicx}
\usepackage{blindtext}
\usepackage[colorlinks=true, allcolors=blue,hypertexnames=false]{hyperref}
\usepackage{cancel}

\newtheorem{theorem}{Theorem}[section]
\newtheorem{definition}[theorem]{Definition}
\newtheorem{lemma}[theorem]{Lemma}
\newtheorem{proposition}[theorem]{Proposition}

\newtheorem{remark}[theorem]{Remark}
\newtheorem{corollary}[theorem]{Corollary}

\makeatletter
\newcommand{\labeltext}[3][]{%
    \@bsphack%
    \csname phantomsection\endcsname% in case hyperref is used
    \def\tst{#1}%
    \def\labelmarkup{\emph}% How to markup the label itself
    \def\refmarkup{}%
    \ifx\tst\empty\def\@currentlabel{\refmarkup{#2}}{\label{#3}}%
    \else\def\@currentlabel{\refmarkup{#1}}{\label{#3}}\fi%
    \@esphack%
    \labelmarkup{#2}% visible printed text.
}
\makeatother

\DeclareMathOperator{\Law}{Law}
\DeclareMathOperator{\Var}{Var}
\DeclareMathOperator{\Lip}{Lip}

\numberwithin{equation}{section}

\begin{document}
\begin{titlepage}

\enlargethispage{8mm}

\renewcommand{\thefootnote}{\fnsymbol{footnote}}

% Title and author
\begin{center}
    {\Large\bfseries
    Weak uniqueness for singular SDEs driven by
    additive fractional noise: the range $H>1/2$ and
    the time-inhomogeneous setting
    \par}

    \vspace{4mm}

    {\large
    Yvain Lagelouze\footnotemark[1]
    \par}
    {\normalsize
    \today
    \par}
\end{center}

% Author affiliation
\footnotetext[1]{Université Paris-Saclay, CentraleSupélec,
MICS, CNRS FRA-3487. Email: yvain.lagelouze@laposte.net.}

\noindent\rule{\textwidth}{0.4pt}

% Abstract
{\small
\noindent\textbf{Abstract.}
We consider the multidimensional singular stochastic
differential equation (SDE) driven by additive fractional noise
\[
dX_t=b_t(X_t)\,dt+dB_t^H,\qquad X_0=x,
\]
where $B^H$ is a fractional Brownian motion with Hurst
parameter $H\in(0,1)$ and
$b\in L^q([0,T];\mathcal{C}^\alpha(\mathbb{R}^d))$
is a time-inhomogeneous drift, possibly of negative spatial
regularity $\alpha$.
In the time-homogeneous setting, Butkovsky and Mytnik
established weak uniqueness for $H<1/2$ under the condition
$\alpha>1/2-1/(2H)$ using stochastic sewing and a
control-and-reimburse strategy.
First, we show that a direct extension of their method to the
range $H\in(1/2,1)$ does not reach the weak existence threshold
in the time-homogeneous setting.
We modify this approach by introducing a fractional push term
in the coupling equation, adapted to the Cameron--Martin
regularity of fractional Brownian motion, thereby establishing
weak uniqueness under the condition $\alpha>1-3/(4H)$
for $H\in(1/2,3/4)$.
Second, we extend their weak uniqueness result for
$H\in(0,1/2)$ to time-inhomogeneous drifts, thereby establishing
weak well-posedness in the weak existence regime previously
identified by Galeati and Gerencsér, namely
$\alpha>\max\{1/2-1/(2H),1-1/(Hq')\}$,
where $q'$ denotes the Hölder conjugate of $q$.
\par}

\noindent\rule{\textwidth}{0.4pt}

% Table of contents
{\footnotesize
% Uncomment the following line to display only sections
% if the table of contents is too long.
% \value{tocdepth}=1\relax
\tableofcontents
}
\thispagestyle{empty}
\end{titlepage}

\section{Introduction}

\subsection{Main results}

In this paper, we extend Butkovsky-Mytnik's results on weak uniqueness of singular SDEs driven by additive fractional Brownian motion (fBM) noise to more general settings. More particularly, let us introduce the following SDE with very irregular, possibly distribution-valued drift
\begin{equation} \label{singularSDE} \tag{$aSDE(x;b)$}
    \begin{split}
        dX_t & = b(X_t)dt + dB^H_t \qquad \forall t \in [0,T], \\
        X_0 & = x,
    \end{split}
\end{equation}
where $x \in \mathbb{R}^d$ is the initial condition, $T > 0$ the time length and $b$ a possibly irregular drift. In this paper, it typically lies in the Hölder-Besov space $\mathcal{C}^{\alpha} := \mathcal{B}_{\infty,\infty}^{\alpha}$ with regularity parameter $\alpha \in \mathbb{R}$. This autonomous equation is referred to as $aSDE(x;b)$. We study similarly the following time-inhomogeneous equation:
\begin{equation} \label{singularSDEtimeInhomo} \tag{$SDE(x;b)$}
    \begin{split}
        dX_t & = b_t(X_t)dt + dB^H_t, \qquad \forall t \in [0,T] \\
        X_0 & = x 
    \end{split}
\end{equation}
where $b$ can depend on time. In this paper, it typically lies in the mixed space $L_t^q \mathcal{C}^{\alpha}_x := L^q([0,T],\mathcal{C}^{\alpha}(\mathbb{R}^d))$, with an additional time-integrability order $q \in (1,\infty]$. This equation is referred to as $SDE(x;b)$. 

Butkovsky and Mytnik showed \cite{butkovskyMytnik} that weak uniqueness holds for equation \ref{singularSDE} in a certain regularity class for any Hurst parameter $H \in \left(0,1/2 \right)$. We establish the following extension of that result.

\begin{theorem}
    \begin{itemize}
        \item In the range $H \in (1/2,3/4)$, weak uniqueness holds for the autonomous equation \ref{singularSDE} in a certain regularity class under the condition
        \begin{equation} \label{introHBIGThreshold}
            \alpha > 1 - \frac{3}{4H}, \qquad \text{for} \quad H \in \left(\frac{1}{2}, \frac{3}{4} \right)
        \end{equation}
        \item In the range $H \in (0,1/2)$, weak uniqueness holds for the time-inhomogeneous equation \ref{singularSDEtimeInhomo} in a certain regularity class under Galeati-Gerencsér's weak existence condition
        \begin{equation}
            \alpha > \frac{1}{2}-\frac{1}{2H}, \qquad
            \alpha > 1 - \frac{1}{Hq'}, \qquad \frac{1}{q'} + \frac{1}{q}=1, \qquad q \in (1,\infty].  \label{GaleatiGerencserWeakThreshold}
        \end{equation}
    \end{itemize}
\end{theorem}

We prove both results by extending the strategy of Butkovsky and Mytnik. For the first result, we change in the coupling equation their classical push term into a fractional one in order to provide the needed Cameron-Martin regularity in the Girsanov step. The resolvent formula involves a Mittag-Leffler kernel whose scaling factor is lower than the typical exponential kernel. The resulting threshold $1-3/(4H)$ is an intermediate threshold between the strong threshold and the $H \in (0,1/2)$ weak threshold. For the second result, we add an integration step and handle $L_t^{p_H}L^m_\omega$ norms with $p_H = \frac{1}{1-H}$ instead of $\mathcal{C}_t^0L^m_{\omega}$ norms. We develop appropriate estimates for controls in order to take into account the time-dependency of the drift. \\

\textbf{Acknowledgement.} I gratefully acknowledge the financial support of the Fondation Mathématique Jacques Hadamard for my doctoral research. Moreover, I sincerely thank my thesis supervisors, Paul Gassiat and Alexandre Richard, for closely following my work, sharing their mathematical expertise and helping me identify promising directions throughout this research. I am also grateful for their advice and support in preparing this paper for publication.

\textbf{AI declaration.} Some of the mathematical ideas developed in the present paper emerged from discussions with a generative artificial intelligence tool, primarily in June and July 2026. The overall mathematical strategy, the construction of the proofs and the writing of the paper were carried out by the author.

\subsection{State of the art}

In this subsection, we recall the known results on equations \ref{singularSDE} and \ref{singularSDEtimeInhomo}. Throughout the paper, unless otherwise specified, positive constants denoted by \(C\) or \(c\), possibly with subscripts, may vary from line to line. All filtered probability spaces are assumed to satisfy the usual conditions, namely completeness and right-continuity of the filtration. 

Let us first mention that \ref{singularSDE} is well-defined when $\alpha > 0$ since the drift is integrable, however, for $\alpha < 0$, it can be a Schwartz distribution, so $b(X_t)$ has no pointwise meaning. A standard definition is approximation based. First let us introduce a weak notion of convergence in Besov spaces in the time-homogeneous setting.
\begin{definition}[Convergence in $\mathcal{C}^{\beta-}$] \label{TimeHomoconvergenceCBeta-}
    Let $\beta \in \mathbb{R}$. We say that a sequence of functions $(f^n)_{n \in \mathbb{Z}_+}$ in $\mathcal{C}^{\beta}$ converges to a function $f$ in $\mathcal{C}^{\beta-}$ if 
    \begin{itemize}
        \item $\sup_n \| f^n\|_{ \mathcal{C}^\beta} < \infty$,
        \item for any $\beta' < \beta$, we have $\| f^n-f\|_{\mathcal{C}^{\beta'}} \longrightarrow 0$ as $n \longrightarrow \infty$.
    \end{itemize}
\end{definition}

In the time-inhomogeneous setting, the definition is analogous.
\begin{definition}[Convergence in $L_t^q\mathcal{C}_x^{\beta-}$] \label{convergenceCBeta-}
    Let $\beta \in \mathbb{R}$. We say that a sequence of functions $f^n : [0,T] \longrightarrow \mathcal{C}^{\beta}$, $n \in \mathbb{Z}_+$, converges to a function $f$ in $L_t^q\mathcal{C}_x^{\beta-}$ if 

    \begin{itemize}
        \item $\sup_n \| f^n\|_{L_t^q \mathcal{C}^\beta_x} < \infty$,
        \item for any $\beta' < \beta$, we have $\| f^n-f\|_{L_t^q\mathcal{C}_x^{\beta'}} \longrightarrow 0$ as $n \longrightarrow \infty$.
    \end{itemize}
\end{definition}

We say that $B^H$ is an $\mathbb F$-fractional Brownian motion if it admits a Volterra representation with respect to an $\mathbb F$-Brownian motion $W$
\begin{equation*}
    B^H_t = \int_0^{t} K_H(t,s)dW_s.
\end{equation*}

\begin{definition} [Solution of the SDE] \label{definitionSolutionSDE}
    Let $b \in \mathcal{C}^\alpha$ be a drift of regularity $\alpha \in \mathbb{R}$. A $\mathbb{R}^d$-valued continuous process $(X_t)_{t \in [0,T]}$ is said to be solution to \ref{singularSDE} with initial condition $x \in \mathbb{R}^d$ when there exists a $\mathbb{R}^d$-valued continuous process $(\psi_t)_{t \in [0,T]}$ such that
    \begin{enumerate}
        \item[(i)] \begin{equation}
            X_t = x + \psi_t + B_t^H, \quad t \in [0,T], \quad a.s
        \end{equation}
        \item[(ii)] for any sequence $(b^n)_{n \in \mathbb{Z}_+}$ of smooth functions in $\mathcal{C}^\infty(\mathbb{R}^d, \mathbb{R}^d)$ that converges to $b$ in $\mathcal{C}^{\alpha-}$ in the sense of Definition \ref{TimeHomoconvergenceCBeta-}, we have :
        \begin{equation}
            \lim_{n \to \infty} \sup_{t \in [0,T]} 
            \left| \int_0^t b^n(X_r)\, dr - \psi_t \right| = 0
            \quad \text{in probability}.
        \end{equation}
    \end{enumerate}
    A similar definition is set for \ref{singularSDEtimeInhomo} in the case of a time-inhomogeneous drift $b \in L_t^q \mathcal{C}^{\alpha}_x$, replacing the space $\mathcal{C}^{\infty}$ by the space $L_t^q \mathcal{C}^{\infty}_x$ and convergence in $\mathcal{C}^{\alpha-}$ by convergence in $L_t^q \mathcal{C}_x^{\alpha-}$.
\end{definition}

As well as in the study of SDEs driven by a standard Brownian motion, we distinguish different notions of existence and uniqueness.

\begin{definition} [Weak and strong solutions]
    The couple $(X, B^{H})$ is said to be a weak solution to \ref{singularSDEtimeInhomo} on the filtered probability space $(\Omega, \mathcal{F}, \mathbb{P}, \mathbb{F} = (\mathcal{F}_{t})_{t \in [0,T]})$ if
    \begin{itemize}
        \item $B^{H}$ is a $\mathbb{F}$-fractional Brownian motion
        \item $X$ is adapted with respect to $\mathbb{F}$
        \item $X$ is solution to \ref{singularSDEtimeInhomo} (in the sense of Definition \ref{definitionSolutionSDE})
    \end{itemize}
    This solution is said to be strong when additionally $X$ is $\mathbb{F}^{B^{H}}$-adapted. We say that weak (resp. strong) existence holds whenever there exists a weak (resp. strong) solution to the equation.
\end{definition}

Notice that the notion of weak existence allows the filtered probability space and the fBM to be part of the unknown while a strong solution means that $X$ is adapted with respect to the natural filtration of the prescribed fBM. A strong solution is therefore obviously a weak solution and strong existence implies weak existence.

While only two notions of existence are classically studied, three distinct notions of uniqueness are relevant.
\begin{definition} [Weak uniqueness / uniqueness in law]
    We say that weak uniqueness holds for \ref{singularSDEtimeInhomo} when for any weak solutions $(X,B^{H})$ and $(\overline{X},\overline{B^{H}})$ (not necessarily defined on the same probability space), $X$ and $\overline{X}$ have the same law on the path space $\mathcal{C}([0,T],\mathbb{R}^d)$.
\end{definition}
\begin{definition} [Pathwise / strong uniqueness]
    We say that pathwise / strong uniqueness holds for \ref{singularSDEtimeInhomo} when for any weak solutions $(X,B^{H})$ and $(\overline{X},B^{H})$ with the same noise $B^{H}$ (with possibly different filtrations), $X$ and $\overline{X}$ have equal path almost surely:
    \begin{equation*}
        \mathbb{P}(\forall t \in [0,T], \quad X_{t} = \overline{X}_{t}) = 1.
    \end{equation*}
\end{definition}

Strong well-posedness for \ref{singularSDEtimeInhomo} is historically established in the Brownian setting with bounded measurable drift \cite{Zvonkin}, \cite{Veretennikov}. Another more deterministic notion of uniqueness, \textit{path-by-path uniqueness}, is later introduced in \cite{Davie2007} and expanded in \cite{catellierGubinelli2016} for fractional noise. In particular, that type of uniqueness implies pathwise uniqueness. Catellier and Gubinelli show \cite{catellierGubinelli2016} that strong existence and path-by-path uniqueness hold for the autonomous fBM noise equation \ref{singularSDE} in arbitrary dimension under the condition
\begin{equation} \label{CGThreshold}
    \alpha > 1 - \frac{1}{2H}
\end{equation}
Then, using Khoa Lê's stochastic sewing lemma \cite{LeStocSewingLemma}, Galeati and Gerencsér extended Catellier-Gubinelli's findings to the time-inhomogeneous setting. They proved \cite[Theorems 5.5 and 5.6]{GaleatiGerencser_2025} that strong existence and path-by-path uniqueness hold for \ref{singularSDEtimeInhomo} in arbitrary dimension under the condition
\begin{equation} \label{GaleatiGerencserStrongThreshold}
    \alpha > 1 - \frac{1}{Hq'}, \qquad \frac{1}{q} + \frac{1}{q'}=1, \qquad q \in (1,2]
\end{equation}
and that weak existence holds under the weaker condition (\ref{GaleatiGerencserWeakThreshold}). Martingale cancellation provides a $1/2$ threshold gain. Butkovsky and Mytnik then completed the study of \ref{singularSDE} by stating and proving weak uniqueness \cite[Theorem 2.9]{butkovskyMytnik}. For $H \in (0,1/2)$ and under the condition
\begin{equation} \label{sectionHBIGIntroWeakThreshold}
    \alpha > \frac{1}{2}-\frac{1}{2H},
\end{equation}
weak uniqueness holds for the autonomous equation \ref{singularSDE} for solutions in the class $\mathcal{V} \left(\frac{1+H}{2}\right)$ as defined by Definition \ref{DefClass}. The proof hinges on a generalised coupling approach with a \textit{control-and-reimburse} strategy \cite{kulikScheutzowGeneralisedCoupling2020} and stochastic-sewing estimates. 

Alongside those general well-posedness results, several works have focused on specific examples of singular drifts, like power-law drifts \cite{GM26, ButkovskyLeMytnik2023}. A further motivation for considering drifts of negative Besov regularity comes from equations with measure-valued coefficients, including the particular case $b=\delta_0$, which leads to the notion of skew fractional Brownian motion. Such equations were investigated by Anzeletti, Richard and Tanré \cite{ART23} and subsequently by Butkovsky, Lê and Mytnik \cite{ButkovskyLeMytnik2023}, who established strong well-posedness for nonnegative finite measures in dimension one when $H<(\sqrt{13}-3)/2$. These examples highlight the relevance of developing a solution theory beyond the framework of classical measurable drift coefficients.

More recently, Butkovsky, Lê and Matsuda \cite[Theorem 2.1]{BLM26} established strong existence
and path-by-path uniqueness for \ref{singularSDEtimeInhomo} with $H \in (0,1/2)$ and $b \in L^q([0,T], L^p(\mathbb{R}^d))$ with $p,q \in [1,\infty]$, under the condition
\begin{equation*}
    \frac{Hd}{p} + \frac{1}{q} < 1-H
\end{equation*}
and additional integrability requirements for the Girsanov estimate.

In a very recent preprint released after the completion of the initial draft of the present paper, Butkovsky, Ling and Lucertini \cite{BLL2026} established weak well-posedness for the autonomous equation \ref{singularSDE} with bounded measurable drift in the range $H \in (\frac{1}{2}, \frac{1+\sqrt{5}}{4})$ and obtained quantitative weak convergence rates for the Euler–Maruyama scheme. Both their work and the present paper independently identify the additional temporal regularity required by Girsanov’s theorem when $H > 1/2$ as a central difficulty in extending the approach of Butkovsky and Mytnik.  While \cite{BLL2026} retain the ordinary push term and refine the stochastic-sewing estimates to overcome this difficulty, our approach uses a fractional push term adapted to the Cameron–Martin regularity of fractional Brownian motion. Our approach provides a complementary contribution by establishing weak uniqueness for genuinely distributional drifts of negative Besov regularity, thereby going beyond the framework of bounded measurable coefficients considered in their work. Interestingly, despite retaining the classical push term, \cite[Remark 4.14]{BLL2026} identify $H = 3/4$ as a critical value when relying on a less refined stochastic-sewing estimate. This coincides with the upper bound on the Hurst parameter in our weak uniqueness regime for distributional drifts. This observation raises the question of whether the introduction of a fractional push term alone yields a genuine improvement in the admissible spatial regularity threshold over the classical push term. A possible direction for further investigation would be to combine our fractional push term with the refined stochastic-sewing estimates developed in \cite{BLL2026}, suitably extended to the distributional setting, in order to further enlarge the weak uniqueness regime.

\section{Overview of the main results}

\subsection{Statement of the main results}

\paragraph{The $H > 1/2$ case.}

The first result of this paper is the establishment of a new weak uniqueness regime in the range $H \in (1/2,3/4)$ for the autonomous equation \ref{singularSDE}. The corresponding threshold lies between Butkovsky-Mytnik's threshold (\ref{sectionHBIGIntroWeakThreshold}) and Catellier-Gubinelli's threshold (\ref{CGThreshold}).

Following \cite{butkovskyMytnik}, and in the spirit of earlier works on singular stochastic differential equations such as \cite{ART23}, we restrict our analysis to solutions whose drift component satisfies typical Hölder regularity.
\begin{definition} \label{DefClass}
    Let $\kappa \in [0,1]$. We say that a solution $(X,B^H)$ to \ref{singularSDE} belongs to the class $\mathcal{V}(\kappa)$ if for any $m \ge 2$ we have for $\varphi := X-B^H$
    $$\sup_{0 \le s < t \le T} \frac{\| \varphi_t - \varphi_s \|_{L_m(\Omega)}}{|t-s|^{\kappa}} < \infty.$$
\end{definition}

Then the theorem is stated as follows.
\begin{theorem} \label{HBIGFracPushTheorem}
    Let $\alpha \in \mathbb{R}$, $x \in \mathbb{R}^d$, $b \in \mathcal{C}^{\alpha}$, $H \in \left(\frac{1}{2},\frac{3}{4}\right)$. Assume the following condition 

    \begin{equation} \label{HBIGfractionalPushConditionAlpha}
        \alpha > 1 - \frac{3}{4H}, \qquad H \in \left(\frac{1}{2}, \frac{3}{4} \right)
    \end{equation}
    Then, with the convention $\mathcal{V}(1+\alpha H) = \bigcap_{0 < \kappa < 1} \mathcal{V}(\kappa)$ for $\alpha \ge 0$,
    \begin{itemize}
        \item equation \ref{singularSDE} has a unique weak solution in the class $\mathcal{V}(1 + \alpha H)$
        \item let $(b_n)_{ n \in \mathbb{Z}_+}$ be a sequence of $\mathcal{C}^{\infty}(\mathbb{R}^d,\mathbb{R}^d)$ functions converging to $b$ in $\mathcal{C}^{\alpha-}$ as $n \longrightarrow \infty$. Assume that the sequence $(x_n)_{n \in \mathbb{Z}_+}$, where $x_n \in \mathbb{R}^d$, converges to $x$ as $n \longrightarrow \infty$. Let $X_n$ be a strong solution to $aSDE(x_n,b_n)$. Then the sequence $(X_n,B^H)$ weakly converges in $\mathcal{C}([0,T],\mathbb{R}^{2d})$ and its limit is a unique weak solution to \ref{singularSDE} in the class $\mathcal{V}(1 + \alpha H)$.
    \end{itemize}
\end{theorem}

Intuitively, since Galeati-Gerencsér's weak existence regime is exactly (\ref{sectionHBIGIntroWeakThreshold}) in the time-homogeneous $H \in (1/2,1)$ setting, we would think that this latter regime is also a weak uniqueness regime. Moreover, as explained by Gerencsér in \cite[Remark 2.5]{Gerencser2020}, one expects heuristically the drift component to be more regular than the noise component, suggesting the condition $1 + \alpha H > H$ or equivalently $\alpha > 1 - \frac{1}{H}$. To coincide with the latter threshold for $H=1$ and with Butkovsky-Mytnik's threshold for $H=1/2$, a natural threshold for weak uniqueness in the range $H\in (1/2,1)$ is exactly given by (\ref{sectionHBIGIntroWeakThreshold}). As discussed above, that threshold is not reached because of the additional $H-1/2$ Girsanov cost in the range $H > 1/2$ compared to the range $H < 1/2$. The intermediate threshold (\ref{HBIGfractionalPushConditionAlpha}) comes up when considering a fractional push term in the coupling equation in order to integrate the needed Hölder regularity to the push term, while enforcing a $1/(H+1/2)$ damping factor in the exponents over $\lambda^{-1}$.

\paragraph{The $H < 1/2$ time-inhomogeneous setting.}

The second result of this paper is the establishment of weak uniqueness for \ref{singularSDEtimeInhomo} where $b \in L^q_t \mathcal{C}^{\alpha}_x$ in the rough range $H \in (0,1/2)$ under the exact Galeati-Gerencsér's weak existence regime. That provides a genuine weak well-posedness regime for \ref{singularSDEtimeInhomo} in the time-inhomogeneous $H \in (0,1/2)$ setting. Before stating the theorem, we extend Butkovsky and Mytnik's class of solutions to the time-inhomogeneous setting by incorporating the local time-integrability of the drift into the Hölder seminorm. The resulting class reflects the natural temporal regularity of the drift component of solutions.
\begin{definition} \label{timeInhoDefClass}
    Let $\kappa \in [0,1]$, $\beta \in \mathbb{R}$ and $1 < q < \infty$. We say that a solution $(X,B^H)$ to \ref{singularSDEtimeInhomo} belongs to the class $\mathcal{V}(b, \beta,\kappa,q)$ if for any $m \ge 2$ we have, denoting $\varphi := X-B^H$ that
    $$\sup_{0 \le s <t \le T} \frac{\| \varphi_t - \varphi_s \|_{L_m(\Omega)}}{|t-s|^{\kappa} \left( \int_s^t \| b_r\|_{\mathcal{C}^{\beta}}^qdr \right)^{1/q}} < \infty.$$
\end{definition}

\begin{theorem} \label{theorem2.9}
    Let $\alpha \in \mathbb{R}$, $q \in (1,\infty]$, $x \in \mathbb{R}^d$, $b \in L_t^q \mathcal{C}_x^\alpha$, $H \in (0, \frac{1}{2}].$
    Assume the conditions of the weak existence regime  (\ref{GaleatiGerencserWeakThreshold}). Introduce the class regularity parameter
    \begin{equation} \label{timeInhoDefinitionTau}
        \tau(H,q) = \begin{cases}
            \frac{1+H}{2}-\frac{1}{q} \qquad \text{if} \quad q > \frac{2}{1-H} \\
            \min \left(H,1-\frac{1}{q} \right) \qquad \text{if} \quad q \le \frac{2}{1-H}
        \end{cases}
    \end{equation}
    Then
    \begin{enumerate}[(i)]
        \item equation \ref{singularSDEtimeInhomo} has a unique weak solution in the class $\mathcal{V}(b, \alpha, \tau(H,q),q)$;
        \item let $(b_n)_{n \in \mathbb{Z}_+}$ be a sequence of $L^{q}([0,T], \mathcal{C}^{\infty})$ functions converging to $b$ in $L_t^q \mathcal{C}_x^{\alpha-}$ (in the sense of Definition \ref{convergenceCBeta-}) as $n \longrightarrow \infty$. Assume that the sequence $(x_n)_{n \in \mathbb{Z}_+}$, where $x_n \in \mathbb{R}^d$, converges to $x$ as $n \longrightarrow \infty$. Let $X_n$ be a strong solution to $SDE(x_n;b_n)$. Then the sequence $(X_n,B^H)$ weakly converges in $\mathcal{C}([0,T], \mathbb{R}^{2d})$ and its limit is a unique weak solution to \ref{singularSDEtimeInhomo} in the class $\mathcal{V}(b, \alpha, \tau(H,q),q)$.
    \end{enumerate}
\end{theorem}

\subsection{Overview of the proofs}

Let us first introduce relevant notations. Take $T=1$ to simplify without loss of generality. Denote $W_{\| \cdot \|_{\infty} \wedge 1}$ the Wasserstein distance associated to the $\| \cdot \|_{\infty} \wedge 1$ metric in $\mathcal{C}([0,1],\mathbb{R}^{2d})$:
\begin{equation}
    W_{\|\cdot\|_{\infty} \wedge 1}(\mu,\nu) := \inf_{Z \sim \mu, \widetilde{Z} \sim \nu}\mathbb{E}[\|Z-\widetilde{Z}\|_{\infty} \wedge 1]
\end{equation}
where $\mu, \nu$ are probability measures on $\mathcal{C}([0,1],\mathbb{R}^{2d})$. It is well-known that weak convergence of measures is equivalent to convergence in $W_{\| \cdot \|_{\infty} \wedge 1}$. Now let us recall Butkovsky-Mytnik's proof strategy. Let $(X,B^H)$ be a weak solution to \ref{singularSDEtimeInhomo} in the right regularity class and $(Y,B^H)$ a strong solution to $SDE(y;g)$ defined on the same space with $g$ regular. By definition we have
\begin{equation*}
    \begin{split}
        X_t & = x + \int_0^t b(X_r)dr + B^H_t, \\
        Y_t & = y + \int_0^t g(Y_r)dr + B^H_t.
    \end{split}
\end{equation*}
Their method consists in introducing the process $\widetilde{Y}$ solving the coupling equation
\begin{equation*}
    \widetilde{Y}_t = y + \int_0^t g(\widetilde{Y}_r)dr + \lambda \int_0^t (X_r-\widetilde{Y}_r)dr + B^H_t,
\end{equation*}
for $\lambda \ge 1$. This equation contains an added push term $\lambda \int_0^t (X_r-\widetilde{Y}_r)dr$ which pulls $\widetilde{Y}$ towards $X$ in trajectory while not deviating too much in law from $Y$. By the triangle inequality, they establish the bound
\begin{equation} 
    \begin{split}
        W_{\|\cdot \|_{\infty}\wedge 1}(\Law_{\mathbb{P}}(X,B^H),\Law_{\mathbb{P}}(Y,B^H))& \le \Big\| \sup_{t \in [0,1]} |X_t-\widetilde{Y}_t| \Big\|_{L_m(\Omega)} + \Big \| \sup_{t \in [0,1]} |B_t-\widetilde{B}_t|\Big\|_{L_m(\Omega)} \\
        & \qquad + d_{TV}(\Law_{\mathbb{P}}(Y,B^H),\Law_{\mathbb{P}}(\widetilde{Y},\widetilde{B}^H)),
    \end{split}
\end{equation}
where $\widetilde{B}^H = B^H + \lambda \int_0^{\cdot}(X_r-\widetilde{Y}_r)dr$ is a shifted fBM under a change of probability measure. The distance in total variation between $(Y,B^H)$ and $(\widetilde{Y},\widetilde{B}^H)$ is estimated by Girsanov's theorem:
\begin{equation} \label{BMdTVGirsanov}
    d_{TV}(\Law_{\mathbb{P}}(Y,B^H),\Law_{\mathbb{P}}(\widetilde{Y},\widetilde{B}^H)) \le C \lambda \Bigg \| \Big \| K_H^{-1} \int_0^{\cdot}(X-\widetilde{Y}) \Big \|_{L^2(0,1)} \Bigg \|_{L_m(\Omega)},
\end{equation}
giving in their case
\begin{equation} \label{overviewWassersteinTmInho}
      W_{\|\cdot \|_{\infty}\wedge 1}(\Law_{\mathbb{P}}(X,B^H),\Law_{\mathbb{P}}(Y,B^H)) \le C \lambda \Big\| \sup_{t \in [0,1]} |X_t-\widetilde{Y}_t|\Big \|_{L_m(\Omega)}.
\end{equation}
They notice the following resolvent formula
\begin{equation*}
    \begin{split}
        & \forall t \in [0,1], \quad d(X - \widetilde{Y})_t = - \lambda (X_t - \widetilde{Y}_t) dt  + (b(X_t)-g(\widetilde{Y}_t))dt \\
        & \qquad \qquad \qquad \implies \forall 0 \le s \le t \le 1, \quad  X_t - \widetilde{Y}_t = e^{-\lambda(t-s)} (X_s - \widetilde{Y}_s) + \int_s^t e^{-\lambda (t-r)} (b(X_r)-g(\widetilde{Y}_r))dr,
    \end{split}
\end{equation*}
so that
\begin{equation} \label{BMexpEstimate}
    \begin{split}
        & \|(X_t - \widetilde{Y}_t) - (X_s - \widetilde{Y}_s)\|_{L_m(\Omega)} \le \left \lVert \int_s^t e^{-\lambda (t-r)} (g(X_r)-g(\widetilde{Y}_r))dr \right \rVert_{L_m(\Omega)}\\
        & \qquad \qquad \qquad \qquad \qquad \qquad \qquad + \left \lVert \int_s^t e^{-\lambda (t-r)} (b(X_r)-g(X_r))dr \right \rVert_{L_m(\Omega)} 
          + \text{ residual term}.
    \end{split}
\end{equation}
The second and third terms in the right-hand side of the equation above are easily estimated. Let us concentrate on the first term. Using stochastic-sewing estimates, they get
\begin{equation} \label{BMgdiffWithoutDamping}
    \forall 0 \le s \le t \le 1, \quad \left \lVert \int_s^t(g(X_r)-g(\widetilde{Y}_r))dr \right \rVert_{L_m(\Omega)} \le C \|g\|_{\mathcal{C}^{\alpha}} (t-s)^{1 + (\alpha-\frac{1}{2})H } \|X-\widetilde{Y}\|_{\mathcal{C}_t^0 L^m_{\omega}}^{\frac{1}{2}}  + \text{other terms}.
\end{equation}
They convert the factor $(t-s)^{1 + (\alpha-\frac{1}{2})H}$ in (\ref{BMgdiffWithoutDamping}) into $\lambda^{-1 - (\alpha-\frac{1}{2})H}$ for the weighted integral with an exponential damping factor:
\begin{equation} \label{BMgdiffWithDamping}
    \begin{split}
        \left \lVert \int_s^t e^{-\lambda (t-r)} (g(X_r)-g(\widetilde{Y}_r))dr \right \rVert_{L_m(\Omega)} & \le C \|g\|_{\mathcal{C}^{\alpha}} (t-s)^{\varepsilon} \lambda^{-1 - (\alpha-\frac{1}{2})H + 3 \varepsilon} \|X-\widetilde{Y}\|_{\mathcal{C}_t^0 L^m_{\omega}}^{\frac{1}{2}} + \text{other terms} \\
        & \le C \|g\|_{\mathcal{C}^{\alpha}} (t-s)^{\varepsilon} \lambda^{-1 - \varepsilon} + \lambda^{-\varepsilon} \|X-\widetilde{Y}\|_{\mathcal{C}_t^0 L^m_{\omega}} + \text{other terms},
    \end{split}
\end{equation}
where they use Young's inequality, the main condition (\ref{sectionHBIGIntroWeakThreshold}) and choose a suitable $\varepsilon$. Kolmogorov's continuity theorem then yields
\begin{equation} \label{BMPathwiseEstimate}
    \Big \| \sup_{t \in [0,1]} |X_t-\widetilde{Y}_t| \Big \|_{L_m(\Omega)} \le C(\lambda^{-1-\varepsilon} + \lambda^{\varepsilon}(|x-y| + \|b-g\|_{\mathcal{C}^{\alpha-\varepsilon}})),
\end{equation}
and inserting that estimate in (\ref{overviewWassersteinTmInho}) yields
\begin{equation}
    W_{\|\cdot \|_{\infty}\wedge 1}(\Law_{\mathbb{P}}(X,B^H),\Law_{\mathbb{P}}(Y,B^H)) \le C(\lambda^{-\varepsilon} + \lambda^{2}(|x-y| + \|b-g\|_{\mathcal{C}^{\alpha-\varepsilon}})).
\end{equation}
Conclusion follows by taking a suitable $\lambda$. Notice that in (\ref{BMgdiffWithDamping}), the exponent for lambda needs to be strictly less than -1 since the Wasserstein bound (\ref{overviewWassersteinTmInho}) brings a $\lambda$ factor.

\paragraph{The case $H > 1/2$.}

Notice that Butkovsky and Mytnik used condition $H \le \frac{1}{2}$ in their proof only in the Girsanov step, when estimating the distance between $(Y,B^H)$ and $(\widetilde{Y},\widetilde{B}^H)$ in (\ref{BMdTVGirsanov}). The rest of the proof remains valid for $H \in (\frac{1}{2},1)$. Since the Cameron-Martin space is different in the range $H \in (1/2,1)$, we cannot bound anymore the $L^2(0,1)$ norm appearing in (\ref{BMdTVGirsanov}) by the $\mathcal{C}^0(0,1)$ norm as in the rough range $H \in (0,1/2)$. We only get
\begin{equation} \label{HBIGObstructionGirsanovCost}
    d_{TV}(\Law_{\mathbb{P}}(Y,B^H),\Law_{\mathbb{P}}(\widetilde{Y},\widetilde{B}^H))  \le C\lambda\|X-\widetilde{Y}\|_{\mathcal{C}^{H-\frac{1}{2} + \varepsilon}_t L^m_{\omega}},
\end{equation}
bringing an additional $H-\frac{1}{2}$ cost in the exponent of $\lambda^{-1}$. In order to get a $\mathcal{C}_t^{H-1/2} L^m_{\omega}$-norm estimate, we must reserve heuristically $H-1/2+\varepsilon$ powers of $(t-s)$ in (\ref{BMgdiffWithDamping}), leading to condition
\begin{equation*}
    2 \left(1+ (\alpha-\frac{1}{2})H -(H-1/2)\right)> 1\Longleftrightarrow \alpha > \frac{3}{2}-\frac{1}{H}, \qquad \text{for} \quad H \in \left(\frac{1}{2}, \frac{2}{3} \right).
\end{equation*}
This threshold can be improved by carefully optimising the parameters and taking a fractional push term in the coupling equation. Consider $\widetilde{Y}$ solution to equation
\begin{equation*}
    \widetilde{Y}_t = y + \int_0^t g(\widetilde{Y}_r)dr + \lambda \left(I_{0^+}^{H+\frac{1}{2}}(X-\widetilde{Y})\right)_t + B^H_t,
\end{equation*}
where $\left(I_{0^+}^{\gamma}f\right)_t := \frac{1}{\Gamma(\gamma)} \int_0^t (t-s)^{\gamma-1} f(s) ds$ denotes the fractional integral of $f$ of order $\gamma$. We recover the $\mathcal{C}_t^0L^m_{\omega}$-norm inequality
\begin{equation*}
    d_{TV}(\Law_{\mathbb{P}}(Y,B^H),\Law_{\mathbb{P}}(\widetilde{Y},\widetilde{B}^H))  \le C\left \lVert \left \lVert K_H^{-1} \left( \lambda I_{0^+}^{H+\frac{1}{2}}|X-\widetilde{Y}| \right) \right \rVert_{L^2(0,1)} \right \rVert_{L_2(\Omega)} \le C \lambda \|X-\widetilde{Y}\|_{\mathcal{C}^0_t L^2_{\omega}},
\end{equation*}
but the price to pay is that $X-\widetilde{Y}$ solves a different equation compared to Butkovsky-Mytnik's. The corresponding resolvent formula is now
\begin{equation*}
    \begin{split}
        & \forall t \in [0,1], \quad d(X - \widetilde{Y})_t = - \lambda d \left( I_{0^+}^{H+1/2}(X - \widetilde{Y}) \right)_t  + (b(X_t)-g(\widetilde{Y}_t))dt \\
        & \qquad \qquad \qquad \implies  X_t- \widetilde{Y}_t = M_{\lambda}(t)(x-y) + \int_0^t M_{\lambda}(t-r) (b(X_r)-g(\widetilde{Y}_r))dr,
    \end{split}
\end{equation*}
where $M_{\lambda}$ is a Mittag-Leffler kernel with a $\frac{1}{H+1/2}$-scaling factor, namely
\begin{equation*}
    M_{\lambda}(t) = M_{1} \left(\lambda^{\frac{1}{H+1/2}} t \right),
\end{equation*}
while Butkovsky and Mytnik had in (\ref{BMexpEstimate}) the exponential kernel
\begin{equation*}
    \mathcal{E}_{\lambda}(t) := e^{-\lambda t} = \mathcal{E}_1(\lambda t),
\end{equation*}
with a $1$-scaling factor. Hence the fact that typical integrals have the following estimate
\begin{equation*}
    \int_0^1 |M_{\lambda}'(t)| t^{\theta} dt \le C \lambda^{-\frac{\theta}{H+1/2}}, \qquad \forall 0 \le \theta < H+\frac{1}{2},
\end{equation*}
and the price to pay is a factor $\frac{1}{H+1/2} < 1$ in the exponent. The condition for closing the proof is now
\begin{equation*}
    \frac{2(1+ (\alpha-\frac{1}{2})H)}{H+1/2} > 1 \Longleftrightarrow \alpha > 1 - \frac{3}{4H}, \qquad H \in \left(\frac{1}{2}, \frac{3}{4} \right).
\end{equation*}
The weak existence threshold
\begin{equation*} 
    \alpha > \frac{1}{2} - \frac{1}{2H}
\end{equation*}
is not reached with this method.

\paragraph{The case of a time-inhomogeneous drift.}

We adapt Butkovsky-Mytnik's proof strategy in the time-inhomogeneous setting since most of their tools and methods remain applicable or directly adaptable. 
In the time-inhomogeneous setting, inequality (\ref{BMgdiffWithoutDamping}) becomes
\begin{equation*} 
    \begin{split}
        & \forall 0 \le s \le t \le 1, \quad \left \lVert \int_s^t (g_r(X_r)-g_r(\widetilde{Y}_r))dr \right \rVert_{L_m(\Omega)} \\
        & \qquad \qquad \qquad \qquad \qquad\le  C \left(\int_s^t\|g_r\|_{\mathcal{C}^{\alpha}}^q dr\right)^{\frac{1}{q}} (t-s)^{\frac{1}{q'}+(\alpha-1/2)H} \|X-\widetilde{Y}\|_{\mathcal{C}^0_t L^m_{\omega}}^{1/2} + \text{other terms}
    \end{split}
\end{equation*}
and we notice that the term $\left(\int_s^t\|g_r\|_{\mathcal{C}^{\alpha}}^q \right)^{\frac{1}{q}}$ absorbs a $1/q$ quantity to the exponent on $(t-s)$. Unfortunately, that term is not easily converted into $\lambda^{-\frac{1}{q}}$ since we have little information on the regularity of the function $r \mapsto \|g_r\|_{\mathcal{C}^{\alpha}}$ apart from $L^q$ integrability in time. We simply get after applying Young's inequality
\begin{equation*}
    \begin{split}
        \left \lVert \int_s^t e^{-\lambda (t-r)} (g_r(X_r)-g_r(\widetilde{Y}_r))dr \right \rVert_{L_m(\Omega)} & \le C \left(\int_s^t\|g_r\|_{\mathcal{C}^{\alpha}}^q dr\right)^{1/q} (t-s)^{\varepsilon} \lambda^{-\frac{1}{q'} - (\alpha-1/2)H + 3 \varepsilon} \|X-\widetilde{Y}\|_{\mathcal{C}^0_t L^m_{\omega}}^{1/2}\\
        & \qquad+ \text{ other terms}
    \end{split}
\end{equation*}
and the exponent over $\lambda^{-1}$ is too small to close the proof under Butkovsky-Mytnik's condition. The key idea is instead to take $s = (t-h) \vee 0$ and add an integration step with respect to $t$. Denoting $p_H := \frac{1}{1-H} \in (1,2)$ and using inequality
\begin{equation*}
    \Bigg \| \left( \int_{\cdot-h}^{\cdot} \|g_r\|_{\mathcal{C}^\alpha}^qdr \right)^{1/q} \Bigg \|_{L^{p_H}(0,1)} \le h^{1/q} \|g\|_{L_t^q \mathcal{C}_x^{\alpha}},
\end{equation*}
we get
\begin{equation*}
    \|X-\widetilde{Y}\|_{L_t^{p_H} L^m_{\omega}} \le C(\lambda^{-1-\varepsilon} + \lambda^{\varepsilon}(|x-y| + \|b-g\|_{L_t^q \mathcal{C}^{\alpha-\varepsilon}_x}))
\end{equation*}
and recover the right exponent. However, the price to pay is the necessity to handle the $L_t^{p_H} L^m_{\omega}$-norm of $X-\widetilde{Y}$ instead of the $\mathcal{C}_t^{0}L_m$-norm.
Using the Hardy-Littlewood-Sobolev inequality inside estimate (\ref{BMdTVGirsanov}), we deduce
\begin{equation*}
    d_{TV}(\Law_{\mathbb{P}}(Y,B^H),\Law_{\mathbb{P}}(\widetilde{Y},\widetilde{B}^H)) \le C\left \lVert \left \lVert I_{0+}^{\frac{1}{2}-H} \left( \lambda |X_s - \widetilde{Y}_s| \right) \right \rVert_{L^2(0,1)} \right \rVert_{L_2(\Omega)} \le C\lambda \left \lVert X - \widetilde{Y} \right \rVert_{L_t^{p_H} L^2_\omega}.
\end{equation*}
The proof now closes without any other major difficulty.

\section{Preliminaries}

\subsection{Notations and definitions}

\paragraph{General definitions.}

First we recall the definition of fractional Riemann-Liouville integrals and derivatives (see e.g. \cite{samko1993fractional}). For $f \in L^1(0,1)$ and $\gamma > 0$, the \textit{left fractional Riemann-Liouville integral} of $f$ \textit{of order} $\gamma$ on $[0,1]$ is given at almost all $t$ by
\begin{equation*}
    I^{\gamma}_{0^+}f(t) := \frac{1}{\Gamma(\gamma)} \int_0^t (t-s)^{\gamma-1} f(s) ds
\end{equation*}
where $\Gamma$ denotes the gamma function (or Euler function). This integral extends the $n$-order iterated integrals of $f$ for $\gamma =n \in \mathbb{N}$ and the following composition formula holds:
\begin{equation*}
    I_{0^+}^{\gamma_1} \left( I_{0^+}^{\gamma_2}f \right) = I_{0^+}^{\gamma_1+\gamma_2}f, \qquad \gamma_1, \gamma_2 > 0.
\end{equation*}

The fractional derivative can be introduced as inverse operation. Assume $\gamma \in \left( 0 , 1 \right)$ and $p > 1$. If $f \in I_{0^+}^{\gamma}(L^{p}(0,1))$, the function $h$ such that $f = I_{0^+}^{\gamma} h$ is unique in $L^p$ and it agrees with the \textit{left-sided Riemann-Liouville derivative of $f$ of order} $\gamma$ defined by
\begin{equation*}
    D_{0^+}^{\gamma}f(t) = \frac{1}{\Gamma(1-\gamma)} \frac{d}{dt} \int_0^t \frac{f(s)}{(t-s)^{\gamma}}ds.
\end{equation*}
The derivative of $f$ has the following Weyl representation
\begin{equation*}
    D_{0^+}^{\gamma}f(t) = \frac{1}{\Gamma(1-\gamma)} \left( \frac{f(t)}{t^\gamma} + \gamma \int_0^t \frac{f(t)-f(s)}{(t-s)^{\gamma +1 }} ds \right) \mathbbm{1}_{(0,1)}(t).
\end{equation*}
With those definitions, we know that
\begin{equation} \label{HBIGIgDgId}
    I_{0^+}^{\gamma} \left( D_{0^+}^{\gamma} u \right) = u, \quad \forall u \in I_{0^+}^{\gamma}(L^p); \qquad D_{0^+} (I_{0^+}^{\gamma} f) = f, \quad \forall f \in L^p.
\end{equation}
If $f \in I_{0^+}^{\gamma_1+\gamma_2} (L^1)$, $\gamma_1, \gamma_2 \ge 0$, $\gamma_1 + \gamma_2 \le 1$ we have the second composition formula
\begin{equation*}
    D_{0^+}^{\gamma_1} (D_{0^+}^{\gamma_2} f) = D_{0^+}^{\gamma_1 + \gamma_2}f.
\end{equation*}

Then we recall regularity results on the fractional Brownian motion. We say that $B^H$ is an $\mathbb F$-fractional Brownian motion if it admits a Volterra representation with respect to an $\mathbb F$-Brownian motion $W$
\begin{equation*}
    B^H_t = \int_0^{t} K_H(t,s)dW_s
\end{equation*}
where
\begin{equation*}
    \begin{split}
        K_H(t,s) & = c_H \left[
            \left(\frac{t}{s}\right)^{H-\frac12}
            (t-s)^{H-\frac12}
            - \left(H-\frac12\right)s^{\frac12-H}
            \int_s^t u^{H-\frac32}(u-s)^{H-\frac12}\,du
        \right], \quad H \in (0,1/2), \\
        K_H(t,s) & = c_H \left(H-\frac12\right)
        s^{\frac12-H}
        \int_s^t u^{H-\frac12}(u-s)^{H-\frac32}\,du, \qquad H \in (1/2,1) \qquad \forall 0 < s < t, \qquad .
    \end{split}
\end{equation*}
$K_H$ is also interpreted as an isometric operator from $L^2(0,1)$ into the Cameron-Martin space $\mathcal{H}:= K_H(L^2(0,1))$, taking $(K_Hf)_t := \int_0^t K_H(t,s) f(s)ds$ for $f \in L^2(0,1)$. Its inverse has the following expression (see e.g. \cite{NualartOuknine2002}) when $H \in (0,1/2)$
\begin{equation*}
    (K_H^{-1}h)(t) = c_H  t^{H-\frac12} I_{0+}^{\frac12-H} \left(s^{\frac12-H}h'(s)\right)(t), \quad \text{$h$ absolutely continuous, } h(0)=0
\end{equation*}
and when $H \in (1/2,1)$
\begin{equation} \label{HBIGExpressionKH-1}
    (K_H^{-1}h)(t) =  c_H t^{H-\frac12} D_{0+}^{H-\frac12} \left(s^{\frac12-H}h'(s)\right)(t), \qquad h \in \mathcal{H}
\end{equation}
Then we introduce the considered function spaces for the drift. For any $\beta \in \mathbb{R}$, $\mathcal{C}^{\beta} := \mathcal{C}^{\beta}(\mathbb{R}^d) = \mathcal{B}^\beta_{\infty,\infty}(\mathbb{R}^d)$ denotes the Besov space of regularity $\beta$ and integrability parameters $\infty$ and $\infty$. In particular, if $\beta \in (0,1)$, $\mathcal{C}^{\beta}$ is the space of all Hölder continuous functions with the exponent $\beta$. The space $\mathcal{C}$ denotes the space of bounded continuous functions. We use $\mathcal{C}$ and $\mathcal{C}^0$ interchangeably. In the same way, we use $\mathcal{C}^1$ to denote the space of differentiable functions with bounded derivative and $\mathcal{C}^{\infty}$ to denote the space of bounded continuous functions having bounded continuous derivatives of any order.

Moreover, denote the Gaussian kernel
\begin{equation*}
    \Gamma^d_{R} (x) = \frac{1}{(2\pi R)^{d/2}} e^{-\frac{|x|^2}{2R}}, \quad \forall x \in \mathbb{R}^d
\end{equation*}
and the associated Gaussian semigroup $G_{R}^d$ formally defined with a convolution operator:
\begin{equation*}
    \forall h \in \mathcal{C}^{\beta}, \qquad G_{R}^d h = h * \Gamma^d_{R}.
\end{equation*}
Notice that the convolution product is well defined here even for $h$ a tempered distribution since $\Gamma^d_{R} \in \mathcal{S}(\mathbb{R}^d)$. For any $h \in \mathcal{C}^{\beta}$, we typically denote $(h^n)_{n \in \mathbb{N}} = (G^d_{1/n}h)_{n \in \mathbb{N}}$ the time-inhomogeneous Gaussian regularisation sequence. One has \cite[Proposition 3.7]{Butkovsky_2021} $h^n \xrightarrow[n\longrightarrow \infty]{}h \text{ in } \mathcal{C}^{\beta-}$.

Moreover, denote the unit lower triangle $\Delta_{[S,T]} = \{ (s,t) \in [S,T]^2, s \le t \}$ for any $S \le T$ in $[0,1]$. Let us also recall the definition of a control.
\begin{definition} [Control]
    A control is a nonnegative continuous function $w : \Delta_{[0,T]} \longrightarrow \mathbb{R}_+$ such that
    \begin{equation*}
        \forall 0 \le s \le u \le t \le T, \quad w(s,u) + w(u,t) \le w(s,t).
    \end{equation*}
\end{definition}

\paragraph{Time-homogeneous specific objects.}
As in \cite{butkovskyMytnik}, for any real numbers $\beta \in \mathbb{R}$, $\gamma \in (0,1]$, $m \ge 1$, any couple $(S,T) \in \Delta_{[0,1]}$ and any measurable process $\varphi : [S,T]  \times \Omega \longrightarrow \mathbb{R}^d$, introduce the following norms and seminorms
\begin{align*}       
        [\varphi]_{\mathcal{C}^{\gamma}_t L^m_{\omega}([S,T])} &:= \sup_{(s,t) \in \Delta_{[S,T]}}  \frac{\| \varphi_t - \varphi_s\|_{L_m(\Omega)}}{|t-s|^{\gamma}}, \\
        \| \varphi\|_{\mathcal{C}^0_t L^m_{\omega}([S,T])} &:= \sup_{s \in [S,T]} \|\varphi_s \|_{L_m(\Omega)}, \\
        \| \varphi\|_{\mathcal{C}^{\gamma}_t L^m_{\omega}([S,T])} &:= \| \varphi\|_{\mathcal{C}^0_t L^m_{\omega}([S,T])} + [\varphi]_{\mathcal{C}^{\gamma}_t L^m_{\omega}([S,T])}.
\end{align*}
For any function $f:\mathbb{R}^d\to\mathbb{R}^d$, define the Lipschitz seminorm
\[
[f]_{\mathrm{Lip}}
:=\sup_{x\neq y}\frac{|f(x)-f(y)|}{|x-y|}.
\].
We denote by $\mathrm{Lip}(\mathbb{R}^d,\mathbb{R}^d)$ the space of bounded Lipschitz continuous functions, equipped with the norm
\[
\|f\|_{\mathrm{Lip}}
:=\|f\|_{\infty}+[f]_{\mathrm{Lip}}.
\].

\paragraph{Time-inhomogeneous specific objects.}
Fix two real numbers $q \in (1,\infty]$ and $\beta \in \mathbb{R}$. In a similar way as in \cite{GaleatiGerencser_2025}, for any function $f \in L_t^q\mathcal{C}_x^\beta$, define the following control:
\begin{equation*}
    \forall (s,t) \in \Delta_{[0,1]}, \qquad  w_{f,\beta,q}(s,t):= \int_s^t \|f_r\|_{\mathcal{C}^\beta}^q dr.
\end{equation*}
For any real numbers $\gamma \in (0,1]$, $ m \ge 1$, $p \ge 1$, any couple $(S,T) \in \Delta_{[0,1]}$ and any measurable process $\varphi : [S,T]  \times \Omega \longrightarrow \mathbb{R}^d$, introduce the following norms and seminorms
\begin{align}       
        [\varphi]_{\mathcal{C}^{\gamma,f,\beta,q}_t L^m_{\omega}([S,T])} &:= \sup_{(s,t) \in \Delta_{[S,T]}}  \frac{\| \varphi_t - \varphi_s\|_{L_m(\Omega)}}{|t-s|^{\gamma}w_{f,\beta,q}(s,t)^{1/q}}, \label{notationSemiNormw} \\
        \| \varphi\|_{\mathcal{C}^0_t L^m_{\omega}([S,T])} &:= \sup_{s \in [S,T]} \|\varphi_s \|_{L_m(\Omega)}, \\
        \| \varphi\|_{\mathcal{C}^{\gamma,f,\beta,q}_t L^m_{\omega}([S,T])} &:= \| \varphi\|_{\mathcal{C}^0_t L^m_{\omega}([S,T])} + [\varphi]_{\mathcal{C}^{\gamma,f,\beta,q}_t L^m_{\omega}([S,T])}, \\
        \|\varphi\|_{L^p_t L^m_{\omega}([S,T])} & := \left( \int_S^T \|\varphi_r\|^p_{L_m(\Omega)}dr \right)^{1/p}.
\end{align}

We also use the notation $L_t^q\mathrm{Lip}_x
:=L^q([S,T];\mathrm{Lip}(\mathbb{R}^d,\mathbb{R}^d))$ and write ${[f]_{L_t^q\mathrm{Lip}_x}
:=\left\|[f_\cdot]_{\mathrm{Lip}}\right\|_{L^q(S,T)}}$.

\subsection{Girsanov's theorem and related estimates}

In this subsection, we first recall Girsanov's theorem which provides relevant estimates to compare a fBM and its shifted counterpart after a change of probability measure.
\begin{theorem} \label{HBIGFractionalPushGirsanovLikeLemma}
    Let $v$ be a $\mathbb{R}^d$-valued process which is $(\mathcal{F}_t)$-progressively measurable and such that
    \begin{equation*}
        \int_0^1 |v_r|^2dr < \infty, \qquad \text{$\mathbb{P}$-almost surely}
    \end{equation*}
    and
    \begin{equation*}
        \mathbb{E} \left[\exp \left( \frac{1}{2} \int_0^1 |v_r|^2dr \right)\right] < \infty, \qquad \text{(Novikov's condition)}.
    \end{equation*}
    Define with usual short notations
    \begin{equation*}
        h_t = (K_H v)(t) = \int_0^t K_H(t,s) v_s ds
    \end{equation*}
    and the shifted process
    \begin{equation*}
        \widetilde{B}^H_t = B^H_t + h_t.
    \end{equation*}
    Furthermore, set
    \begin{equation*}
        Z = \exp{\left( -\int_0^1 v_r dW_r - \frac{1}{2} \int_0^1 |v_r|^2dr\right)}.
    \end{equation*}
    Let $\widetilde{\mathbb{P}}$ be a probability measure such that $\frac{d \widetilde{\mathbb{P}}}{d\mathbb{P}} = Z$. Then $\widetilde{B}^H$ is a fractional Brownian motion with Hurst index H under $\widetilde{\mathbb{P}}$.
\end{theorem}

Then we recall an estimate involving fractional integrals and derivatives that will be used to bound the Cameron-Martin norm of the shift in the $H \ge 1/2$ range.
\begin{lemma} \label{HBIGFractionalPushLemmaMellinProof}
    Let $\gamma \in (0, 1/2)$ and $f \in L^2(0,1)$. There exists a constant $C = C(\gamma)>0$ such that
    \begin{equation} \label{HBIGFractionalPushGirsanovReplacementTechnicalLemma}
        \| t^{\gamma} D_{0^+}^{\gamma} (t^{-\gamma} I_{0^+}^{\gamma}f) \|_{L^2(0,1)} \le C \|f\|_{L^2(0,1)}.
    \end{equation}
\end{lemma}

\begin{proof}
    By \cite[Chapter 1, Lemma 3.2]{samko1993fractional} with $\alpha = \gamma$, $\mu = - \gamma$, $p=2$, $l=1$, we have
    \begin{equation*}
        t^{-\gamma} I_{0^+}^{\gamma}f = I_{0^+}^{\gamma} [t^{-\gamma}(f + A_2 f)]
    \end{equation*}
    where $A_2 : L^2(0,1) \xrightarrow[]{} L^2(0,1)$ is a bounded operator.
    Taking the fractional derivative and by formula (\ref{HBIGIgDgId}), we deduce
    \begin{equation*}
        t^{\gamma} D_{0^+}^{\gamma} (t^{-\gamma} I_{0^+}^{\gamma}f) = f + A_2 f
    \end{equation*}
    Conclusion follows.
\end{proof}

We also recall the Hardy-Littlewood-Sobolev inequality, which controls the $L^2$ norm of the fractional integral of $L^{p}$ functions for some specific $p$. That lemma will be used later to get a $L_t^{p_H}L^m_{\omega}$ bound for the distance in total variation between the regular solution and the generalised coupling process in the Girsanov step of the proof, where $p_H = \frac{1}{1-H}$. It can be found in \cite[Chap. V, Theorem 1]{Stein}.
\begin{lemma} \label{technicalLemmaInequalityHLS}
    Let $0 < \gamma < 1/2$ and $1 < p < 2$ be such that $\frac{1}{2} = \frac{1}{p}-\gamma$. Then, there exists a constant  $C$ depending only on $p$ such that for any $f \in L^p(0,1)$,
    \begin{equation*}
        \| I_{0^+}^{\gamma} f\|_{L^2} \le C \| f\|_{L^p}.
    \end{equation*}
\end{lemma}

\subsection{A stochastic sewing lemma with controls}

In this subsection, we state a stochastic sewing lemma with controls that provides useful estimates for the drift part of the considered processes in the time-inhomogeneous setting. It extends Lê's original stochastic sewing lemma (see \cite{LeStocSewingLemma}). The proof follows from \cite[Lemma 2.5]{GaleatiGerencser_2025} and is written in Section \ref{sectionAppendix}. To simplify, we denote $\mathbb{E}^s = \mathbb{E}[\cdot |\mathcal{F}_s]$.
\begin{proposition} \label{PropositionStochasticSewingLemma}
    Let $(S,T) \in \Delta_{[0,1]}$. Let $w_{1}, w_{2}$ be two controls on $\Delta_{[S,T]}$. Let $m \in [2,\infty)$, $0 \le S \le T$ and $q_1,q_2 \in [1, \infty]$. Let $(\mathcal{F}_t)_{t \in [S,T]}$ be a filtration. Let $A$ be a function $\Delta_{[S,T]} \longrightarrow L_m(\Omega,\mathbb{R}^d)$ and assume additionally that $A_{s,t}$ is $\mathcal{F}_t$-measurable for all $t \in [S,T]$. Suppose that there exist constants $\Gamma_1,\Gamma_2 \ge 0$, $\eta_1,\eta_2 > 0$ such that the following conditions hold for any $(s,t) \in \Delta_{[S,T]}$ and any $u \in [s,t]$,
    \begin{align}
        & \| A_{s,t}\|_{L_m(\Omega)} \le \Gamma_1 w_{1}(s,t)^{\frac{1}{q_1}} |t-s|^{\eta_{1}}, \label{ssLemmaCondition1} \\
        & \| \mathbb{E}^s[\delta A_{s,u,t}]\|_{L_m(\Omega)} \le \Gamma_2 w_{1}(s,t)^{\frac{1}{q_1}} w_{2}(s,t)^{\frac{1}{q_2}} |t-s|^{\eta_{2}}, \label{ssLemmaCondition2}
    \end{align}
    where $\delta A_{s,u,t} = A_{s,t} - A_{s,u} - A_{u,t}$ and with $\frac{1}{q_1} + \eta_1 > \frac{1}{2}$ and $\frac{1}{q_1} + \frac{1}{q_2} + \eta_2 > 1$.
    
    Further, suppose that there exists a process $\mathcal{A} : \Omega \times [S,T] \longrightarrow \mathbb{R}^d$ such that for any $t\in [S,T]$ and any sequence of partitions $\Pi_N := \{ S=t_0^N,...,t_{k(N)}^N = t \}$ of $[S,t]$ with $\lim_{N \longrightarrow \infty} |\Pi_N| = 0$, one has
    \begin{equation} \label{ssLemmaCondition3}
        \sum_{i=0}^{k(N)-1} A_{t_i^N , t_{i+1}^N} \longrightarrow \mathcal{A}_t - \mathcal{A}_S \quad \text{in probability as} \quad N \longrightarrow \infty.
    \end{equation}
    Then there exists a constant $C = C(q_1,q_2,\eta_1,\eta_2,m)$ independent of $S,T,\Gamma_i$ such that for every $(s,t) \in \Delta_{[S,T]}$, we have
    \begin{equation} \label{ssLemmaConclusion}
        \| \mathcal{A}_t - \mathcal{A}_s \|_{L_m(\Omega)} \le C \Gamma_1 w_{1}(s,t)^{\frac{1}{q_1}} |t-s|^{\eta_{1}} + C \Gamma_2 w_{1}(s,t)^{\frac{1}{q_1}} w_{2}(s,t)^{\frac{1}{q_2}} |t-s|^{\eta_{2}}.
    \end{equation}
\end{proposition}

\begin{remark} \label{RemarkSSLSumOfTerms}
    Proposition \ref{PropositionStochasticSewingLemma} readily extends to finite sums of terms involving possibly different controls and exponents, provided that the sum of the control and time exponents is strictly greater than $1/2$ for each term in (\ref{ssLemmaCondition1}) and strictly greater than $1$ for each term in (\ref{ssLemmaCondition2}). The corresponding estimate (\ref{ssLemmaConclusion}) then contains the sum of all these terms. Indeed, each contribution can be estimated separately in the dyadic proof of the stochastic sewing lemma.
\end{remark}

\section{The case \texorpdfstring{$H > \frac{1}{2}$}{H > 1/2}}

Butkovsky and Mytnik proved weak well-posedness \cite{butkovskyMytnik} in the case $H \le \frac{1}{2}$ for the autonomous equation \ref{singularSDE}. 
We identify an obstruction on the needed Cameron-Martin regularity that prevents their condition (\ref{sectionHBIGIntroWeakThreshold}) to directly yield weak uniqueness in the range $H > 1/2$. In this section, we establish that in the range $H>1/2$, under the new condition (\ref{introHBIGThreshold}), weak uniqueness holds.

Notice that for $H \in \left(\frac{3}{4},1\right)$, condition $\alpha > 1-\frac{3}{4H}$ necessarily implies $\alpha>0$. Consequently, the stochastic-sewing estimates used in our proof cannot be applied directly with the regularity parameter $1+\alpha H$, since this exponent exceeds $1$ and any continuous process with Hölder order strictly greater than $1$ is almost surely constant. In this setting, the drift component is instead Lipschitz continuous in time, and extending our approach would require a suitable adaptation of the stochastic-sewing estimates. This is left for future research.

Now let us fix the main objects for the proof. Fix $(\Omega, \mathcal{F}, \mathbb{P}, \mathbb{F} = (\mathcal{F}_{t})_{t \in [0,T]})$ a filtered probability space and $B^H$ a $\mathbb{F}$-fBM. Recall that we can represent $B^H$ as a Volterra process
\begin{equation*}
    B^H_t = \int_0^t K_H(t,s) dW_s,
\end{equation*}
where $W$ is a standard Brownian motion. Moreover, fix $H \in \left(\frac{1}{2},\frac{3}{4}\right)$ and $\alpha \in \mathbb{R}$ verifying condition (\ref{HBIGfractionalPushConditionAlpha}). We modify Butkovsky-Mytnik's $\lambda \int_0^{\cdot} (X_r - \widetilde{Y}_r)dr$ push term into a fractional push term $\lambda I_{0^+}^{H+\frac{1}{2}} (X - \widetilde{Y})$ to provide the needed Cameron-Martin regularity for the Girsanov argument of the proof. We first show Theorem \ref{HBIGFracPushTheorem} for $\alpha < 0$ and then deduce the case $\alpha \in \mathbb{R}$ at the end of the proof.

\subsection{Choice of parameters}
The following lemma shows that under assumption (\ref{HBIGfractionalPushConditionAlpha}), the window of admissible parameters is non-empty.

\begin{lemma} \label{HBIGFractionalPushLemmaAdmissibleParameters}
    Let $\alpha < 0$ verifying the threshold condition (\ref{HBIGfractionalPushConditionAlpha}). Denote $\tau = 1 + \alpha H$. There exists $\nu \in (1/2,1)$ and $\sigma  >0$ such that
    \begin{align}
        \frac{2 \left(1+(\alpha-\frac{1}{2})H \right)}{(H+\frac{1}{2})} & >  1, \label{HBIGfractionalPushConditionLemma2}\\
        1 +(\alpha-1)H + \tau \nu & > 1, \label{HBIGfractionalPushConditionLemma3} \\
        \nu \left( H+\frac{1}{2} \right) < \sigma & <  H+\frac{1}{2}, \label{HBIGfractionalPushConditionLemma4}\\
        1 +(\alpha-1)H + \tau \nu & > \sigma.
        \label{HBIGfractionalPushConditionLemma5}
    \end{align}
\end{lemma}

\begin{proof}
    Notice first that (\ref{HBIGfractionalPushConditionLemma2}) is equivalent to the threshold condition (\ref{HBIGfractionalPushConditionAlpha}). Moreover, assumption (\ref{HBIGfractionalPushConditionAlpha}) implies
    \begin{equation*}
        1 + (\alpha-1)H + \tau > H + \frac{1}{2}
    \end{equation*}
    so we can choose $\nu \in (1/2,1)$ (sufficiently close to $1$) such that
    \begin{equation*}
        1 + (\alpha-1)H + \tau \nu > 1, \qquad 1 + (\alpha-1)H + \tau \nu > \nu \left( H+\frac{1}{2} \right).
    \end{equation*}
    In particular (\ref{HBIGfractionalPushConditionLemma3}) is satisfied. We conclude by choosing $\sigma > 0$ such that (\ref{HBIGfractionalPushConditionLemma4}) and (\ref{HBIGfractionalPushConditionLemma5}) are satisfied.
\end{proof}

\subsection{A Mittag-Leffler kernel}

For any $\theta_1, \theta_2 > 0$, denote $E_{\theta_1,\theta_2}$ the following Mittag-Leffler entire function
\begin{equation*}
    E_{\theta_1,\theta_2}(z) = \sum_{k=0}^{\infty} \frac{z^k}{\Gamma(\theta_1 k  +\theta_2 )}.
\end{equation*}

For simplicity, we write $E_{\theta_1} := E_{\theta_1,1}$ in the case where $\theta_2 = 1$. Introduce the kernel $M_{\lambda}$ defined by
\begin{equation*}
    \forall t \ge 0, \qquad M_{\lambda}(t) = E_{H+1/2}(-\lambda t^{H+\frac{1}{2}})
\end{equation*}

\begin{lemma} \label{HBIGFracionalPushLemmaK1Estimation}
    Let $0 \le \theta < H +\frac{1}{2}$. There exists $C_{H,\theta} > 0$ such that for all $\delta > 0$ and $\lambda \ge 1$,
    \begin{equation} \label{HBIGFracionalPushLemmaK1EstimationEquationScaled}
        \delta^{\theta} |M_{\lambda}(\delta)| + \int_0^{\delta} r^{\theta} | M_{\lambda}'(r) |dr \le C_{H,\theta} \lambda^{-\frac{\theta}{H+\frac{1}{2}}}.
    \end{equation}
\end{lemma}

\begin{proof}
    By \cite[Theorem 1.4]{Podlubny}, for any $\theta_1 \in (0,2)$, $\theta_2 \in (0,\infty)$ and any real number $\mu$ such that
    \begin{equation*}
        \frac{\pi \theta_1}{2} < \mu < \min(\pi, \pi \theta_1)
    \end{equation*}
    we have for any integer $p \ge 1$ the following asymptotic expansion
    \begin{equation*}
        E_{\theta_1,\theta_2}(z) = - \sum_{k=1}^{p} \frac{z^{-k}}{\Gamma(\theta_2 - \theta_1 k)} + O(|z|^{-1-p}), \qquad |z| \xrightarrow[]{} \infty, \quad \mu \le |\arg(z)| \le \pi.
    \end{equation*}
    In our case, we deduce the two following estimates for $\theta \in (0,2)$
    \begin{align}
        |E_{\theta,1}(-t)| & \le \frac{C_{\theta}}{1+t}, \qquad t > 0,\label{HBIGFracionalPushLemmaK1EstimationProofIneq1} \\
        |E_{\theta,\theta}(-t)| & \le \frac{C_{\theta}}{1+t^2}, \qquad t > 0.\label{HBIGFracionalPushLemmaK1EstimationProofIneq2}
    \end{align}
    Then, denoting $\rho_H = H+1/2$, straightforward computation gives
    \begin{equation*}
        M_{\lambda}'(r) = - \lambda r^{\rho_H-1} E_{\rho_H,\rho_H}(-\lambda r^{\rho_H}).
    \end{equation*}
    Hence using estimate (\ref{HBIGFracionalPushLemmaK1EstimationProofIneq2})
    \begin{equation*}
        \begin{split}
            \int_0^{\delta} r^{\theta} |M_{\lambda}'(r)|dr & = \int_0^{\delta \lambda^{\frac{1}{\rho_H}} } \lambda^{-\frac{\theta}{\rho_H}} u^{\rho_H + \theta -1} |E_{\rho_H,\rho_H}(-u^{\rho_H}) |du \\
            & \le \lambda^{-\theta/\rho_H} \int_0^{\delta\lambda^{\frac{1}{\rho_H}} } C_{H,\theta} \frac{ u^{\rho_H + \theta-1}}{1+ u^{2\rho_H}}du \\
            & \le C_{H,\theta} \lambda^{-\theta/\rho_H}.
        \end{split}
    \end{equation*}
    since
    \begin{equation*}
        \int_0^{\infty}  \frac{ u^{\rho_H + \theta-1}}{1+ u^{2\rho_H}}du < \infty \quad \Longleftrightarrow \quad  \theta < \rho_H.
    \end{equation*}
    Moreover, estimate (\ref{HBIGFracionalPushLemmaK1EstimationProofIneq1}) yields
    \begin{equation*}
        \delta^{\theta} |M_{\lambda}(\delta)| = \delta^{\theta} |E_{\rho_H}(-\lambda \delta^{\rho_H})| \le C_{H,\theta} \frac{\delta^{\theta}}{1 + \lambda \delta^{\rho_H}} \le C_{H,\theta} \lambda^{-\frac{\theta}{\rho_H}}.
    \end{equation*}
    where the last inequality comes from distinguishing the case $1 > \lambda \delta^{\rho_H}$ and the case $1 \le \lambda \delta^{\rho_H} $.
\end{proof}

Now we state a proposition showing that $M_{\lambda}$ is the resolvent kernel for the generalised coupling equation.

\begin{proposition} \label{HBIGFracPushKernelInversion}
    Let $\lambda > 0$ and $g : [0,1]  \longrightarrow \mathbb{R}^d$ be a continuous function. A continuous function $z : [0,1]  \longrightarrow \mathbb{R}^d$ satisfies
    \begin{equation*}
        z(t) + \lambda (I_{0^+}^{H+\frac{1}{2}} z)(t) = z_0 + \int_0^t g(u) du, \qquad \forall t \in [0,1]
    \end{equation*}
    if and only if
    \begin{equation} \label{HBIGFracPushKernelInversionConclusion}
        z(t) = M_{\lambda}(t) z_0 + \int_0^t  \ M_{\lambda}(t-u)  g(u) \ du, \qquad \forall t \in [0,1].
    \end{equation}
    Moreover, the inverse operator of $Id + \lambda I_{0^+}^{H+\frac{1}{2}}$ is continuous.
\end{proposition}

\begin{proof}
    This result on an Abel integral equation follows from e.g. \cite[Section 4.1, equations (81)-(91)]{GMR19}. Indeed, denoting $*$ the convolution product, their formula (87) gives on $\mathcal{C}([0,1])$
    \begin{equation}
        \left(Id + \lambda I_{0^+}^{H+\frac{1}{2}}\right)^{-1} =Id + M_{\lambda}'*.
    \end{equation}
    so the inverse operator is continuous since $M_{\lambda}' \in L^1(0,1)$. Integration by parts yields (\ref{HBIGFracPushKernelInversionConclusion}).
\end{proof}

\subsection{Stochastic-sewing estimates}

In this subsection, we fix the main objects we need for the proof, we introduce the generalised coupling process and we establish stochastic-sewing estimates adapted to the considered processes and to the Mittag-Leffler kernel $M_\lambda$. Let $\alpha < 0$ verifying the threshold condition (\ref{HBIGfractionalPushConditionAlpha}). Let $x,y \in \mathbb{R}^d$. Let $b \in \mathcal{C}^{\alpha}$ and $g \in \mathcal{C}^{\infty}$. Let $(X,B^H)$ be a weak solution to \ref{singularSDE} defined on the filtered probability space $(\Omega, \mathcal{F}, \mathbb{P}, \mathbb{F} = (\mathcal{F}_{t})_{t \in [0,T]})$ in the class $\mathcal{V}(1+\alpha H)$. Let $(Y,B^H)$ be a strong solution to $SDE(y;g)$ on the same filtered probability space. The generalised coupling process $\widetilde{Y}$ for the \textit{control-and-reimburse} strategy is defined as the unique adapted solution to
\begin{equation} \label{HBIGPushedEqWellPosed}
    \widetilde{Y}_t = y + \int_0^t g(\widetilde{Y}_r)dr + \lambda I_{0^+}^{H+1/2}(X-\widetilde{Y})_t +B^H_t
\end{equation}
as justified by the following lemma.
\begin{lemma} \label{HBIGLemmaPushedEq}
    Equation (\ref{HBIGPushedEqWellPosed}) has a unique adapted solution which is continuous and ${[\widetilde{Y}-B^H]_{\mathcal{C}^1_tL^m_{\omega}([0,1])} < \infty}$.
\end{lemma}
The proof follows from a Picard iteration scheme and is written in Appendix Section \ref{sectionAppendix}. From now on, denote $\varphi := X-B^H$ and $\psi := \widetilde{Y} - B^H$ the drift parts of the considered processes. In the following, we establish stochastic-sewing estimates for $M_{\lambda}$-weighted integrals.
\begin{proposition} \label{HBIGFourPointStochasticSewingProposition}
    Let $m \ge 2$, $\beta < 0$, $\nu \in (0,1)$ and $f : \mathbb{R}^d \longrightarrow \mathbb{R}$ be a bounded continuous function. Denote $\tau = 1 + \beta H$. Assume that
    \begin{align} 
        \beta & > \frac{1}{2} - \frac{1}{2H},\label{HBIGFourPointStochasticSewingPropositionCondition1} \\
        1 +H(\beta-1) + \tau \nu & > 1 .\label{HBIGFourPointStochasticSewingPropositionCondition2}
    \end{align}
    Then there exists $C = C(m, \beta, \tau, \nu) > 0$ such that for all $(s,t) \in \Delta_{[0,1]}$, we have
    \begin{equation} \label{HBIGFourPointStochasticSewingPropositionConclusion}
        \begin{split}
            & \left \lVert  \int_s^t  \left(f(X_r) - f(\widetilde{Y}_r)\right) dr \right \rVert_{L_m(\Omega)} \le \\
            & \qquad \qquad C \|f\|_{\mathcal{C}^{\beta}} (t-s)^{1 + (\beta-1/2)H} \|X-\widetilde{Y} \|^{1/2}_{\mathcal{C}^0_t L^m_{\omega}([s,t])} \\
            & \qquad \qquad + C \|f\|_{\mathcal{C}^{\beta}} (t-s)^{1 +H(\beta-1) + \tau \nu} \|X-\widetilde{Y} \|^{1-\nu}_{\mathcal{C}^0_t L^m_{\omega}([s,t])} \left( [\varphi]_{\mathcal{C}^{\tau}_t L^m_{\omega}([s,t])} + [\psi]_{\mathcal{C}^{\tau}_t L^m_{\omega}([s,t])} \right)^{\nu}.
        \end{split}
    \end{equation}
\end{proposition}

\begin{proof}
    Assume first that $f$ is bounded and $\|f\|_{\mathcal{C}^1} < \infty$. Fix an arbitrary interval $[S,T] \subseteq [0,1]$. Denote
    \begin{equation*}
        A_{s,t} := \int_s^t \mathbb{E}^s (f(\varphi_s + B_r^H) - f(\psi_s + B^H_r))dr, \quad
        \mathcal{A}_t := \int_0^t (f(\varphi_r + B_r^H) - f(\psi_r + B_r^H))dr, \quad (s,t) \in \Delta_{[S,T]}
    \end{equation*}
    Exactly as in the proof of \cite[Lemma 3.6]{butkovskyMytnik}, we have
    \begin{equation*}
        \|A_{s,t}\|_{L_m(\Omega)} \le C \|f\|_{\mathcal{C}^{\beta}} (t-s)^{1+(\beta-\frac{1}{2})H} \|X-\widetilde{Y}\|_{\mathcal{C}^0_t L^m_{\omega}([S,T])}^{1/2}
    \end{equation*}
    for $C = C(\beta) > 0$ and condition $1 + (\beta-1/2) H > \frac{1}{2}$ holds because of (\ref{HBIGFourPointStochasticSewingPropositionCondition1}). Now, for any $S \le s \le u \le t \le T$, by the properties of $B^H$, we have
    \begin{equation} \label{HBIGFourPointStochasticSewingPropositionProofEstimationDeltaAsut}
        \begin{split}
            \mathbb{E}^s \delta A_{s,u,t}
            &= \mathbb{E}^s \int_u^t \mathbb{E}^u
            \left( f(\varphi_s + B^H_r) - f(\varphi_u + B^H_r)
            - f(\psi_s + B^H_r) + f(\psi_u + B^H_r) \right) dr \\
            &= \mathbb{E}^s \int_u^t
            \left[
            \begin{aligned}
                &G^d_{\sigma^2(u,r)}f(\varphi_s +\mathbb{E}^u B^H_r)
                - G^d_{\sigma^2(u,r)}f(\varphi_u +\mathbb{E}^u B^H_r)\\
                &- G^d_{\sigma^2(u,r)}f(\psi_s +\mathbb{E}^u B^H_r)
                + G^d_{\sigma^2(u,r)}f(\psi_u +\mathbb{E}^u B^H_r)
            \end{aligned}
            \right] dr.
        \end{split}
    \end{equation}
    where we used the fact that $\varphi_s, \varphi_u, \psi_s, \psi_u$ are all $\mathcal{F}_u$-measurable and where we denote
    \begin{equation*}
        \sigma^2(u,r) := \Var \left((B^H_r)^i - \mathbb{E}^u (B^H_r)^i \right), \qquad \forall i = 1,...,d
    \end{equation*}
    By \cite[Proposition B.2 (iii)]{ButkovskyLeMytnik2023}, we have
    \begin{equation*}
        \sigma^2(u,r) = \int_u^r (K_H(r,v))^2dv \ge C(r-u)^{2H}, \qquad i=1,...,d
    \end{equation*}
    By \cite[Proposition 3.7 (i)]{Butkovsky_2021}, we have
    \begin{equation*}
        \|\nabla G_{\sigma^2(u,r)}^d f \|_{L^{\infty}}  \le C \|f\|_{\mathcal{C}^{\beta}} (r-u)^{H(\beta-1)}
    \end{equation*}
    Moreover, for any $F \in \mathcal{C}^1_b(\mathbb{R}^d)$, we have by interpolation that for every $x,y,x',y' \in \mathbb{R}^d$,
    \begin{equation}
        |F(x) - F(y) - F(x') + F(y')| \le \| \nabla F \|_{L^{\infty}} (|x-y| + |x'-y'|)^{1-\nu} (|x-x'| + |y-y'|)^{\nu}
    \end{equation}
    Taking $F =G^d_{\sigma^2(u,r)}f$ and
    $$x = \varphi_s +\mathbb{E}^u B^H_r, \quad y = \psi_s +\mathbb{E}^u B^H_r, \quad x' = \varphi_u +\mathbb{E}^u B^H_r, \quad y' = \psi_u +\mathbb{E}^u B^H_r,$$
    and inserting in (\ref{HBIGFourPointStochasticSewingPropositionProofEstimationDeltaAsut}) gives
    \begin{equation*}
        \| \mathbb{E}^s \delta A_{s,u,t} \|_{L_m(\Omega)} \le C \|f\|_{\mathcal{C}^{\beta}} (t-s)^{1+H(\beta-1) + \tau \nu} ([\varphi]_{\mathcal{C}^{\tau}_t L^m_{\omega}([S,T])} + [\psi]_{\mathcal{C}^{\tau}_t L^m_{\omega}([S,T])})^\nu \|X-\widetilde{Y}\|_{\mathcal{C}^0_t L^m_{\omega}([S,T])}^{1-\nu}
    \end{equation*}
    where we used Hölder's inequality with exponents $\frac{1}{1-\nu}$ and $\frac{1}{\nu}$. Notice that condition (\ref{HBIGFourPointStochasticSewingPropositionCondition2}) holds. The stochastic sewing lemma (Proposition \ref{PropositionStochasticSewingLemma} with $q_1=q_2=\infty$) implies (\ref{HBIGFourPointStochasticSewingPropositionConclusion}) after taking $s=S, t=T$. We extend the result for general $f$ by typically taking regular approximations.
\end{proof}

Now we state a Mittag-Leffler damped integral estimate.
\begin{corollary} \label{HBIGMLFourPointStochasticSewingCorollary}
    Let $m \ge 2$, $\beta < 0$, $\nu \in (1/2,1)$ and $\sigma > 0$. Denote $\tau = 1 + \beta H$. Let $f : \mathbb{R}^d \longrightarrow \mathbb{R}$ be a bounded continuous function. Assume that
    \begin{align}
        \beta & > \frac{1}{2} - \frac{1}{2H}, \label{HBIGMLFourPointStochasticSewingCorollaryAssumption1} \\
        1 +H(\beta-1) + \tau \nu & > 1, \label{HBIGMLFourPointStochasticSewingCorollaryAssumption2} \\
        \nu \left( H+\frac{1}{2} \right) < \sigma & <  H+\frac{1}{2} ,\label{HBIGMLFourPointStochasticSewingCorollaryAssumption3} \\
        1 + H(\beta-1) + \tau \nu & > \sigma. \label{HBIGMLFourPointStochasticSewingCorollaryAssumption4}
    \end{align}
    Let $\varepsilon> 0$ be such that
    \begin{align}
         \varepsilon & < 1 + (\beta - 1/2)H, \label{HBIGMLFourPointStochasticSewingCorollaryCondEps1} \\
         \varepsilon & < \sigma .\label{HBIGMLFourPointStochasticSewingCorollaryCondEps2}
    \end{align}
    Then there exists $C = C(m,\beta,\tau,\nu,\varepsilon) > 0$ such that for all $(s,t) \in \Delta_{[0,1]}$, $\lambda >1$, we have
    \begin{equation} \label{HBIGMLFourPointStochasticSewingCorollaryConclusion}
        \begin{split}
            & \left \lVert  \int_s^t   M_{\lambda}(t-r) \left( f(X_r) - f(\widetilde{Y}_r)\right) dr \right \rVert_{L_m(\Omega)} \le \\
            & \qquad \qquad C \|f\|_{\mathcal{C}^{\beta}} (t-s)^{\varepsilon} \lambda^{-\frac{1 + (\beta-1/2)H - \varepsilon}{H+1/2}} \|X-\widetilde{Y} \|^{1/2}_{\mathcal{C}^0_t L^m_{\omega}([s,t])} \\
            & \qquad \qquad + C \|f\|_{\mathcal{C}^{\beta}} (t-s)^{\varepsilon} \lambda^{-\frac{\sigma - \varepsilon}{H+1/2}} \|X-\widetilde{Y} \|^{1-\nu}_{\mathcal{C}^0_t L^m_{\omega}([s,t])} \left( [\varphi]_{\mathcal{C}^{\tau}_t L^m_{\omega}([s,t])} + [\psi]_{\mathcal{C}^{\tau}_t L^m_{\omega}([s,t])} \right)^{\nu}.
        \end{split}
    \end{equation}
\end{corollary}

\begin{proof}
    Notice that conditions (\ref{HBIGFourPointStochasticSewingPropositionCondition1}) and (\ref{HBIGFourPointStochasticSewingPropositionCondition2}) are satisfied. By Proposition \ref{HBIGFourPointStochasticSewingProposition}, there exists $C = C(m,\beta,\tau,\nu) > 0$ such that for all $(s,t) \in \Delta_{[0,1]}$ we have
    \begin{equation} \label{HBIGMLFourPointStochasticSewingCorollaryProofStocSew}
        \begin{split}
            & \left \lVert  \int_s^t  \left(f(X_r) - f(\widetilde{Y}_r)\right) dr \right \rVert_{L_m(\Omega)} \le \\
            & \qquad \qquad C \|f\|_{\mathcal{C}^{\beta}} (t-s)^{1 + (\beta-1/2)H} \|X-\widetilde{Y} \|^{1/2}_{\mathcal{C}^0_t L^m_{\omega}([s,t])} \\
            & \qquad \qquad + C \|f\|_{\mathcal{C}^{\beta}} (t-s)^{\sigma} \|X-\widetilde{Y} \|^{1-\nu}_{\mathcal{C}^0_t L^m_{\omega}([s,t])} \left( [\varphi]_{\mathcal{C}^{\tau}_t L^m_{\omega}([s,t])} + [\psi]_{\mathcal{C}^{\tau}_t L^m_{\omega}([s,t])} \right)^{\nu}
        \end{split}
    \end{equation}
    where we used $(t-s)^{1+H(\beta-1) + \tau \nu} \le (t-s)^{\sigma}$  by inequality (\ref{HBIGMLFourPointStochasticSewingCorollaryAssumption4}). Fix $\varepsilon >0$ such that (\ref{HBIGMLFourPointStochasticSewingCorollaryCondEps1}) and (\ref{HBIGMLFourPointStochasticSewingCorollaryCondEps2}) hold. Fix $(s,t) \in \Delta_{[0,1]}$. By integration by parts, we have
    \begin{equation*}
        \begin{split}
            \int_s^t M_{\lambda}(t-r) \left( f(X_r) - f(\widetilde{Y}_r) \right)dr & = M_{\lambda}(t-s) \int_s^t \left( f(X_r) - f(\widetilde{Y}_r) \right) dr \\
            & \qquad - \int_s^t M'_{\lambda}(t-r) \int_r^t \left( f(X_v) - f(\widetilde{Y}_v) \right)dv \ dr.
        \end{split}
    \end{equation*}
    Denoting $\delta = t-s$, we deduce
    \begin{equation*}
        \begin{split}
            & \left \lVert \int_s^t M_{\lambda}(t-r) \left( f(X_r) - f(\widetilde{Y}_r) \right) dr \right \rVert_{L^m(\Omega)} \\
            & \qquad \le  C \|f\|_{\mathcal{C}^{\beta}} (t-s)^{\varepsilon} \left( \delta^{1+(\beta-1/2)H- \varepsilon} |M_{\lambda}(\delta)| + \int_0^\delta |M_{\lambda}'(r)|  r^{1+(\beta-1/2)H- \varepsilon} dr \right) \|X-\widetilde{Y} \|^{1/2}_{\mathcal{C}^0_t L^m_{\omega}([s,t])} \\
            & \qquad \qquad + C \|f\|_{\mathcal{C}^{\beta}} (t-s)^{\varepsilon} \left( \delta^{\sigma- \varepsilon} |M_{\lambda}(\delta)| + \int_0^\delta |M_{\lambda}'(r)|  r^{\sigma- \varepsilon} dr \right) \|X-\widetilde{Y} \|^{1-\nu}_{\mathcal{C}^0_t L^m_{\omega}([s,t])} \\
            & \qquad \qquad \qquad \qquad \times \left( [\varphi]_{\mathcal{C}^{\tau}_t L^m_{\omega}([s,t])} + [\psi]_{\mathcal{C}^{\tau}_t L^m_{\omega}([s,t])} \right)^{\nu}.
        \end{split}
    \end{equation*}
    Moreover, notice that since $\beta < 0$ and by assumption (\ref{HBIGMLFourPointStochasticSewingCorollaryAssumption1}) and (\ref{HBIGMLFourPointStochasticSewingCorollaryCondEps1})
    \begin{equation*}
        0 < 1+ (\beta-1/2)H - \varepsilon < H +1/2
    \end{equation*}
    and by (\ref{HBIGMLFourPointStochasticSewingCorollaryAssumption3}) and (\ref{HBIGMLFourPointStochasticSewingCorollaryCondEps2})
    \begin{equation*}
        0 < \sigma - \varepsilon < H +1/2.
    \end{equation*}
    So applying Lemma \ref{HBIGFracionalPushLemmaK1Estimation} with $\theta = 1 + (\beta-1/2)H - \varepsilon$ and $\theta = \sigma - \varepsilon$ proves (\ref{HBIGMLFourPointStochasticSewingCorollaryConclusion}) with a constant depending on $\varepsilon$.\\
\end{proof}

\begin{remark}
    Unlike the exponential case, no monotonicity or positivity of the kernel is used. The proof only uses Lemma (\ref{HBIGFracionalPushLemmaK1Estimation}).
\end{remark}
Let us consider now an estimate for the $b-g$ difference part.
\begin{corollary} \label{HBIGDifferenceStochSewingCorollary}
    Let $m \ge 2$, $\beta < 0$ and $f : \mathbb{R}^d \longrightarrow \mathbb{R}$ be a bounded continuous function. Denote $\tau = 1 + \beta H$. Assume that
    \begin{equation} \label{HBIGDifferenceStochSewingCorollaryAssumption}
         \beta > \frac{1}{2} - \frac{1}{2H}.
    \end{equation}
    Let $\varepsilon > 0$ be such that
    \begin{align}
        \varepsilon & < 1+ \beta H, \label{HBIGDifferenceStochSewingCorollaryCondEps1} \\
        \varepsilon & < 1 .\label{HBIGDifferenceStochSewingCorollaryCondEps2}
    \end{align}
    Then there exists $C = C(m,\beta,\varepsilon) > 0$ such that for all $(s,t) \in \Delta_{[0,1]}$, $\lambda >1$, we have
    \begin{equation} \label{HBIGDifferenceStochSewingCorollaryConclusion}
            \left \lVert  \int_s^t   M_{\lambda}(t-r)  f(X_r) dr \right \rVert_{L_m(\Omega)} \le C \|f\|_{\mathcal{C}^{\beta}} (t-s)^{\varepsilon} \lambda^{-\frac{1 + \beta H - \varepsilon}{H+1/2}}  + C \|f\|_{\mathcal{C}^{\beta}} (t-s)^{\varepsilon} \lambda^{-\frac{1 - \varepsilon}{H+1/2}}  [\varphi]_{\mathcal{C}^{\tau}_t L^m_{\omega}([s,t])}.
    \end{equation}
\end{corollary}

\begin{proof}
    By assumption (\ref{HBIGDifferenceStochSewingCorollaryAssumption}), we have $\beta  \in \left(-\frac{1}{2H},0\right)$ and $\beta > 1 - \frac{\tau}{H}$. By \cite[Lemma 3.6]{butkovskyMytnik} (that still holds when $H \in \left(1/2,1\right)$) with $\mathbf{D} = \{ 0\}$, $s_t(0) = 1$ and $w=1$, there exists $C = C(m,\beta, \tau) >0$ such that for all $(s,t) \in \Delta_{[0,1]}$, we have
    \begin{equation*}
        \left \lVert  \int_s^t  f(X_r) dr \right \rVert_{L_m(\Omega)} \le C \|f\|_{\mathcal{C}^{\beta}} (t-s)^{1+\beta H} + C \|f\|_{\mathcal{C}^{\beta}} (t-s)^{1+(\beta-1) H + \tau} [\varphi]_{\mathcal{C}^{\tau}_t L^m_{\omega}([s,t])}.
    \end{equation*}
    Since $1+(\beta-1)H + \tau > 1$, we deduce that for all $(s,t) \in \Delta_{[0,1]}$,
    \begin{equation*}
        \left \lVert  \int_s^t  f(X_r) dr \right \rVert_{L_m(\Omega)} \le C \|f\|_{\mathcal{C}^{\beta}} (t-s)^{1+\beta H} + C \|f\|_{\mathcal{C}^{\beta}} (t-s) [\varphi]_{\mathcal{C}^{\tau}_t L^m_{\omega}([s,t])}.
    \end{equation*}
    Fix $\varepsilon >0$ such that (\ref{HBIGDifferenceStochSewingCorollaryCondEps1}) and (\ref{HBIGDifferenceStochSewingCorollaryCondEps2}) hold. Now fix $(s,t) \in \Delta_{[0,1]}$. Assume first that $f$ is smooth and bounded. Exactly as in the proof of Corollary \ref{HBIGMLFourPointStochasticSewingCorollary}, integration by parts yields
    \begin{equation*}
            \int_s^t M_{\lambda}(t-r) f(X_r)dr = M_{\lambda}(t-s) \int_s^t f(X_r) dr  - \int_s^t M'_{\lambda}(t-r) \int_r^t  f(X_v) dv \ dr.
    \end{equation*}
    Denoting $\delta = t-s$, we deduce
    \begin{equation*}
        \begin{split}
            \left \lVert \int_s^t M_{\lambda}(t-r)  f(X_r)  dr \right \rVert_{L^m(\Omega)} &\le C  \|f\|_{\mathcal{C}^{\beta}} (t-s)^{\varepsilon} \left( \delta^{1+\beta H - \varepsilon} |M_{\lambda}(\delta)| + \int_0^\delta |M_{\lambda}'(r)|  r^{1+\beta H - \varepsilon} dr \right)  \\
            & \quad + C \|f\|_{\mathcal{C}^{\beta}} (t-s)^{\varepsilon} \left( \delta^{1-\varepsilon} |M_{\lambda}(\delta)| + \int_0^\delta |M_{\lambda}'(r)|  r^{1-\varepsilon} dr \right)  [\varphi]_{\mathcal{C}^{\tau}_t L^m_{\omega}([s,t])} 
        \end{split}
    \end{equation*}
    Moreover, using assumptions (\ref{HBIGDifferenceStochSewingCorollaryAssumption}), (\ref{HBIGDifferenceStochSewingCorollaryCondEps1}) and (\ref{HBIGDifferenceStochSewingCorollaryCondEps2}) we have
    \begin{equation*}
        \begin{split}
            0 < 1+ \beta H - \varepsilon & < H + 1/2, \\
            0 < 1 - \varepsilon & < H + 1/2.
        \end{split}
    \end{equation*}
    Applying Lemma \ref{HBIGFracionalPushLemmaK1Estimation} with $\theta = 1 + \beta H - \varepsilon$ and $\theta = 1 - \varepsilon$ proves (\ref{HBIGDifferenceStochSewingCorollaryConclusion}).
\end{proof}

The following lemma now gives a weak estimate for the $L^2_{\omega} \mathcal{C}^0_t$ norm of $X-\widetilde{Y}$ (i.e. with a $-\varepsilon$ exponent over $\lambda$) and a stronger estimate for the $\mathcal{C}^0_t L^m_{\omega}$-norm (i.e. with a $-1-\varepsilon$ exponent over $\lambda$).

\begin{lemma} \label{HBIGFracPushLemma4.4}
    Let $\nu \in (1/2,1)$, $\tau$ and $\sigma$ as in Lemma \ref{HBIGFractionalPushLemmaAdmissibleParameters}. For any $\varepsilon \in (0,\frac{1}{2})$ such that
    \begin{align}
        8 \varepsilon & < \frac{2(1 + (\alpha-1/2)H)}{H+1/2}-1, \label{HBIGFracPushLemma4.4ProofAssumptionEps1} \\
        8 \varepsilon & <  \frac{\sigma}{ (H+1/2)} - \nu ,\label{HBIGFracPushLemma4.4ProofAssumptionEps2} \\
        2\varepsilon & < 1 + H(\alpha-1) + \tau \nu .\label{HBIGFracPushLemma4.4ProofAssumptionEps3} 
    \end{align}
    then there exist constants $C, C_0 > 1$ such that for any
    \begin{equation} \label{HBIGFracPushLemma4.4ConditionLambda}
        \lambda > C_0(1 + \|g \|_{\mathcal{C}^\alpha}^{\frac{6}{\varepsilon}} + \|b \|_{\mathcal{C}^\alpha}^{\frac{6}{\varepsilon}})
    \end{equation}
    one has the following $\mathcal{C}^0_t L^2_{\omega}$ estimate
    \begin{equation} \label{HBIGFracPushLemma4.4Conclusion1}
        \| X-\widetilde{Y}\|_{\mathcal{C}^0_t L^2_{\omega}([0,1])} \le C (|x-y| + \|b-g\|_{\mathcal{C}^{\alpha-\varepsilon}}) + C \lambda^{-1-2\varepsilon}
    \end{equation}
    and the following pathwise estimate
    \begin{equation} \label{HBIGFracPushLemma4.4Conclusion2}
        \left \lVert \sup_{t \in [0,1]} |X_t - \widetilde{Y}_t| \right \rVert_{L_2(\Omega)} \le C \Theta [\lambda^{-\varepsilon} + (|x-y|+\|b-g\|_{\mathcal{C}^{\alpha - \varepsilon}})^{1-\nu} + \lambda(|x-y|+\|b-g\|_{\mathcal{C}^{\alpha - \varepsilon}})],
    \end{equation}
    where $\Theta := 1 + \|g\|_{\mathcal{C}^\alpha}^3 + \|b\|_{\mathcal{C}^\alpha}^3 $.
\end{lemma}

\begin{proof}
    \textbf{Step 1: choice of parameters and regularisation.} We proceed similarly as in previous subsections. Fix $\varepsilon \in (0,\frac{1}{2})$ such that (\ref{HBIGFracPushLemma4.4ProofAssumptionEps1}), (\ref{HBIGFracPushLemma4.4ProofAssumptionEps2}) and (\ref{HBIGFracPushLemma4.4ProofAssumptionEps3}) hold. Denote $m := \frac{3}{\varepsilon} \ge 2$ and $b_n = G_{1/n}^d b$ for $n \in \mathbb{N}$.
    
    \textbf{Step 2: Mittag-Leffler resolvent representation.} To simplify the proof, denote $Z = X-\widetilde{Y}$. By definition of $X$ and $\widetilde{Y}$, we have
    \begin{equation} \label{HBIGFracPushLemma4.4ProofZNonKernelEquation}
        Z_t + \lambda (I_{0^+}^{H+1/2} Z)_t = F_t,
    \end{equation}
    where $F_t = x-y + \int_0^t (g(X_r) - g(\widetilde{Y}_r))dr +\varphi_t - \varphi_0 - \int_{0}^t g(X_r) dr$. Now, for any $n \in \mathbb{N}$, define
    \begin{equation*}
        F^n_t :=  x-y + \int_0^t \left( b^n(X_r)-g(\widetilde{Y}_r) \right) dr.
    \end{equation*}
    By definition of a solution to \ref{singularSDE},
    \begin{equation*}
        F^n \xrightarrow[]{n \longrightarrow \infty}F, \qquad \text{uniformly in probability}.
    \end{equation*}
    Moreover, by Proposition \ref{HBIGFracPushKernelInversion}, the inverse operator of $Id + \lambda I_{0^+}^{H+1/2}$ is continuous on $\mathcal{C}([0,1])$. Consequently, defining $Z^n := \left(Id + \lambda I_{0^+}^{H+1/2} \right)^{-1} F^n$, we obtain
    \begin{equation*}
        Z^n \xrightarrow[n\longrightarrow \infty]{} Z, \qquad \text{uniformly in probability}.
    \end{equation*}
    since $Z = \left(Id + \lambda I_{0^+}^{H+1/2} \right)^{-1} F$. Moreover, since $F^n$ is almost surely absolutely continuous, with continuous derivative, Proposition \ref{HBIGFracPushKernelInversion} gives
    \begin{equation} \label{HBIGFracPushLemma4.4ProofZnKernelEquation}
        Z^n_t = M_{\lambda}(t) (x-y) + \int_0^t M_{\lambda}(t-r) (g(X_r) - g(\widetilde{Y}_r))dr + \int_0^t M_{\lambda}(t-r) (b^n-g)(X_r) dr.
    \end{equation}
    The first two terms on the right-hand side are independent of $n$. Therefore, the convergence of $Z^n$ implies that
    \begin{equation*}
        W_t^n := \int_0^t M_{\lambda}(t-r)(b^n-g)(X_r)dr
    \end{equation*}
    converges uniformly in probability to a continuous process $W$. Defining
    \begin{equation*}
        \int_{0}^t M_{\lambda}(t-r) (b-g)(X_r)dr := W_t,
    \end{equation*}
    we obtain the representation
    \begin{equation} \label{HBIGFracPushLemma4.4ProofZKernelEquation}
        X_t-\widetilde{Y}_t = M_{\lambda}(t) (x-y) + \int_0^t M_{\lambda}(t-r)  (g(X_r) - g(\widetilde{Y}_r))dr + \int_{0}^t M_{\lambda}(t-r) (b-g)(X_r)dr,
    \end{equation}
    where the last integral is understood as the uniform-in-probability limit of the regularised integrals.
    
    \textbf{Step 3: a $\mathcal{C}^0_t L^m_{\omega}$ estimate.} By Corollary \ref{HBIGMLFourPointStochasticSewingCorollary} with $\beta = \alpha$ and $f = g$, there exists $C = C(m, \alpha, \tau, \nu, \varepsilon) > 0$ such that for all $(s,t) \in \Delta_{[0,1]}$, $\lambda >1$, we have
    \begin{equation*}
        \begin{split}
            & \left \lVert  \int_s^t   M_{\lambda}(t-r) \left( g(X_r) - g(\widetilde{Y}_r)\right) dr \right \rVert_{L_m(\Omega)} \le \\
            & \qquad \qquad C \|g\|_{\mathcal{C}^{\alpha}} (t-s)^{\varepsilon} \lambda^{-\frac{1 + (\alpha-1/2)H - \varepsilon}{H+1/2}} \|X-\widetilde{Y} \|^{1/2}_{\mathcal{C}^0_t L^m_{\omega}([s,t])} \\
            & \qquad \qquad + C \|g\|_{\mathcal{C}^{\alpha}} (t-s)^{\varepsilon} \lambda^{-\frac{\sigma - \varepsilon}{H+1/2}} \|X-\widetilde{Y} \|^{1-\nu}_{\mathcal{C}^0_t L^m_{\omega}([s,t])} \left( [\varphi]_{\mathcal{C}^{\tau}_t L^m_{\omega}([s,t])} + [\psi]_{\mathcal{C}^{\tau}_t L^m_{\omega}([s,t])} \right)^{\nu}.
        \end{split}
    \end{equation*}
    By Corollary \ref{HBIGDifferenceStochSewingCorollary} with $\beta = \alpha - \varepsilon$ and $f = b^n-g$, there exists $C = C(m, \alpha, \varepsilon) > 0$ such that for all $(s,t) \in \Delta_{[0,1]}$, $\lambda >1$, we have
    \begin{equation*}
        \begin{split}
            \left \lVert  \int_s^t   M_{\lambda}(t-r)  (b^n-g)(X_r) dr \right \rVert_{L_m(\Omega)} & \le C \|b^n-g\|_{\mathcal{C}^{\alpha-\varepsilon}} (t-s)^{\varepsilon} \lambda^{-\frac{1 + (\alpha-\varepsilon) H - \varepsilon}{H+1/2}}  \\
            & \qquad + C \|b^n-g\|_{\mathcal{C}^{\alpha-\varepsilon}} (t-s)^{\varepsilon} \lambda^{-\frac{1 - \varepsilon}{H+1/2}}  [\varphi]_{\mathcal{C}^{\tau}_t L^m_{\omega}([s,t])}.
        \end{split}
    \end{equation*}
    Then, similarly to \cite[p.35]{butkovskyMytnik},
    \begin{equation*}
        [\varphi]_{\mathcal{C}^{\tau}_t L^m_{\omega}([0,1])} \le C (1 + \|b \|_{\mathcal{C}^{\alpha}}^2), \qquad [\psi]_{\mathcal{C}^{\tau}_t L^m_{\omega}([0,1])} \le C (1 + \|g \|^2_{\mathcal{C}^{\alpha}})(1 + \lambda \| X- \widetilde{Y}\|_{\mathcal{C}^0_t L^m_{\omega}([0,1])}).
    \end{equation*}
    Using formula (\ref{HBIGFracPushLemma4.4ProofZnKernelEquation}) yields
    \begin{equation*}
        \begin{split}
            \| Z^n_t \|_{L_m(\Omega)} & \le |x-y| |M_{\lambda}(t)| +  C \|g\|_{\mathcal{C}^{\alpha}}  \lambda^{-\frac{1 + (\alpha-1/2)H - \varepsilon}{H+1/2}} \|Z \|^{1/2}_{\mathcal{C}^0_t L^m_{\omega}([0,1])} \\
            & \qquad + C \|g\|_{\mathcal{C}^{\alpha}} (1+\|b\|_{\mathcal{C}^{\alpha}}^2 +\|g\|_{\mathcal{C}^{\alpha}}^2)  \lambda^{-\frac{\sigma - \varepsilon}{H+1/2}} \|Z\|^{1-\nu}_{\mathcal{C}^0_t L^m_{\omega}([0,1])} \left( 1 + \lambda^{\nu} \|Z\|_{\mathcal{C}^0_t L^m_{\omega}([0,1])}^{\nu} \right)\\
            & \qquad  + C \|b^n-g\|_{\mathcal{C}^{\alpha-\varepsilon}}  \lambda^{-\frac{1 + (\alpha-\varepsilon) H - \varepsilon}{H+1/2}} + C \|b^n-g\|_{\mathcal{C}^{\alpha-\varepsilon}} (1 + \|b \|_{\mathcal{C}^{\alpha}}^2) \lambda^{-\frac{1 - \varepsilon}{H+1/2}}, 
        \end{split}
    \end{equation*}
    for $C = C(m,\alpha,\tau,\nu,\varepsilon) >0$. Lemma \ref{HBIGFracionalPushLemmaK1Estimation} with $\theta = 0$ gives $\sup_{t \ge 0} |M_{\lambda}(t)| \le C_H$ and Young's inequality implies
    \begin{equation*}
        \begin{split}
            \lambda^{-\frac{1+(\alpha-1/2)H}{H+1/2} + 2 \varepsilon} \|Z\|_{\mathcal{C}^0_t L^m_{\omega}([0,1])}^{1/2} & \le \lambda^{-\frac{2(1+(\alpha-1/2)H)}{H+1/2} + 4 \varepsilon} + \|Z\|_{\mathcal{C}^0_t L^m_{\omega}([0,1])}.
        \end{split}
    \end{equation*}
    Moreover,
    \begin{equation*}
        \begin{split}
            \lambda^{-\frac{\sigma}{H+1/2} + 2\varepsilon} \|Z\|_{\mathcal{C}^0_t L^m_{\omega}([0,1])}^{1-\nu} & \le \lambda^{-\frac{\sigma}{\nu(H+1/2)} + \frac{2\varepsilon}{\nu}} + \|Z\|_{\mathcal{C}^0_t L^m_{\omega}([0,1])}
        \end{split}
    \end{equation*}
    and using assumptions on $\varepsilon$ (\ref{HBIGFracPushLemma4.4ProofAssumptionEps1}) and (\ref{HBIGFracPushLemma4.4ProofAssumptionEps2}), we deduce using Fatou's lemma and letting $n \xrightarrow[]{} \infty$,
    \begin{equation} \label{HBIGFracPushLemma4.4ProofEstimationZtmZs}
        \begin{split}
            \| Z_t \|_{L_m(\Omega)} & \le C |x-y| +  C \|g\|_{\mathcal{C}^{\alpha}} (1+ \|g\|^2_{\mathcal{C}^{\alpha}} + \|b\|^2_{\mathcal{C}^{\alpha}}) \lambda^{-1 - 3\varepsilon} \\
            & \quad  +  C \|g\|_{\mathcal{C}^{\alpha}}(1+ \|g\|^2_{\mathcal{C}^{\alpha}} + \|b\|^2_{\mathcal{C}^{\alpha}})  \lambda^{-\varepsilon} \|Z \|_{\mathcal{C}^0_t L^m_{\omega}([0,1])} + C \|b-g\|_{\mathcal{C}^{\alpha-\varepsilon}}  (1 + \|b\|^2_{\mathcal{C}^{\alpha}})  \lambda^{-\varepsilon},
        \end{split}
    \end{equation}
    so taking the sup over $t$ in (\ref{HBIGFracPushLemma4.4ProofEstimationZtmZs}) yields
    \begin{equation*}
        \| Z\|_{\mathcal{C}^0_t L^m_{\omega}([0,1])} \le C |x-y| + C \Theta \lambda^{-1-3\varepsilon} + C \Theta \lambda^{-\varepsilon} \|Z \|_{\mathcal{C}^0_t L^m_{\omega}([0,1])} + C \Theta \lambda^{-\varepsilon} \|b-g\|_{\mathcal{C}^{\alpha-\varepsilon}}
    \end{equation*}
    and since $\|Z \|_{\mathcal{C}^0_t L^m_{\omega}([0,1])} < \infty$, we have for any $\lambda > 1$ such that $C \Theta \lambda^{-\frac{\varepsilon}{2}} \le \frac{1}{2}$,
    \begin{equation} \label{HBIGFracPushLemma4.4ProofEstimationZC0Lm}
        \| Z\|_{\mathcal{C}^0_t L^m_{\omega}([0,1])} \le C (|x-y| + \|b-g\|_{\mathcal{C}^{\alpha-\varepsilon}}) + C \lambda^{-1-2\varepsilon}
    \end{equation}
    and we get (\ref{HBIGFracPushLemma4.4Conclusion1}).

    \textbf{Step 4: a $\mathcal{C}^\varepsilon L_m$ estimate.} This is the fractional analogue of the starting point of Step 4 in the proof of \cite[Lemma 4.4]{butkovskyMytnik}. Here the kernel $M_{\lambda}$ is not a semigroup and we can't easily handle a term involving $M_{\lambda}(t-r) - M_{\lambda}(s-r)$.
    
    Instead, we use the following property $I_{0^+}^{H+1/2} = I_{0+}^1 I_{0^+}^{H-1/2}$. Since $Z$ is continuous, we have for all $(s,t) \in \Delta_{[0,1]}$
    \begin{equation*}
        (I_{0^+}^{H+1/2}Z)_t - (I_{0^+}^{H+1/2}Z)_s = \int_s^t (I_{0^+}^{H-1/2}Z)_r  dr.
    \end{equation*}
    Moreover, for every $r \in [0,1]$,
    \begin{equation*}
        \left \lVert(I_{0^+}^{H-1/2}Z)_r\right \rVert_{L_m(\Omega)} \le \frac{r^{H-1/2}}{\Gamma(H+1/2)} \|Z\|_{\mathcal{C}^0_t L^m_{\omega}([0,1])}  \le  c_H \|Z\|_{\mathcal{C}^0_t L^m_{\omega}([0,1])},
    \end{equation*}
    for $c_H$ depending only on $H$. Consequently,
    \begin{equation*}
        \lambda \left \lVert (I_{0^+}^{H+1/2}Z)_t - (I_{0^+}^{H+1/2}Z)_s \right \rVert_{L_m(\Omega)} \le c_H  \lambda (t-s)  \|Z\|_{\mathcal{C}^0_t L^m_{\omega}([0,1])}.
    \end{equation*}
    By Proposition \ref{HBIGFourPointStochasticSewingProposition} and with similar arguments as before, there exists $C = C(m, \alpha, \tau, \nu) > 0$ such that for all $(s,t) \in \Delta_{[0,1]}$
    \begin{equation*}
        \begin{split}
            & \left \lVert  \int_s^t  \left(g(X_r) - g(\widetilde{Y}_r)\right) dr \right \rVert_{L_m(\Omega)} \le \\
            & \qquad \qquad C \|g\|_{\mathcal{C}^{\alpha}} (t-s)^{1 + (\alpha-1/2)H} \|Z \|^{1/2}_{\mathcal{C}^0_t L^m_{\omega}([0,1])} \\
            & \qquad \qquad \qquad + C \|g\|_{\mathcal{C}^{\alpha}} (1 + \|g\|^2_{\mathcal{C}^{\alpha}} + \|b\|^2_{\mathcal{C}^{\alpha}}) (t-s)^{1 +H(\alpha-1) + \tau \nu} \|Z \|^{1-\nu}_{\mathcal{C}^0_t L^m_{\omega}([0,1])}  \\
            & \qquad \qquad \qquad  + C \|g\|_{\mathcal{C}^{\alpha}} (1 + \|g\|^2_{\mathcal{C}^{\alpha}} + \|b\|^2_{\mathcal{C}^{\alpha}}) (t-s)^{1 +H(\alpha-1) + \tau \nu} \lambda^{\nu}  \|Z \|_{\mathcal{C}^0_t L^m_{\omega}([0,1])}.
        \end{split}
    \end{equation*}
    Moreover, by \cite[Lemma 3.6]{butkovskyMytnik}, there exists $C = C(m, \alpha, \tau) >0$ such that for any $n \in \mathbb{N}$ and all $(s,t) \in \Delta_{[0,1]}$, we have
    \begin{equation*}
        \left \lVert  \int_s^t  (b^n-g)(X_r) dr \right \rVert_{L_m(\Omega)} \le C \|b^n-g\|_{\mathcal{C}^{\alpha - \varepsilon}} (t-s)^{1+(\alpha - \varepsilon) H} \left(1  +  (t-s)^{ \tau-H} [\varphi]_{\mathcal{C}^{\tau}_t L^m_{\omega}([0,1])} \right),
    \end{equation*}
    so that
    \begin{equation*}
        \begin{split}
            & \liminf_{n \longrightarrow \infty} \left \lVert  \int_s^t  (b^n-g)(X_r) dr \right \rVert_{L_m(\Omega)} \le \\
            & \qquad \qquad \qquad C \|b-g\|_{\mathcal{C}^{\alpha - \varepsilon}} (t-s)^{1+(\alpha - \varepsilon) H} + C \|b-g\|_{\mathcal{C}^{\alpha - \varepsilon}} (1+ \| b\|^2_{\mathcal{C}^{\alpha}}) (t-s)^{1+(\alpha - \varepsilon-1) H + \tau},
        \end{split}
    \end{equation*}
    so we deduce, taking (\ref{HBIGFracPushLemma4.4ProofZNonKernelEquation})
    \begin{equation} \label{HBIGFracPushLemma4.4ProofDifferenceZtmZs}
        \begin{split}
            & \|Z_t - Z_s\|_{L_m(\Omega)} \\
            & \qquad \le C \|g\|_{\mathcal{C}^{\alpha}} (t-s)^{1 + (\alpha-1/2)H} \|Z \|^{1/2}_{\mathcal{C}^0_t L^m_{\omega}([0,1])} \\
            & \qquad \qquad  + C \|g\|_{\mathcal{C}^{\alpha}} (1 + \|g\|^2_{\mathcal{C}^{\alpha}} + \|b\|^2_{\mathcal{C}^{\alpha}}) (t-s)^{1 +H(\alpha-1) + \tau \nu} \|Z \|^{1-\nu}_{\mathcal{C}^0_t L^m_{\omega}([0,1])}  \\
            & \qquad \qquad   + C \|g\|_{\mathcal{C}^{\alpha}} (1 + \|g\|^2_{\mathcal{C}^{\alpha}} + \|b\|^2_{\mathcal{C}^{\alpha}}) (t-s)^{1 +H(\alpha-1) + \tau \nu} \lambda^{\nu}  \|Z \|_{\mathcal{C}^0_t L^m_{\omega}([0,1])} \\
            & \qquad \qquad  + C \|b-g\|_{\mathcal{C}^{\alpha - \varepsilon}} (t-s)^{1+(\alpha-\varepsilon) H} + C \|b-g\|_{\mathcal{C}^{\alpha - \varepsilon}} (1+ \| b\|^2_{\mathcal{C}^{\alpha}}) (t-s)^{1+(\alpha-\varepsilon-1) H + \tau} \\
            & \qquad \qquad  +C \lambda (t-s) \|Z\|_{\mathcal{C}^0_t L^m_{\omega}([0,1])} \\
            & \qquad \le C \Theta (t-s)^{\varepsilon}
            \Bigl( \|Z\|^{1/2}_{\mathcal{C}^0_t L^m_{\omega}([0,1])}
            + \|Z\|^{1-\nu}_{\mathcal{C}^0_t L^m_{\omega}([0,1])}
            + \lambda^{\nu} \|Z\|_{\mathcal{C}^0_t L^m_{\omega}([0,1])} \\
            & \qquad \qquad \qquad \qquad \qquad
            + \lambda \|Z\|_{\mathcal{C}^0_t L^m_{\omega}([0,1])}
            + \|b-g\|_{\mathcal{C}^{\alpha-\varepsilon}} \Bigr),
        \end{split}
    \end{equation}
    where we noticed that assumption (\ref{HBIGFracPushLemma4.4ProofAssumptionEps1}) implies
    \begin{equation*}
        \varepsilon < 1 + (\alpha-1/2)H
    \end{equation*}
    and assumption (\ref{HBIGFracPushLemma4.4ProofAssumptionEps3}) implies
    \begin{equation*}
        1 + (\alpha-1)H + \tau \nu > \varepsilon, \qquad 1 + (\alpha- \varepsilon-1)H + \tau > \varepsilon.
    \end{equation*}
    Now by (\ref{HBIGFracPushLemma4.4ProofEstimationZC0Lm}), we have
    \begin{align*}
        \|Z \|_{\mathcal{C}^0_t L^m_{\omega}([0,1])} & \le C (|x-y|+\|b-g\|_{\mathcal{C}^{\alpha - \varepsilon}}) + C \lambda^{-1-2\varepsilon},\\
        \|Z \|_{\mathcal{C}^0_t L^m_{\omega}([0,1])}^{1/2} & \le C (|x-y|+\|b-g\|_{\mathcal{C}^{\alpha - \varepsilon}})^{1/2} + C \lambda^{-\frac{1}{2}-\varepsilon}, \\
        \|Z \|_{\mathcal{C}^0_t L^m_{\omega}([0,1])}^{1-\nu} & \le C (|x-y|+\|b-g\|_{\mathcal{C}^{\alpha - \varepsilon}})^{1-\nu} + C \lambda^{-(1+2\varepsilon)(1-\nu)}.
    \end{align*}
    whenever $|x-y|+\|b-g\|_{\mathcal{C}^{\alpha - \varepsilon}} \le 1$. So inserting those estimates inside (\ref{HBIGFracPushLemma4.4ProofDifferenceZtmZs}), we get
    \begin{equation*}
        \|Z_t - Z_s\|_{L_m(\Omega)} \le  C \Theta (t-s)^{\varepsilon} \left[ 
        \begin{aligned}
            & \lambda^{-\varepsilon} + (|x-y|+\|b-g\|_{\mathcal{C}^{\alpha - \varepsilon}})^{1/2}  \\
            & +(|x-y|+\|b-g\|_{\mathcal{C}^{\alpha - \varepsilon}})^{1-\nu} + \lambda(|x-y|+\|b-g\|_{\mathcal{C}^{\alpha - \varepsilon}})
        \end{aligned} 
        \right].
    \end{equation*}

    \textbf{Step 5: a pathwise supremum estimate.} By choice of $m$, we have $0 < \varepsilon - \frac{1}{m}$, so by Kolmogorov's continuity theorem, we have
    \begin{equation*}
        \left \lVert \sup_{t \in [0,1]} |X_t - \widetilde{Y}_t| \right \rVert_{L_2(\Omega)} \le C \Theta \left[
        \begin{aligned}
            & \lambda^{-\varepsilon} + (|x-y|+\|b-g\|_{\mathcal{C}^{\alpha - \varepsilon}})^{1/2} \\ 
            & + (|x-y|+\|b-g\|_{\mathcal{C}^{\alpha - \varepsilon}})^{1-\nu} + \lambda(|x-y|+\|b-g\|_{\mathcal{C}^{\alpha - \varepsilon}})
        \end{aligned}
        \right],
    \end{equation*}
    and since $\nu \in (1/2,1)$, we get (\ref{HBIGFracPushLemma4.4Conclusion2}).
\end{proof}

The next lemma then controls the distance in total variation between $(Y,B^H)$ and $(\widetilde{Y},\widetilde{B}^H)$ by the $\mathcal{C}^0_t L^2_{\omega}$-norm of $X-\widetilde{Y}$, a similar bound than in the case $H < 1/2$.

\begin{lemma} \label{HBIGFracPushLemma4.3}
    There exists a constant $C > 0$ such that
    \begin{equation} \label{HBIGFracPushLemma4.3Conclusion}
        d_{TV}(\Law_{\mathbb{P}}(Y,B^H),\Law_{\mathbb{P}}(\widetilde{Y},\widetilde{B}^H)) \le  C \lambda \left \lVert  X-\widetilde{Y} \right \rVert_{\mathcal{C}^0_t L^2_{\omega}([0,1])}.
    \end{equation}
\end{lemma}

\begin{proof}
    We follow the same ideas as in \cite{butkovskyMytnik}, applying the Girsanov theorem (Theorem \ref{HBIGFractionalPushGirsanovLikeLemma}) in the range $H \in (1/2,1)$. Define
    \begin{equation*}
        v_t = \left( K_H^{-1}h \right)_t, \qquad h_t = \lambda \left( I_{0^+}^{H+\frac{1}{2}} (X- \widetilde{Y}) \right)_t
    \end{equation*}
    and the modified fBM
    \begin{equation*}
        \widetilde{B}_t^H := B^H_t + h_t, \qquad t \in [0,1].
    \end{equation*}
    Now, for the localization argument, the pointwise truncation $v_t \mathbbm{1}_{|v_t| \le N}$ used in \cite{butkovskyMytnik} is not successful here. The available estimate is an $L^2$-estimate and does not imply that $v$ is bounded in time. Instead, for $N \ge 1$, define the stopping time
    \begin{equation*}
        \tau_{N} := \inf \Bigg  \{ t \in [0,1], \quad \int_0^t |v_r|^2 dr\ge N^2 \Bigg\} \wedge 1
    \end{equation*}
    and define the truncated modified fBM
    \begin{equation*}
        v^N_t = v_t \mathbbm{1}_{t < \tau_N}, \qquad h^N_t = (K_H v^N)_t, \qquad \widetilde{B}^{H,N}_t = B^H_t + h_t^N.
    \end{equation*}
    Notice that $v^N$ is progressively measurable and
    \begin{equation*}
        \int_0^1 |v_r^N|^2 dr \le N^2 \qquad \text{a.s.}
    \end{equation*}
    Consequently Novikov's condition of Theorem \ref{HBIGFractionalPushGirsanovLikeLemma} is verified and $\widetilde{B}^{H,N}$ is a fBM under the probability measure $\widetilde{\mathbb{P}}^{N}$ such that
    \begin{equation*}
        \frac{d\widetilde{\mathbb{P}}^N}{d\mathbb{P}} = \exp{\left( -\int_0^1 v^N_r dW_r - \frac{1}{2} \int_0^1 |v^N_r|^2dr\right)}.
    \end{equation*}
    Let $\widetilde{Y}^{N}$ be a strong solution to $SDE(y;g)$ on the space $(\Omega, \mathcal{F}, \widetilde{\mathbb{P}}^N)$. We have
    \begin{equation} \label{HBIGFracPushLemma4.3LemmaKHApplication}
        \begin{split}
            d_{TV}(\Law_{\mathbb{P}}(Y,B^H), \Law_{\mathbb{P}}(\widetilde{Y}^N, \widetilde{B}^{H,N})) & \le \left( \int_0^1 \mathbb{E}^{\mathbb{P}} |v_r^N|^2dr \right)^{1/2} \\
            & \le N \wedge \left( \lambda \left \lVert \|  K_H^{-1}  \left( I_{0^+}^{H+\frac{1}{2}}(X-\widetilde{Y}) \right) \|_{L^2(0,1)} \right \rVert_{L_2(\Omega)} \right)\\
            & \le C_H \left( N  \wedge \left( \lambda \left \lVert \|X-\widetilde{Y}\|_{L^2(0,1)} \right \rVert_{L_2(\Omega)} \right) \right) \\
            & \le C_H \left( N  \wedge \left( \lambda \left \lVert X-\widetilde{Y} \right \rVert_{\mathcal{C}^0_t L^2_{\omega}([0,1])} \right) \right),
        \end{split}
    \end{equation}
    where we used Lemma \ref{HBIGFractionalPushLemmaMellinProof} and expression (\ref{HBIGExpressionKH-1}) of $K_H^{-1}$.

    Now, to bound $d_{TV}(\Law_{\mathbb{P}}(\widetilde{Y}^N, \widetilde{B}^{H,N}),\Law_{\mathbb{P}}(\widetilde{Y},\widetilde{B}^H))$, define $A_N := \Big \{ \int_0^1 |v_r|^2dr \le N^2 \Big \}$. Over $A_N$, one has $v^N=v$ almost everywhere on $[0,1]$: if the $L^2$-norm is strictly smaller than $N$, then $\tau_N = 1$ and if it is exactly $N$ and the level is reached before time $1$, the remaining integral is $0$, hence $v=0$ almost everywhere after $\tau_N$. Therefore
    \begin{equation*}
        h^N = K_H v^N = K_H v = h, \qquad \widetilde{B}^{H,N} = \widetilde{B}^H, \qquad \text{on  } A_N.
    \end{equation*}

    Let us recall that $\widetilde{Y}$ is a solution to $SDE(y;g)$ on the space $(\Omega, \mathcal{F}, \mathbb{P})$ and $\widetilde{Y}^N$ is a solution to $SDE(y;g)$ on the space $(\Omega, \mathcal{F}, \widetilde{\mathbb{P}}^N)$, so by strong uniqueness of the equation with the Lipschitz drift $g$, we obtain
    \begin{equation*}
        (\widetilde{Y}^N, \widetilde{B}^{H,N}) = (\widetilde{Y}, \widetilde{B}^H)  \qquad \text{on  } A_N,
    \end{equation*}
    hence
    \begin{equation*}
        d_{TV}(\Law_{\mathbb{P}}(\widetilde{Y}^N, \widetilde{B}^{H,N}),\Law_{\mathbb{P}}(\widetilde{Y},\widetilde{B}^H)) \le \mathbb{P}(A_N^c) = \mathbb{P} \left( \int_0^1  |v_r|^2dr > N^2 \right).
    \end{equation*}
    Using inequality (\ref{HBIGFracPushLemma4.3LemmaKHApplication}), we deduce
    \begin{equation*}
        d_{TV}(\Law_{\mathbb{P}}(\widetilde{Y}^N, \widetilde{B}^{H,N}),\Law_{\mathbb{P}}(\widetilde{Y},\widetilde{B}^H)) \le  \frac{1}{N^2} \mathbb{E}\left( \int_0^1 |v_r|^2dr \right) \le \frac{C_H \lambda^2}{N^2} \mathbb{E}\left( \int_0^1 |X_r - \widetilde{Y}_r|^2 dr \right) \xrightarrow[N \longrightarrow \infty]{} 0.
    \end{equation*}
    The triangle inequality allows us to conclude that (\ref{HBIGFracPushLemma4.3Conclusion}) holds.
\end{proof}

We managed to get in the range $H \in \left(1/2,1 \right)$ a similar $\mathcal{C}^0_t L^2_{\omega}$ bound for the distance between the regular solution $Y$ and the generalised coupling process $\widetilde{Y}$ as in \cite{butkovskyMytnik} by taking a $I^{H+1/2}$ instead of a $I^1$ push term.

\subsection{Closing of the proof} \label{subsectionHBIGMainThmProof}

Now let us state the main lemma controlling the Wasserstein distance between the law of $(X,B^H)$ and the law of $(Y,B^H)$.
\begin{lemma} \label{HBIGFracPushLemma4.1}
    Let $\alpha < 0$ be such that condition (\ref{HBIGfractionalPushConditionAlpha}) holds. Let $x,y \in \mathbb{R}^d$, $b \in \mathcal{C}^{\alpha}(\mathbb{R}^d)$, $g \in \Lip(\mathbb{R}^d,\mathbb{R}^d)$. Let $(\Omega, \mathcal{F}, \mathbb{P}, \mathbb{F} = (\mathcal{F}_{t})_{t \in [0,1]})$ be a probability space. Let $(X,B^H)$ be any weak solution to $SDE(x;b)$ in the class $\mathcal{V}(1+ \alpha H)$ on this space. Let $(Y,B^H)$ be a strong solution to $SDE(y;g)$ defined on the same filtered probability space. Then there exist constants $C, \varepsilon >0$ which depends only on $\alpha, H ,d$ such that
    \begin{equation} \label{HBIGFracPushLemma4.1Conclusion}
        W_{\| \cdot \| \wedge 1}(\Law_{\mathbb{P}}(X,B^H), \Law_{\mathbb{P}}(Y,B^H)) \le C \Gamma \left(\| b-g\|_{\mathcal{C}^{\alpha-\varepsilon}}^{\frac{\varepsilon}{8}} + |x-y|^{\frac{\varepsilon}{8}} \right),
    \end{equation}
    for 
    \begin{equation*}
        \Gamma = \left( 1 + \| g\|_{\mathcal{C}^\alpha}^{\frac{10}{\varepsilon}} + \|b \|_{\mathcal{C}^\alpha}^{\frac{10}{\varepsilon}} \right) (1 + |x| + |y|).
    \end{equation*}    
\end{lemma}

\begin{proof}
    Similarly as in \cite{butkovskyMytnik} and using Lemma \ref{HBIGFracPushLemma4.3}, we have
    \begin{equation} \label{HBIGFracPushLemma4.1ProofFirstIneqW}
        \begin{split}
            & W_{\| \cdot \| \wedge 1}(\Law_{\mathbb{P}}(X,B^H), \Law_{\mathbb{P}}(Y,B^H)) \\
            & \qquad \qquad \le \left \lVert  \|X-\widetilde{Y}\|_{\mathcal{C}([0,1])} \right \rVert_{L_2(\Omega)} + \left \lVert  \|B^H-\widetilde{B}^H\|_{\mathcal{C}([0,1])} \right \rVert_{L_2(\Omega)} + d_{TV}(\Law_{\mathbb{P}}(Y,B^H),\Law_{\mathbb{P}}(\widetilde{Y},\widetilde{B}^H))  \\
            & \qquad \qquad \le \left \lVert  \|X-\widetilde{Y}\|_{\mathcal{C}([0,1])} \right \rVert_{L_2(\Omega)} + C_H \lambda  \left \lVert X-\widetilde{Y} \right \rVert_{\mathcal{C}^0 L^2([0,1])}.
        \end{split}
    \end{equation}
    Here we estimate separately the terms which need a pathwise estimate and those which have $\lambda$-factor. Let $\nu \in (1/2,1)$, $\sigma >0$ and $\tau$ be as in Lemma \ref{HBIGFractionalPushLemmaAdmissibleParameters}. Fix $\varepsilon \in (0,1-\nu)$ such that (\ref{HBIGFracPushLemma4.4ProofAssumptionEps1}), (\ref{HBIGFracPushLemma4.4ProofAssumptionEps2}) and (\ref{HBIGFracPushLemma4.4ProofAssumptionEps3}) hold. Let $C_0 = C_0(\varepsilon)$ be as in Lemma \ref{HBIGFracPushLemma4.4}. Let
    \begin{equation*}
        \lambda := (\|b-g\|_{\mathcal{C}^{\alpha - \varepsilon}} + |x-y|)^{-1/4} + C_0 (1 + \|b\|_{\mathcal{C}^\alpha}^{\frac{6}{\varepsilon}} + \|g\|_{\mathcal{C}^\alpha}^{\frac{6}{\varepsilon}}),
    \end{equation*}
    such that $\lambda$ verifies (\ref{HBIGFracPushLemma4.4ConditionLambda}). By Lemma \ref{HBIGFracPushLemma4.4}, we have
    \begin{equation*}
        \| X - \widetilde{Y}\|_{\mathcal{C}^0 L_2([0,1])} \le C (|x-y| + \|b-g\|_{\mathcal{C}^{\alpha-\varepsilon}}) + C \lambda^{-1-2\varepsilon},
    \end{equation*}
    and
    \begin{equation*}
        \begin{split}
            \left \lVert \sup_{t \in [0,1]} |X_t - \widetilde{Y}_t| \right \rVert_{L_2(\Omega)} & \le C \Theta \left( \lambda^{-\varepsilon} + (|x-y|+\|b-g\|_{\mathcal{C}^{\alpha - \varepsilon}})^{1-\nu} + \lambda(|x-y|+\|b-g\|_{\mathcal{C}^{\alpha - \varepsilon}}) \right) \\
            & \le C \Gamma  (|x-y|+\|b-g\|_{\mathcal{C}^{\alpha - \varepsilon}})^{\frac{\varepsilon}{4}}.
        \end{split}
    \end{equation*}
    Inserting in (\ref{HBIGFracPushLemma4.1ProofFirstIneqW}) yields (\ref{HBIGFracPushLemma4.1Conclusion}).
\end{proof}

\begin{proof} [Proof of Theorem \ref{HBIGFracPushTheorem}] 

    \textbf{The case $\alpha < 0$.} 
    The proof is similar to \cite[proof of Theorem 2.9]{butkovskyMytnik}. Let us recall it for presentation purpose. Let $(b^n)_{n \in \mathbb{Z}_+}$ be a sequence of $\mathcal{C}^{\infty}$ functions converging to $b$ in $ \mathcal{C}^{\alpha-}$ and $(x_n)_{n\in \mathbb{Z}_+}$ a sequence in $\mathbb{R}^d$ converging to $x$ in $\mathbb{R}^d$. Let $(X^n,W^H)$ be the strong solution to $SDE(x_n,b^n)$ and $(X,B^H)$ be a weak solution to $SDE(x;b)$ in the class $\mathcal{V}(1 + \alpha H)$.
    
    Lemma \ref{HBIGFracPushLemma4.1} with $g = b^n$ and $y = x_n$ yields
    \begin{equation} \label{HBIGtheorem2.9ProofCvgEq}
        W_{\| \cdot\|\wedge 1}(\Law_{\mathbb{P}}(X,B^H), \Law_{\mathbb{P}}(X^n,W^H)) \xrightarrow[n \longrightarrow \infty]{} 0.
    \end{equation}

    \begin{enumerate}[(i)]
        \item Any other weak solution $(\overline{X},\overline{B}^H)$ also verifies
        \begin{equation*}
            W_{\| \cdot\|\wedge 1}(\Law_{\mathbb{P}}(\overline{X},\overline{B}^H), \Law_{\mathbb{P}}(X^n,W^H)) \xrightarrow[n \longrightarrow \infty]{} 0,
        \end{equation*}
        which implies that $\Law_{\mathbb{P}}(X,B^H) = \Law_{\mathbb{P}}(\overline{X},\overline{B}^H)$.
        \item By (\ref{HBIGtheorem2.9ProofCvgEq}), the sequence $(X^n,W^H)$ weakly converges in $\mathcal{C}([0,1], \mathbb{R}^{2d})$ and its limit is $\Law_{\mathbb{P}}(X,B^H)$, which is a unique weak solution to $SDE(x;b)$ in the class $\mathcal{V}(1+\alpha H)$.
    \end{enumerate}

    \textbf{The case $\alpha \ge 0$.} It is sufficient to prove Lemma \ref{HBIGFracPushLemma4.1} for non-negative $\alpha$.
    
    Let $x,y \in \mathbb{R}^d$, $b \in \mathcal{C}^{\alpha}(\mathbb{R}^d)$, $g \in \Lip(\mathbb{R}^d,\mathbb{R}^d)$. Let $(\Omega, \mathcal{F}, \mathbb{P}, \mathbb{F} = (\mathcal{F}_{t})_{t \in [0,1]})$ be a filtered probability space. Let $(X,B^H)$ be any weak solution to $SDE(x;b)$ in the class $\bigcap_{0 < \kappa < 1}\mathcal{V}(\kappa)$ on that space. Let $(Y,B^H)$ a strong solution to $SDE(y;g)$ on the same filtered probability space.
    
    Since $H \in \left( \frac{1}{2}, \frac{3}{4} \right)$, we can fix $\gamma < 0$ such that
    \begin{equation*}
        1 - \frac{3}{4H} < \gamma < 0 \le \alpha.
    \end{equation*}
    In particular, notice that $(X,B^H)$ lies in the class $\mathcal{V}(1+\gamma H)$ so the already proven Lemma \ref{HBIGFracPushLemma4.1} holds with $\gamma$ instead of $\alpha$.
    
    We conclude using the fact that for any $(\delta_1,\delta_2) \in \mathbb{R}$ such that $\delta_1 < \delta_2$, there is a continuous embedding $\mathcal{C}^{\delta_2} \hookrightarrow \mathcal{C}^{\delta_1}$ (see e.g. \cite[Section 2.7]{BCD11}):
    \begin{equation*}
        \|f\|_{\delta_1} \le C_{\delta_1,\delta_2} \|f\|_{\delta_2}, \qquad \forall f \in \mathcal{C}^{\delta_2}.
    \end{equation*}
    Moreover, if $f^n \xrightarrow[n \longrightarrow \infty]{}f$ in $\mathcal{C}^{\delta_2-}$, then $f^n \xrightarrow[n \longrightarrow \infty]{}f$ in $\mathcal{C}^{\delta_1-}$. Conclusion follows.
\end{proof}

\section{The case of a time-inhomogeneous drift}

\label{sectionTimeInho}

In this section, we prove that weak uniqueness for the time-inhomogeneous equation \ref{singularSDEtimeInhomo} holds in the weak existence regime of Galeati and Gerencsér (\ref{GaleatiGerencserWeakThreshold}) for $H \in \left(0,\frac{1}{2}\right)$. We thus establish the weak well-posedness regime for equation \ref{singularSDEtimeInhomo} driven by a rough additive fractional noise.

The proof strategy consists in adapting Butkovsky-Mytnik's control-and-reimburse method to the time-dependent case. Moreover, we draw inspiration from Galeati-Gerencsér's stochastic-sewing estimates \cite{GaleatiGerencser_2025} and we rely on the $L^{p_H}_t L^m_\omega$ norm instead of the $\mathcal{C}_t^0 L^m_\omega$ norm to properly reveal the effective exponents of the controls and recover the weak existence threshold.

Now, let us fix the parameters and discuss their relevant range. 

The case \(q=\infty\) follows directly from the strategy of Butkovsky-Mytnik. Indeed, their stochastic-sewing estimates extend to time-inhomogeneous drifts by replacing $\|b\|_{\mathcal C^\alpha}$ with $\|b\|_{L_t^\infty\mathcal C_x^\alpha}$, without affecting the time exponents. Consequently, no control functions or additional \(L^{p_H}\)-integration step are needed, and the same weak uniqueness threshold $\alpha>1/2-1/(2H)$ is recovered.

For $\alpha<0$ and $q\in(1,2]$, condition (\ref{GaleatiGerencserWeakThreshold}) reduces to the strong well-posedness condition (\ref{GaleatiGerencserStrongThreshold}), which in particular implies $H<1/q'$ and hence $\tau(H,q)=H$. Furthermore, since $H+1/q>1/2$, a deterministic time change associated with the control $(s,t)\mapsto t-s+w_{b,\alpha,q}(s,t)$ and Kolmogorov's continuity theorem show that the drift component of any solution in $\mathcal{V}(b,\alpha,H,q)$ has almost surely finite $\zeta$-variation for some $\zeta<2$. Together with the regularity of the averaged field established in \cite[Corollary 5.1]{GaleatiGerencser_2025}, this ensures that the corresponding nonlinear Young integral is well-defined. By sacrificing an arbitrarily small amount of spatial regularity and using the stability of nonlinear Young integration, as in \cite[Remark 8.5]{GaleatiGerencser_2025}, we identify this integral with its approximation-based counterpart. Weak uniqueness in our class therefore follows from \cite[Theorem 5.6 and Remark 5.7]{GaleatiGerencser_2025}.

For $\alpha \ge 0$ and $q \in (1,2]$, notice that we chose $\tau(H,q) = \min(H,1/q')$ to ensure existence in the class $V(b,\alpha,\min(H,1/q'),q)$. 

From now on, fix $q \in (2, \infty)$. Then $q' \in (1,2)$ and $\min \left( H,\frac{1}{q'} \right) = H$. Moreover, notice that the case $\alpha \ge 0$ is already known to be true since
\begin{equation*}
    \alpha \ge 0 > 1 - \frac{1}{Hq'}, \qquad \text{since } q' \in (1,2) \text{ and } H \in \left(0, 1/2 \right),
\end{equation*}
which reduces to Galeati-Gerencsér's strong regime. So we take $\alpha < 0$ in the following. We also fix the Hurst parameter $H \in (0, \frac{1}{2} )$ and the dimension $d \in \mathbb{N}$. The dependency in the fixed parameters $H,q$ and $d$ is always hidden from now on. 
Without loss of generality, we choose $T = 1$ from now on.\\

Now, let us set precisely the regularisation process we consider for the following of the paper. Gaussian regularisation is typically used for singular functions in Besov spaces since we have good estimates. In the time-inhomogeneous setting, we avoid regularising with respect to time and we only regularise with respect to space. From now on, for any $f\in L_t^q \mathcal{C}_x^{\beta}$, we denote $f^n := \Gamma_{1/n}^{d} *_x f, \quad n \in \mathbb{N},$ the regularised sequence. This sequence verifies the following property (see e.g. \cite[Lemma A.3(iii)]{ABLM24}).
\begin{lemma} \label{SpaceOnlyGaussianRegProp}
    For any $f \in L_t^q \mathcal{C}_x^{\beta}$, denoting $(f^n)_n$ the regularised sequence as above, we have
    \begin{equation*}
        \|f^n_t\|_{\mathcal{C}^{\beta}} \le \|f_t\|_{\mathcal{C}^{\beta}}, \qquad \text{for a.e. }  t \in [0,1].
    \end{equation*}
    In particular, for any $(s,t) \in \Delta_{[0,1]}$, $w_{f^n,\beta,q}(s,t) \le w_{f,\beta,q}(s,t)$.
\end{lemma}

\subsection{\texorpdfstring{$L^{p_H}$}{L\string^(p\string_H)}
bounds on control functions}

This subsection is devoted to establishing bounds for controls in $L^{p_H}$ norm, where we introduce $p_H = \frac{1}{1-H} \in (1,2)$ as a standard notation for the following of the article. We establish technical lemmas allowing us to convert controls into power functions after a $L^{p_H}$ integration step. For the rest of this subsection, fix two non-negative functions $B, G \in L^q(0,1)$ and introduce the following controls
\begin{equation*}
    W^B_h(t) := \int_{(t-h) \vee 0}^t B(r)^q dr, \qquad W^G_h(t) := \int_{(t-h) \vee 0}^t G(r)^q dr, \quad t, h \in [0,1].
\end{equation*}
To simplify the notation, throughout the following, we implicitly extend all functions defined on $(0,1)$ by zero outside this interval, allowing us to consider integrals over larger domains without further specification.
\begin{lemma} \label{technicalLemma1}
    Let $z \in L^{p_H}(0,1)$ be a non-negative function and $\mu \in (0,1)$ satisfying $\mu \le 1 - \frac{p_H}{q}$. Then we have
    \begin{equation} \label{technicalLemma1Conclusion}
        \| W^B_h(\cdot)^{1/q} \ z(\cdot - h)^{\mu}\|_{L^{p_H}} \le h^{1/q} \| B\|_{L^q} \| z\|_{L^{p_H}}^{\mu}, \qquad \forall h \in [0,1].
    \end{equation}    
\end{lemma}

\begin{proof}
    By Hölder's inequality,
    \begin{equation*}
        \int_0^1 |z(t-h)|^{\mu p_H} W^B_h(t)^{p_H/q}dt \le \left( \int_0^1 |z(t-h)|^{p_H} dt \right)^{\mu} \left( \int_0^1 W^B_H(t)^{\frac{p_H}{q(1-\mu)}} dt \right)^{1-\mu}.
    \end{equation*}
    Moreover, since $r := \frac{p_H}{q(1-\mu)} \le 1$, the function $x \mapsto x^r$ is concave and Jensen's inequality gives
    \begin{equation*}
        \int_0^1 (W^B_H)^r(t) dt \le \left( \int_0^1 W^B_H(t) dt \right)^r \le h^r \|B\|_{L^q}^{qr}.
    \end{equation*}
    Those two inequalities yield conclusion (\ref{technicalLemma1Conclusion}).
\end{proof}

\begin{lemma} \label{technicalLemma2}
    We have
    \begin{equation} \label{technicalLemma2Conclusion}
        \| (W^B_h)^{1/q} (W^G_{h})^{1/q}\|_{L^{p_H}} \le h^{\min \left(\frac{1}{p_H}, \frac{2}{q} \right)} \| B\|_{L^q} \| G\|_{L^q}, \qquad \forall h \in [0,1].
    \end{equation}
\end{lemma}

\begin{proof}
    By definition,
    \begin{equation*}
        W^B_h = \mathbbm{1}_{[0,h]} * |B|^q, \qquad W^G_h = \mathbbm{1}_{[0,h]} * |G|^q.
    \end{equation*}
    Set $r := \frac{2p_H}{q}$. By the Cauchy-Schwarz inequality, we have
    \begin{equation*}
        \left \lVert (W^B)_h^{1/q} (W^G_h)^{1/q} \right \rVert_{L^{p_H}}^{p_H} \le \left( \int_0^1 (W^B)_h^r(t) dt \right)^{1/2} \left( \int_0^1 (W^G_h)^r(t) dt\right)^{1/2}.
    \end{equation*}
    \textit{In the case $2 < q \le \frac{2}{1-H}$}, we have $r \ge 1$ and by Young's convolution inequality, we have
    \begin{equation*}
        \|W^B_h\|_{L^r} \le \| \mathbbm{1}_{[0,h]}\|_{L^r} \| |B|^q \|_{L^1} = h^{1/r} \|B\|^q_{L^q}.
    \end{equation*}
    Similarly
    \begin{equation*}
        \|W^G_h\|_{L^r} \le h^{1/r} \|G\|^q_{L^q}.
    \end{equation*}
    Therefore
    \begin{equation*}
        \| (W^B_h)^{1/q} (W^G_{h})^{1/q}\|^{p_H}_{L_t^{p_H}} \le \|W^B_h\|_{L^r}^{r/2}  \|W_h^G\|_{L^r}^{r/2} \le  h \|B\|^{p_H}_{L^q} \|G\|^{p_H}_{L^q},
    \end{equation*}
    which yields (\ref{technicalLemma2Conclusion}).
    
    \textit{In the case $ q > \frac{2}{1-H}$}, we have $r < 1$ and $x \mapsto x^r$ is concave. By Jensen's inequality,
    \begin{equation*}
        \int_0^1 (W^B_h(t))^r dt \le \left( \int_0^1 W^B_h(t) dt \right)^r = \left( \int_0^1 \int_{(t-h) \vee 0}^t |B(a)|^q \  da \ dt \right)^r \le  h^r \|B\|_{L^q}^{qr},
    \end{equation*}
    which yields (\ref{technicalLemma2Conclusion}) in the same way.
\end{proof}

\begin{lemma} \label{technicalLemma3}
    Let $z \in L^{p_H}(0,1)$. Then,
    \begin{equation} \label{technicalLemma3Conclusion}
        \left \lVert W^B_h(\cdot)^{1/q} \int_{\cdot - h}^{\cdot} z(a) da \right \rVert_{L^{p_H}} \le h \| B\|_{L^q} \| z\|_{L^{p_H}}, \qquad \forall h \in [0,1].
    \end{equation}
\end{lemma}

\begin{proof}
    By Hölder's inequality, we have
    \begin{equation*}
        \int_{t-h}^t z(a) da \le h^{1-1/{p_H}} \left( \int_{t-h}^t z(a)^{p_H} da \right)^{1/{p_H}}.
    \end{equation*}
    We deduce that
    \begin{equation*}
        \begin{split}
            \left \lVert W^B_h(\cdot)^{1/q} \int_{\cdot - h}^{\cdot} z(a) da \right \rVert_{L^{p_H}}^{p_H} & \le h^{Hp_H} \int_0^1 (W^B_h(t))^{p_H/q} \left( \int_{t-h}^t z(a)^{p_H} da \right) \ dt \\
            & \le h^{H{p_H}} \int_0^1 z(a)^{p_H} \left( \int_a^{a+h} (W^B_h(t))^{p_H/q}dt \right) \ da.
        \end{split}
    \end{equation*}
    Since $p_H/q < 1$, Jensen's inequality on interval $[a,a+h]$ yields
    \begin{equation*}
        \int_a^{a+h} (W^B_h(t))^{{p_H}/q} dt \le h^{1-{p_H}/q} \left( \int_a^{a+h} W^B_h(t) dt \right)^{p_H/q} \le h \|B\|_{L^q}^{p_H}.
    \end{equation*}
    Conclusion follows.
\end{proof}

\subsection{General stochastic-sewing estimates}

In this subsection, we state preliminary results on the fractional Brownian Motion and the convergence of approximation processes to a limiting process and we establish stochastic-sewing estimates for general processes. First, let us state conditional fBM estimates in Besov spaces with time-dependency, generalising property ($\mathbb{Y}_{H}$) of \cite[Lemma 3.14]{butkovskyMytnik}. The proof is similar.

\begin{lemma}
    The process $( B^H_t)_{t \in [0,1]}$ satisfies the following property denoted by (\ref{hypotheseYk}): for any $\beta < 0$ and $\mu \in (0,1]$ there exists a constant $C = C(\beta,\mu)$ such that for any bounded continuous function $f : [0,1] \times \mathbb{R}^d \to \mathbb{R}$, $(s,t) \in \Delta_{[0,1]}$ and $\mathcal{F}_s$-measurable random vectors $\xi$, $\eta$ one has a.s.
    \begin{equation} \label{hypotheseYk} \tag{$\mathbb{B}^{H}_{t}$}
        \begin{split}
            \left| \mathbb{E}^s f_{t}\big(B^H_t + \xi\big) \right| & \le C \|f_{t}\|_{\mathcal{C}^\beta}  (t-s)^{\beta H}; \\
            \left| \mathbb{E}^s \left[ f_{t}\big(B^H_t + \xi\big) - f_{t}\big(B^H_t + \eta\big) \right] \right|
            &\le C \|f_{t}\|_{\mathcal{C}^\beta} |\xi - \eta|^\mu (t-s)^{(\beta - \mu) H}.
        \end{split}
    \end{equation}
\end{lemma}

This can be interpreted as a Gaussian smoothing effect of the fBM. Second, the following proposition shows that the approximating increments of sufficiently regular processes converge to the desired integral for every shrinking partition. It generalises \cite[Proposition 3.5]{butkovskyMytnik} and is used to identify the limiting process in applications of the stochastic sewing lemma. The proof is written in the appendix Section \ref{sectionAppendix}.

\begin{proposition} \label{Proposition3.5}
    Let $\varepsilon \in (0,1)$ and $f \in L^q([0,1], \mathcal{C}^{\varepsilon})$. Let $w : [0,1] \longrightarrow \mathbb{R}_+$ be a bounded continuous function. Let $\varphi : [0,1] \times \Omega \longrightarrow \mathbb{R}^{d}$ be a jointly measurable process adapted to the filtration $(\mathcal{F}_{t})_{t \in [0,1]}$.
    Suppose that for some $\varepsilon \in (0,1)$, $(s,t) \in \Delta_{[0,1]}$, one has
    \begin{equation*}
       [\varphi]_{\mathcal{C}^{\varepsilon}_t L^1_{\omega}([s,t])} < \infty.
    \end{equation*}
    Then for any sequence of partitions $\Pi_{N} := \{ s = t_0^N,...,t_{k(N)}^N=t \}$ of $[s,t]$ with $\lim_{N\longrightarrow \infty} |\Pi_N| = 0$ one has
    \begin{equation*}
        \sum_{i=0}^{k(N)-1} \int_{t_i^N}^{t_{i+1}^N} w_{r} \mathbb{E}^{t_i^N}[f_r(B^H_r +  \varphi_{t_i^N})] dr
        \longrightarrow \int_{s}^{t}  w_{r} f_r(B^H_r +  \varphi_{r})dr \quad \text{ in probability as } N \longrightarrow \infty.
    \end{equation*}
\end{proposition}

Then we establish bounds on the Hölder seminorm of adapted processes, which will be used to estimate the drift parts of $X$ and $\widetilde{Y}$ in the following. First, we show a stochastic-sewing estimate for the variation in $L_m$ norm.
%General lemma fuzing X and tildeY
\begin{lemma} \label{LemmaVariationGeneral}
    Let $m \ge 2$, $\beta < 0$ and $\tau \in (0,1]$ be such that
    \begin{align} 
        \beta & > \frac{1}{2} - \frac{1}{2H}, \label{LemmaVariationGeneralWeakCondBeta} \\
        \beta & > 1 - \frac{1}{q'H}, \label{LemmaVariationGeneralConditionq'} \\
        \beta & > 1-\frac{\tau}{H} - \frac{1}{q H}. \label{LemmaVariationGeneralConditionTau}
    \end{align}

    Let $f \in L_t^q \mathcal{C}_x^{\beta}$ and $(f^n)_{n \in \mathbb{N}}$ be the regularised sequence as in the beginning of Section \ref{sectionTimeInho}. 
    Let $\rho, \widetilde{\xi},Z: [0,1] \times \Omega \xrightarrow{} \mathbb{R}^d$ be measurable processes adapted to the filtration $(\mathcal{F}_t)_{t\in [0,1]}$ such that
    \begin{enumerate}[(i)]
        \item $\|\rho\|_{L^{p_H}_t L^m_{\omega}} < \infty$, \label{LemmaVariationGeneralCond1}
        \item $ \sup_{t \in [0,1]} |\widetilde{\xi}_t -\widetilde{\xi}_0 - \int_0^t f^n_r(Z_r)dr|  \xrightarrow[]{}0 \quad \text{in probability as } n \xrightarrow[]{} \infty $, \label{LemmaVariationGeneralCond2}
        \item $Z_t = \widetilde{\xi}_t + \int_0^t \rho_r dr + B^H_t, \qquad t \in [0,1]$. \label{LemmaVariationGeneralCond3}
    \end{enumerate}
    Then there exists a constant $C = C(m,\beta, \tau)$ such that for any $(s,t) \in \Delta_{[0,1]}$, we have
    \begin{equation} \label{LemmaVariationGeneralConclusion}
        \begin{split}
            \left\lVert \widetilde{\xi}_t - \widetilde{\xi}_s \right\rVert_{L_m(\Omega)} 
             & \le C w_{f,\beta,q}(s,t)^{1/q}\,  (t-s)^{\frac{1}{q'}+\beta H} \left(1 + \| \rho\|_{L_t^{p_H} L^m_{\omega}} \right) \\
             & \qquad + C [\widetilde{\xi}]_{\mathcal{C}^{\tau,f,\beta,q}_t L^m_{\omega}([s,t])} w_{f,\beta,q}(s,t)^{2/q}\,  (t-s)^{\frac{1}{q'}+(\beta -1)H + \tau}.
        \end{split}
    \end{equation}
\end{lemma}

\begin{proof}
    We apply the stochastic sewing lemma with controls (Proposition \ref{PropositionStochasticSewingLemma}) to well-chosen processes. Introduce the process $\xi = \widetilde{\xi} + \int_0^{\cdot} \rho_rdr$ so that $Z = \xi + B^H$. Fix an arbitrary interval $[S,T] \subseteq [0,1]$. Let $(s,t) \in \Delta_{[S,T]}$. Without loss of generality, assume that $[\widetilde{\xi}]_{\mathcal{C}^{\tau,f,\beta,q}_t L^m_{\omega}([S,T])} < \infty$. Fix $n \in \mathbb{N}$ and define
    \begin{equation*}
        A^n_{s,t}  := \int_s^t  \mathbb{E}^{s}f^n_r(B^H_r + \xi_s)dr, \qquad 
        \mathcal{A}^n_t := \int_0^t f^n_r(B^H_r + \xi_r)dr, \qquad (s,t) \in \Delta_{[S,T]}.
    \end{equation*}
     Since $\xi_s$ is $\mathcal{F}_s$-measurable, we have by property (\ref{hypotheseYk}) and Hölder's inequality that
    \begin{equation*}
        |A^n_{s,t}| \le C \int_s^t \|f^n_r\|_{\mathcal{C}^{\beta}} (r-s)^{\beta H} dr \le C w_{f^n,\beta,q}(s,t)^{1/q}(t-s)^{\frac{1}{q'} + \beta H}, 
    \end{equation*}
    for $C = C(\beta)$. So taking the $L_m(\Omega)$  norm, we get
    \begin{equation*}
        \|A^n_{s,t} \|_{L_m(\Omega)} \le C w_{f^n,\beta,q}(s,t)^{1/q}(t-s)^{\frac{1}{q'} + \beta H} 
    \end{equation*}
    and $\frac{1}{q} + \frac{1}{q'} + \beta H = 1 + \beta H > \frac{1}{2}$ by assumption (\ref{LemmaVariationGeneralWeakCondBeta}). Moreover, for all $S\le s \le u \le t \le T$,
    \begin{equation} \label{LemmaVariationGeneralStochSewingWithoutLm}
        |\mathbb{E}^{s} \delta A^n_{s,u,t}| \le C \int_u^t \|f^n_r\|_{\mathcal{C}^\beta} (r-u)^{(\beta-1)H} \mathbb{E}^s|\xi_u - \xi_s| dr.
    \end{equation}
    Given that
    \begin{equation*}
        \begin{split}
        \|\xi_u - \xi_s\|_{L_m(\Omega)} & \le \left \lVert \widetilde{\xi}_u - \widetilde{\xi}_s\right \rVert_{L_m(\Omega)} +  \int_s^u \| \rho_r\|_{L_m(\Omega)}dr \\
            & \le [\widetilde{\xi}]_{\mathcal{C}^{\tau,f,\beta,q}_t L^m_{\omega}([S,T])} \ w_{f,\beta,q}(s,t)^{1/q}(t-s)^{\tau} +  \int_s^t \|\rho_r\|_{L_m(\Omega)}dr,
        \end{split}
    \end{equation*}
    and taking the $L_m(\Omega)$ norm in (\ref{LemmaVariationGeneralStochSewingWithoutLm}), we get
    \begin{equation*}
        \begin{split}
            \|\mathbb{E}^{s} \delta A^n_{s,u,t} \|_{L_m(\Omega)} & \le C [\widetilde{\xi}]_{\mathcal{C}^{\tau,f,\beta,q}_t L^m_{\omega}([S,T])} \  w_{f,\beta,q}(s,t)^{2/q}(t-s)^{\frac{1}{q'} + (\beta-1)H +\tau} \\
            & \qquad + C  \  w_{f,\beta,q}(s,t)^{1/q}(t-s)^{\frac{1}{q'} + (\beta -1) H  } \ \int_s^t \|\rho_r\|_{L_m(\Omega)}dr.
        \end{split}
    \end{equation*}
    Notice that $\frac{2}{q} + \frac{1}{q'} + (\beta-1)H + \tau = 1 + \frac{1}{q} + (\beta-1)H + \tau > 1$ by assumption (\ref{LemmaVariationGeneralConditionTau}) and $\frac{1}{q} + \frac{1}{q'} + (\beta-1)H + 1 = 2 + (\beta-1)H > 1$ by condition (\ref{LemmaVariationGeneralWeakCondBeta}). Since $H \in (0, 1/2)$, all the exponents are greater than $1$.

    Since $f^n \in L^q([0,1], \mathcal{C}^1)$ and, by the above estimate, $[\xi]_{\mathcal{C}_t^{\tau\wedge H}L_\omega^m([S,T])}<\infty$, all the assumptions of Proposition \ref{Proposition3.5} are satisfied upon choosing $\varepsilon\in(0,\tau\wedge H]$. Then taking into account Remark \ref{RemarkSSLSumOfTerms}, Proposition \ref{PropositionStochasticSewingLemma} holds with our choice of processes. We deduce that
    \begin{equation*}
        \begin{split}
            \left \lVert \int_s^t f^n(Z_r)dr\right \rVert & \le C w_{f,\beta,q}(s,t)^{1/q}(t-s)^{\frac{1}{q'} + \beta H} \\
            & \qquad + C [\widetilde{\xi}]_{\mathcal{C}^{\tau,f,\beta,q}_t L^m_{\omega}([S,T])} w_{f,\beta,q}(s,t)^{2/q}  \ (t-s)^{\frac{1}{q'}+(\beta-1)H + \tau} \\
            & \qquad + C  \  w_{f,\beta,q}(s,t)^{1/q}(t-s)^{\frac{1}{q'} + (\beta -1) H  } \ \int_s^t \|\rho_r\|_{L_m(\Omega)}dr,
        \end{split}
    \end{equation*}
    where we used Lemma \ref{SpaceOnlyGaussianRegProp}. Now, since 
    \begin{equation*}
        \int_s^t \| \rho_r\|_{L_m(\Omega)}dr \le (t-s)^{H} \ \| \rho\|_{L_t^{p_H} L^m_{\omega}},
    \end{equation*}
    we get for all $n \in \mathbb{N}$
    \begin{equation*}
        \begin{split}
            \left\lVert \int_s^t f^n_r(Z_r)dr \right\rVert_{L_m(\Omega)} 
             & \le C w_{f,\beta,q}(s,t)^{1/q}\,  (t-s)^{\frac{1}{q'}+\beta H} \left(1 + \|\rho\|_{L_t^{p_H} L^m_{\omega}} \right) \\
             & \qquad + C [\widetilde{\xi}]_{\mathcal{C}^{\tau,f,\beta,q}_t L^m_{\omega}([S,T])} w_{f,\beta,q}(s,t)^{2/q}\,  (t-s)^{\frac{1}{q'}+(\beta -1)H + \tau}.
        \end{split}
    \end{equation*}
    We conclude (\ref{LemmaVariationGeneralConclusion}) by applying Fatou's lemma and taking $s=S, t=T$.
\end{proof}

Now we deduce from the variation estimate above the following Hölder-seminorm estimate by a bootstrap argument.

\begin{lemma} \label{lemma3.8General} 
    Let $m \ge 2$, $\beta < 0$ be such that conditions (\ref{LemmaVariationGeneralWeakCondBeta}, \ref{LemmaVariationGeneralConditionq'}) hold.
    Let $f \in L_t^q \mathcal{C}_x^{\beta}$ and $(f^n)_{n \in \mathbb{N}}$ be the regularised sequence as in the beginning of Section \ref{sectionTimeInho}. 
    Let $\rho, \widetilde{\xi},Z: [0,1] \times \Omega \xrightarrow{} \mathbb{R}^d$ be measurable processes adapted to the filtration $(\mathcal{F}_t)_{t\in [0,1]}$ such that conditions (\ref{LemmaVariationGeneralCond1}), (\ref{LemmaVariationGeneralCond2}) and (\ref{LemmaVariationGeneralCond3}) of Lemma \ref{LemmaVariationGeneral} hold. Then
    \begin{itemize}
        \item In the case $q > \frac{2}{1-H}$, 
            suppose that $[\widetilde{\xi}]_{\mathcal{C}^{\frac{1+H}{2}-\frac{1}{q},f,\beta,q}_t L^m_{\omega}([0,1])} < \infty$. Then there exists $C = C(m,\beta)$ such that
            \begin{equation} \label{lemma3.8conclusionGenCase1}
                [\widetilde{\xi}]_{\mathcal{C}^{1/q'+ \beta H,f,\beta,q}_t L^m_{\omega}([0,1])} \le C\left(1 +   \| f\|_{L_t^q \mathcal{C}_x^\beta} \right)^{\zeta(H,q)} (1 + \|\rho\|_{L_t^{p_H} L^m_{\omega}}),
            \end{equation}
            where $\zeta(H,q) = \min\left(\frac{\frac{1-H}{2}+\frac{1}{q}}{\frac{1-H}{2}-\frac{1}{q}}, q-1 \right)> 1$.
        \item In the case $2 < q \le \frac{2}{1-H}$, suppose that       $[\widetilde{\xi}]_{\mathcal{C}^{H,f,\beta,q} L_m([0,1])} < \infty$. Then there exists $C = C(m,\beta)$ such that
            \begin{equation} \label{lemma3.8conclusionGenCase2}
                [\widetilde{\xi}]_{\mathcal{C}^{1/q'+ \beta H,f,\beta,q}_t L^m_{\omega}([0,1])} \le C\left(1 +  \| f\|_{L_t^q \mathcal{C}_x^\beta}\right)^{q-1} (1 + \|\rho\|_{L_t^{p_H} L^m_{\omega}}).
            \end{equation}
    \end{itemize}
\end{lemma}
% End of general lemmas

\begin{proof}
    Remember that we denote $\xi = \widetilde{\xi} + \int_0^{\cdot} \rho_r dr$. By assumption (\ref{LemmaVariationGeneralCond2}), we have
    \begin{equation*}
        \sup_{t \in [0,1]} |\widetilde{\xi}_t-\widetilde{\xi}_0 - \int_0^t f^n_r(Z_r)dr|  \xrightarrow[]{}0 \quad \text{in probability as } n \xrightarrow[]{} \infty ,
    \end{equation*}
    so choosing a subsequence realising the liminf and then, if necessary, extracting a
    further subsequence along which the convergence holds almost surely in $\mathcal{C}^0$, Fatou’s
    lemma yields
    \begin{equation*}
        \| \widetilde{\xi}_t-\widetilde{\xi}_s \|_{L_m(\Omega)}  \le \liminf_{n \longrightarrow \infty} \left \lVert \int_s^t f^n_r(Z_r)dr \right \rVert_{L_m(\Omega)}.
    \end{equation*}
    \textit{In the case $q > \frac{2}{1-H}$}. Apply Lemma \ref{LemmaVariationGeneral}. Verify that $\tau = \frac{1+H}{2} - \frac{1}{q}$ satisfies (\ref{LemmaVariationGeneralConditionTau}) using condition (\ref{LemmaVariationGeneralWeakCondBeta}). Let $(s,t) \in \Delta_{[0,1]}$, we get for any $(s',t')\in \Delta_{[s,t]}$
    \begin{equation*}
        \begin{split}
            \left\lVert \int_{s'}^{t'} f^n_r(Z_r)dr \right\rVert_{L_m(\Omega)} 
             & \le C w_{f,\beta,q}(s',t')^{1/q}\,  (t'-s')^{\frac{1}{q'}+\beta H} \left(1 + \| \rho\|_{L_t^{p_H} L^m_{\omega}} \right) \\
             & \qquad + C [\widetilde{\xi}]_{\mathcal{C}^{\tau,f,\beta,q}_t L^m_{\omega}([s',t'])} w_{f,\beta,q}(s',t')^{2/q}\,  (t'-s')^{\frac{1}{q'}+(\beta -1)H + \tau} ,
        \end{split}
    \end{equation*}
    for $C = C(m,\beta)$, where we used Lemma \ref{SpaceOnlyGaussianRegProp}. Let $l > 0$. Dividing both sides of the above inequality by $w_{f,\beta,q}(s',t')^{1/q}\,(t'-s')^{\frac{1}{q'}+\beta H}$ and taking supremum in the above inequality over all $(s',t') \in \Delta_{[s,t]}$, we deduce for any $(s,t) \in \Delta_{[0,1]}$ such that $|t-s| \le l$,
    \begin{equation} \label{lemma3.8GenIneq2}
        [\widetilde{\xi}]_{\mathcal{C}^{\frac{1}{q'} + \beta H,f,\beta,q} _tL^m_{\omega}([s,t])} \le C  \Big(1 + \|\rho\|_{L_t^{p_H} L^m_{\omega}} + \|f\|_{L_t^q \mathcal{C}_x^{\beta}} \ [\widetilde{\xi}]_{\mathcal{C}^{\tau,f,\beta,q}_t L^m_{\omega}([s,t])} l^{\frac{1-H}{2}-\frac{1}{q}}\Big).
    \end{equation}
    Since by assumption $[\widetilde{\xi}]_{\mathcal{C}^{\tau,f,\beta,q}_t L^m_{\omega}([0,1])} < \infty$, it follows that $[\widetilde{\xi}]_{\mathcal{C}^{\frac{1}{q'} + \beta H,f,\beta,q} _tL^m_{\omega}([s,t])} < \infty$. Take $l >0$ such that
    \begin{equation*}
        C \ \|f\|_{L_t^q \mathcal{C}_x^{\beta}} \  l^{\frac{1-H}{2}-\frac{1}{q}} = \frac{1}{2}.
    \end{equation*}
    We deduce from (\ref{lemma3.8GenIneq2}) and assumption (\ref{LemmaVariationGeneralWeakCondBeta}) that for any $(s,t) \in \Delta_{[0,1]}$ such that $|t-s| \le l$,
    \begin{equation*}
        [\widetilde{\xi}]_{\mathcal{C}^{\frac{1}{q'} + \beta H,f,\beta,q} _tL^m_{\omega}([s,t])} \le C \left(1 + \| \rho\|_{L_t^{p_H} L^m_{\omega}} \right).
    \end{equation*}
    If $l \ge 1$, then there is nothing more to prove, this inequality implies (\ref{lemma3.8conclusionGenCase1}). Otherwise, taking $N \ge 2$ such that $ N^{-1} \le l < (N-1)^{-1}$ and a partition $t_k := s + k(t-s)N^{-1}$ for each $k=0,1,...,N$, we get
    \begin{equation*}
        \begin{split}
            \| \widetilde{\xi}_{t}- \widetilde{\xi}_{s} \|_{L_m(\Omega)} &\le C N^{\frac{1}{q}- \beta H}(t-s)^{\frac{1}{q'}+ \beta H} w_{f,\beta, q}(s,t)^{\frac{1}{q}} \left(1 + \| \rho\|_{L_t^{p_H} L^m_{\omega}} \right) \\
            & \le C\left(1+\|f\|_{L_t^q \mathcal{C}_x^{\beta}}\right)^{\frac{\frac{1-H}{2} + \frac{1}{q}}{\frac{1-H}{2} - \frac{1}{q}}} \  \left(1 + \| \rho\|_{L_t^{p_H} L^m_{\omega}} \right) \ (t-s)^{\frac{1}{q'}+ \beta H} w_{f,\beta, q}(s,t)^{\frac{1}{q}}, 
        \end{split}
    \end{equation*}
    for $C = C(m, \beta)$. We get the order $\frac{\frac{1-H}{2}+\frac{1}{q}}{\frac{1-H}{2}-\frac{1}{q}}$.

    \textit{In the case $2 < q \le \frac{2}{1-H}$}, we take $\tau = H$. We verify that (\ref{LemmaVariationGeneralConditionTau}) holds using condition (\ref{LemmaVariationGeneralWeakCondBeta}) and apply Lemma \ref{LemmaVariationGeneral}. We have in a similar way $[\widetilde{\xi}]_{\mathcal{C}^{{\frac{1}{q'}+\beta  H},f,\beta,q}_t L^m_{\omega}([s,t])} < \infty$ and for any $(s,t) \in \Delta_{[0,1]}$,
    \begin{equation*}
        [\widetilde{\xi}]_{\mathcal{C}^{{\frac{1}{q'}+\beta  H},f,\beta,q}_t L^m_{\omega}([s,t])} \le C  \left( 1 + \| \rho\|_{L_t^{p_H} L^m_{\omega}} +  [\widetilde{\xi}]_{\mathcal{C}^{H,f,\beta,q} L_m([s,t])} w_{f,\beta,q}(s,t)^{\frac{1}{q}} \right).
    \end{equation*}

    Take $l >0$ such that $C  l^{\frac{1}{q}} = \frac{1}{2}$. Notice that condition (\ref{LemmaVariationGeneralConditionq'}) implies $H < \frac{1}{q'} + \beta H$, so for any $(s,t) \in \Delta_{[0,1]}$ such that $w_{f, \beta,q}(s,t) \le l$, we have
    \begin{equation} \label{lemma3.8GenInequalityProof1}
        [\widetilde{\xi}]_{\mathcal{C}^{{\frac{1}{q'}+\beta  H},f,\beta,q}_t L^m_{\omega}([s,t])} \le C \left( 1 + \| \rho\|_{L_t^{p_H} L^m_{\omega}} \right).
    \end{equation}
    If $l \ge \| f\|_{L_t^q \mathcal{C}_x^{\beta}}^q$, there is nothing more to prove. Otherwise, we choose $N \ge 2$ such that $ \| f\|_{L_t^q \mathcal{C}_x^{\beta}}^qN^{-1} \le l < \| f\|_{L_t^q \mathcal{C}_x^{\beta}}^q (N-1)^{-1}$ and we construct a partition $t_0 = s < t_1 < ... < t_N = t$ such that $\frac{w_{f,\beta,q}(s,t)}{N} = w_{f,\beta,q}(t_k,t_{k+1}) \le l$ for $k= 0, 1,...,N-1$. Therefore, with a similar control-based partition argument,
    \begin{equation*}
        \begin{split}
            \| \widetilde{\xi}_{t}- \widetilde{\xi}_{s} \|_{L_m(\Omega)} & \le C (t-s)^{\frac{1}{q'}+\beta H} \left( \sum_{i=0}^{N-1} w_{f,\beta,q}(t_i,t_{i+1})\right) \frac{N^{1-\frac{1}{q}}}{w_{f,\beta,q}(s,t)^{1-\frac{1}{q}}} \ \left(1 + \| \rho\|_{L_t^{p_H} L^m_{\omega}} \right)  \\
            & \le C (t-s)^{\frac{1}{q'}+\beta H} w_{f,\beta,q}(s,t)^{1/q} \left(1+\frac{\| f\|_{L_t^q \mathcal{C}_x^{\beta}}^q}{l}\right)^{1-\frac{1}{q}} \ \left(1 + \| \rho\|_{L_t^{p_H} L^m_{\omega}} \right) \\
            & \le C (t-s)^{\frac{1}{q'}+\beta H} w_{f,\beta,q}(s,t)^{1/q} (1+\| f\|_{L_t^q \mathcal{C}_x^{\beta}})^{q-1} \ \left(1 + \| \rho\|_{L_t^{p_H} L^m_{\omega}} \right),
        \end{split}
    \end{equation*}
    for $C = C(m,\beta)$. And we conclude with the same arguments as in the first case.

    Notice that the control-based partition argument also applies when $q>2/(1-H)$. Indeed, in this regime, $\tau=(1+H)/2-1/q>H$, so that the additional factor $(t-s)^{\tau-H}$ can be bounded by $1$. Combining the bounds obtained from the two partition arguments yields the desired exponent $\zeta(H,q)$.
\end{proof}

\subsection{The generalised coupling process
\texorpdfstring{$\widetilde{Y}$}{Y tilde}}

In this subsection, we introduce the generalised coupling process $\widetilde{Y}$ mentioned in the overview of the proof and show that it is well-defined. We also fix the main objects we will use for the rest of this article. Recall that we took $q \in (2,\infty]$ and fix $\alpha < 0$ such that the following weak existence conditions hold,
\begin{align}
    \alpha & > \frac{1}{2} -\frac{1}{2H}, \label{timeInhomogeneousConditionAlpha1}\\
    \alpha & > 1 - \frac{1}{q'H} \label{timeInhomogeneousConditionAlpha2q}.
\end{align}

Fix the drift $b \in L_t^q \mathcal{C}_x^{\alpha}$, introduce $(b^n)_{n \in \mathbb{N}}$ the regularised sequence of $b$ as defined in the beginning of Section \ref{sectionTimeInho} and fix a regular approximation $g \in L_t^q \mathcal{C}_x^{\infty}$. Moreover, fix $x,y \in \mathbb{R}^d$.

Let $(X, B^H)$ be any weak solution to \ref{singularSDEtimeInhomo} defined on a filtered probability space $(\Omega, \mathcal{F}, \mathbb{P}, \mathbb{F} = (\mathcal{F}_{t})_{t \in [0,1]})$ in the class $\mathcal{V}(b,\alpha,\frac{1+H}{2}-\frac{1}{q},q)$ for $q > \frac{2}{1-H}$ and in the class $\mathcal{V}(b,\alpha,H,q)$ for $q \le \frac{2}{1-H}$. Let $(Y,B^H)$ be the strong solution to $SDE(y;g)$ on the same filtered probability space. As in \cite{butkovskyMytnik}, we introduce the generalised coupling process. For any parameter $\lambda \ge 1$ to be specified later, consider the following equation:
\begin{equation} \label{SDEcoupling}
    d\widetilde{Y}_t = g_t(\widetilde{Y}_t)dt + \lambda (X_t - \widetilde{Y}_t)dt +  dB^H_t, \quad \widetilde{Y}_0 = y.
\end{equation}
By Lemma \ref{lemma4.2} below, we can take $\widetilde{Y}$ a solution. Define the shifted noise
\begin{equation*}
    \widetilde{B}^{H}_t := B_t^H + \lambda \int_0^t  (X_r - \tilde{Y}_r) dr, \quad t \in [0,1],
\end{equation*}
so that $\widetilde{Y}$ solves the same equation as $Y$ with $\widetilde{B}^H$ in place of $B^H$. Moreover, denote the drift parts $\varphi := X -B^H$, $\psi := \widetilde{Y}- B^H$ and $\widetilde{\psi} := \widetilde{Y} - \widetilde{B}^H$. Notice that by definition $\widetilde{\psi}_t - \widetilde{\psi}_s = \int_s^t g(\widetilde{Y}_r)dr$. Those processes have the regularity given by the following lemma generalising \cite[Lemma 4.2]{butkovskyMytnik}.

\begin{lemma} \label{lemma4.2}
    SDE (\ref{SDEcoupling}) has an adapted solution $\widetilde{Y}$ on the space $(\Omega, \mathcal{F}, \mathbb{P}, \mathbb{F} = (\mathcal{F}_{t})_{t \in [0,1]})$. Moreover, $\|\psi\|_{\mathcal{C}^0_t L^m_{\omega}([0,1])} < \infty$.
\end{lemma}
The proof of Lemma \ref{lemma4.2} is written in the Appendix, Section \ref{sectionAppendix}. In particular, notice that by the Lemma above
\begin{equation*}
    \begin{split}
        \|X-\widetilde{Y}\|_{\mathcal{C}^0_t L^m_{\omega}([0,1])} & \le \|X-B^H\|_{\mathcal{C}^0_t L^m_{\omega}([0,1])} + \|\widetilde{Y}-B^H\|_{\mathcal{C}^0_t L^m_{\omega}([0,1])} \\
        & \le \|\varphi\|_{\mathcal{C}^0_t L^m_{\omega}([0,1])} + \|\psi\|_{\mathcal{C}^0_t L^m_{\omega}([0,1])} < \infty.
    \end{split}
\end{equation*}

\subsection{Specific stochastic-sewing estimates}

First, we state a specific stochastic-sewing estimate for the variations of $\widetilde{\psi}$.
\begin{lemma} \label{timeInhoPsiTildeFiniteLemma}
    There exists a constant $C = C(m,\alpha)$ such that for any $(s,t) \in \Delta_{[0,T]}$,
    \begin{equation} \label{timeInhoPsiTildeFiniteLemmaConclusion1}
        \begin{split}
            \left\lVert \widetilde{\psi}_t - \widetilde{\psi}_s \right\rVert_{L_m(\Omega)} & \le C w_{g,\alpha,q}(s,t)^{1/q}\,  (t-s)^{\frac{1}{q'}+\alpha H} \\
            & \qquad + C w_{g,\alpha,q}(s,t)^{\frac{1}{q}} (t-s)^{\frac{2}{q'} + (\alpha-1)H} \left( \|g\|_{L_t^q \mathcal{C}_x^1} + \lambda \|X-\widetilde{Y}\|_{\mathcal{C}^0_t L^m_{\omega}([0,1])} \right).
        \end{split}
    \end{equation}
    In particular, 
    \begin{equation} \label{timeInhoPsiTildeFiniteLemmaConclusion2}
        [\widetilde{\psi}]_{\mathcal{C}^{\tau,g,\alpha,q}_t L^m_{\omega}([0,1])} < \infty,
    \end{equation}
    where $\tau$ is defined by (\ref{timeInhoDefinitionTau}).
\end{lemma}

\begin{proof}
    The proof follows the same steps as for Lemma \ref{LemmaVariationGeneral}. Introduce ${A_{s,t}  := \int_s^t  \mathbb{E}^{s}g_r(B^H_r + \psi_s)dr}$. First we get by the classical Gaussian estimate
    \begin{equation*}
        \|A_{s,t} \|_{L_m(\Omega)} \le C w_{g,\alpha,q}(s,t)^{1/q}(t-s)^{\frac{1}{q'} + \alpha H}, 
    \end{equation*}
    and condition $1 + \alpha H > 1/2$ holds by (\ref{timeInhomogeneousConditionAlpha1}). Second, since for $u \in [s,t]$
    \begin{equation*}
        \begin{split}
            \|\psi_u - \psi_s\|_{L_m(\Omega)} & \le \left \lVert \int_s^u g_r(\widetilde{Y}_r) dr\right \rVert_{L_m(\Omega)} + \lambda \int_s^u \| X_r - \widetilde{Y}_r\|_{L_m(\Omega)}dr \\
            & \le (t-s)^{\frac{1}{q'}} \|g\|_{L^q_t L_x^{\infty}} + \lambda (t-s) \|X-\widetilde{Y}\|_{\mathcal{C}^0_t L^m_{\omega}([0,1])},
        \end{split}
    \end{equation*}
    we deduce
    \begin{equation*}
        \begin{split}
            \|\mathbb{E}^s \delta A_{s,u,t}\|_{L_m(\Omega)} & \le C \int_u^t \|g_r\|_{\mathcal{C}^{\alpha}} \|\psi_u - \psi_s \|_{L_m(\Omega)} (r-u)^{(\alpha-1)H} dr \\
            & \le  C w_{g,\alpha,q}(s,t)^{\frac{1}{q}} (t-s)^{\frac{2}{q'} + (\alpha-1)H} \left( \|g\|_{L_t^q \mathcal{C}_x^{\infty}} + \lambda \|X-\widetilde{Y}\|_{\mathcal{C}^0_t L^m_{\omega}([0,1])} \right).
        \end{split}
    \end{equation*}
    Condition $\frac{1}{q} +\frac{2}{q'} + (\alpha-1)H = 1 + \frac{1}{q'} + (\alpha-1)H > 1$ holds by (\ref{timeInhomogeneousConditionAlpha2q}). The resulting inequality (\ref{timeInhoPsiTildeFiniteLemmaConclusion1}) comes from Proposition \ref{PropositionStochasticSewingLemma} and the conclusion (\ref{timeInhoPsiTildeFiniteLemmaConclusion2}) is straightforward.
\end{proof}

Second, we prove estimates on the decay of random integrals of processes $X$ and $\widetilde{Y}$ damped by the exponential weight with parameter $\lambda$. They provide the effective $\lambda$-exponent associated to the weighted integrals. Let us state such estimate for the difference term $g(X)-b^n(X)$.

\begin{proposition} \label{PropositionI2}
    Let $v : [0,1] \longrightarrow \mathbb{R}$ be a continuous function. Let $\alpha' \in \left(- 1/(2H), 0\right)$ be such that $\alpha' < \alpha < 0$ and $\tau \in (0,1]$ such that
    \begin{align} 
        \alpha' & > 1 - \frac{1}{q'H}, \label{PropositionI2Assumption1} \\
        \alpha' & >1-\frac{\tau}{H} - \frac{1}{q H}. \label{PropositionI2Assumption2}
    \end{align}
    Then there exists a constant $C=C(m,\alpha,\alpha',\tau)$ such that for any $n \in \mathbb{N}$, $(s,t) \in \Delta_{[0,1]}$, we have
    \begin{equation} \label{PropositionI2FirstInequality}
         \begin{split}
             & \left\lVert \int_s^t v_r  \big( g_r(X_r) - b^n_r(X_r) \big) \,dr \right\rVert_{L_m(\Omega)} \\
            & \qquad \le C \| v\|_{\mathcal{C}([s,t])}  w_{b_n - g,\alpha',q}(s,t)^{1/q}\,(t-s)^{\frac{1}{q'}+\alpha' H} \\
            & \qquad \qquad + C \| v\|_{\mathcal{C}([s,t])} [\varphi]_{\mathcal{C}^{\tau,b,\alpha,q}_t L^m_{\omega}([s,t])} \  w_{b_n-g,\alpha',q}(s,t)^{1/q} w_{b,\alpha,q}(s,t)^{1/q} \  (t-s)^{\frac{1}{q'}+ (\alpha'-1)H+ \tau} .
        \end{split}
    \end{equation}
\end{proposition}

\begin{proof}
    The proof consists in applying the stochastic sewing lemma with controls (Proposition \ref{PropositionStochasticSewingLemma}), following the same steps as for Lemma \ref{LemmaVariationGeneral}
\end{proof}

\begin{corollary} \label{CorollaryI2}
    Let $\alpha' \in (-\frac{1}{2H},0)$ be such that $ \alpha'< \alpha < 0$ and $\tau \in [0,1]$ such that conditions (\ref{PropositionI2Assumption1}) and (\ref{PropositionI2Assumption2}) hold. Introduce
    \begin{equation*}
        I_{2,n}(t) := \int_0^t e^{-\lambda (t-r)} \left(  g_r(X_r) - b^n_r(X_r) \right) \ dr, \qquad n \in \mathbb{N}
    \end{equation*}
    then there exists $C = C(m,\alpha,\alpha',\tau) > 0$ such that
    \begin{equation} \label{CorollaryI2SecondInequality}
        \begin{split}
            \left\lVert  I_{2,n} \right\rVert_{L^{p_H}_t L^m_{\omega}}  & \le C \| b_n - g\|_{L_t^q \mathcal{C}_x^{\alpha'}} \lambda^{-1-\alpha' H} 
             \\ &  \qquad + C  \|b_n - g\|_{L_t^q \mathcal{C}_x^{\alpha'}} \| b\|_{L_t^q \mathcal{C}_x^{\alpha}} [\varphi]_{\mathcal{C}^{\tau,b,\alpha,q}_t L^m_{\omega}([0,1])}  \lambda^{-\min \left(\frac{1}{{p_H}}, \frac{2}{q} \right) - \frac{1}{q'}-(\alpha'-1) H -\tau  }.
        \end{split}
    \end{equation}
\end{corollary}

\begin{proof}
    To prove (\ref{CorollaryI2SecondInequality}), define the adapted process
    \begin{equation*}
        F^n_t := \int_0^t  \left( g_r(X_r) - b^n_r(X_r) \right) dr.
    \end{equation*}
    Extending $F^n$ by $0$ over $(- \infty, 0)$, we have
    \begin{equation*}
        \begin{split}
            I_{2,n} (t) & = \int_0^t  (g_r(X_r)-b^n_r(X_r)) \left( \int_{t-r}^{\infty} \lambda e^{-\lambda h} dh \right) dr \\
            & = \lambda \int_0^\infty e^{-\lambda h} (F^n_t-F^n_{t-h}) dh,
        \end{split}
    \end{equation*}
    so we deduce
    \begin{equation*}
            \| I_{2,n} \|_{L_t^{p_H} L^m_{\omega}} \le \lambda \int_0^{\infty} e^{- \lambda h} \| F^n_{\cdot} - F^n_{\cdot-h}\|_{L_t^{p_H} L^m_{\omega}} dh.
    \end{equation*}
    Taking $v=1$, $s = (t-h) \vee 0$ in inequality (\ref{PropositionI2FirstInequality}) and integrating with respect to $t$ yields
    \begin{equation*}
         \begin{split}
             & \left\lVert F^n-F^n_{\cdot-h} \right\rVert_{L_t^{p_H} L^m_{\omega}(\Omega)} \\
            & \qquad \le C h^{1 + \alpha' H}  \|b_n-g \|_{L_t^q \mathcal{C}_x^{\alpha'}}
            + C  \|b_n-g \|_{L_t^q \mathcal{C}_x^{\alpha'}} \| b \|_{L_t^q \mathcal{C}_x^{\alpha}}[\varphi]_{\mathcal{C}^{\tau,b,\alpha,q}_t L^m_{\omega}([0,1])} h^{\min \left(\frac{1}{{p_H}}, \frac{2}{q} \right) + \frac{1}{q'}+(\alpha'-1) H +\tau}, 
        \end{split}
    \end{equation*}
    where we applied successively Lemma \ref{technicalLemma1} (with $z = 1$) and Lemma \ref{technicalLemma2}. Now for any $\theta > -2$, we have
    \begin{equation*}
        \lambda \int_0^{\infty} e^{-\lambda h} h^{1+\theta}dh = \Gamma(\theta + 2) \lambda^{-1-\theta}.
    \end{equation*}
    Using assumption (\ref{PropositionI2Assumption2}) and applying inequality above with $\theta = \alpha' H$ and $\theta = -1 + \min \left(\frac{1}{{p_H}}, \frac{2}{q} \right)+\frac{1}{q'} + (\alpha'-1)H + \tau$ yields (\ref{CorollaryI2SecondInequality}).
\end{proof}

We now establish the stochastic-sewing estimate for the difference $g(X)-g(\widetilde{Y})$ weighted by a function $v$.
\begin{proposition} \label{PropositionI1}
    Let $\alpha' <0$ be such that $\alpha'< \alpha$ and
    \begin{align} 
        \alpha' & > 1 - \frac{1}{q'H}, \label{PropositionI1AssumptionBeta1}\\
        \alpha' & > \frac{1}{2}- \frac{1}{2H}. \label{PropositionI1AssumptionBeta2}
    \end{align}
    Let $v : [0,1] \longrightarrow \mathbb{R}$ be a continuous function. Let $\tau \in (0,1]$ and $\mu\in(0,1)$ be such that
    \begin{align} 
        \alpha' & > 1-\frac{\tau}{H} - \frac{1}{q H}, \label{PropositionI1AssumptionTau}\\
        \alpha' & > \mu-\frac{1}{2H}. \label{PropositionI1AssumptionMu}
    \end{align}
    Then there exists a constant $C=C(m,\alpha,\alpha',\mu,\tau)$ such that for any $(s,t) \in \Delta_{[0,1]}$, we have
    \begin{equation} \label{PropositionI1FirstInequality}
         \begin{split}
             & \left\lVert \int_s^t v_r  \big(\ g_r(B^H_r+\varphi_r) - g_r(B^H_r+\psi_r)\,\big) \,dr \right\rVert_{L_m(\Omega)} \\
            & \qquad \le C \| v\|_{\mathcal{C}([s,t])}   w_{g,\alpha',q}(s,t)^{1/q}\,(t-s)^{\frac{1}{q'}+(\alpha'-\mu) H} \sup_{r \in [s,t]}\|X_r - \widetilde{Y}_r\|^{\mu}_{L_m(\Omega)} 
             \\ & \qquad \qquad + C \| v\|_{\mathcal{C}([s,t])} [\varphi]_{\mathcal{C}^{\tau,b,\alpha,q}_t L^m_{\omega}([s,t])} \  w_{g,\alpha',q}(s,t)^{1/q} \ w_{b,\alpha,q}(s,t)^{1/q} \ (t-s)^{\frac{1}{q'}+ (\alpha'-1)H+ \tau} \\
            & \qquad \qquad + C \| v\|_{\mathcal{C}([s,t])} [\widetilde{\psi}]_{\mathcal{C}^{\tau,g,\alpha,q}_tL^m_{\omega}([s,t])} \  w_{g,\alpha,q}(s,t)^{1/q} w_{g,\alpha',q}(s,t)^{1/q} \  (t-s)^{\frac{1}{q'}+ (\alpha'-1)H+ \tau} \\
            & \qquad \qquad + C \| v\|_{\mathcal{C}([s,t])} \ w_{g,\alpha',q}(s,t)^{1/q} (t-s)^{\frac{1}{q'} + (\alpha'-1)H} \lambda \int_s^t \|X_r - \widetilde{Y}_r \|_{L_m(\Omega)} dr. 
        \end{split}
    \end{equation}
\end{proposition}

\begin{proof}
    The proof follows from applying the stochastic-sewing lemma with controls (Proposition \ref{PropositionStochasticSewingLemma}) as in the proof of Lemma \ref{LemmaVariationGeneral}.
\end{proof}

\begin{proposition} \label{PropositionI1Part2}
    Under the same assumptions as Proposition \ref{PropositionI1}, there exists a constant $C=C(m,\alpha,\alpha',\mu,\tau)$ such that for any $(s,t) \in \Delta_{[0,1]}$
    \begin{equation} \label{PropositionI1SecondInequality}
        \begin{split}
            \sup_{r \in [s,t]} \|X_r - \widetilde{Y}_r\|_{L_m(\Omega)} & \le C \|X_s - \widetilde{Y}_s\|_{L_m(\Omega)} +  C \left(  w_{g,\alpha',q}(s,t)^{1/q}\,(t-s)^{\frac{1}{q'}+(\alpha'-\mu) H} \right)^{\frac{1}{1-\mu}} \\
            & \qquad + C [\varphi]_{\mathcal{C}^{\tau,b,\alpha,q}_t L^m_{\omega}([s,t])} \  w_{g,\alpha',q}(s,t)^{1/q} \ w_{b,\alpha,q}(s,t)^{1/q} \ (t-s)^{\frac{1}{q'}+ (\alpha'-1)H+ \tau} \\
            & \qquad + C[\widetilde{\psi}]_{\mathcal{C}^{\tau,g,\alpha,q}_tL^m_{\omega}([s,t])} \  w_{g,\alpha,q}(s,t)^{1/q} w_{g,\alpha',q}(s,t)^{1/q} \  (t-s)^{\frac{1}{q'}+ (\alpha'-1)H+ \tau} \\
            & \qquad + C  w_{g,\alpha',q}(s,t)^{1/q} (t-s)^{\frac{1}{q'} + (\alpha'-1)H} \lambda \int_s^t \|X_r - \widetilde{Y}_r \|_{L_m(\Omega)} dr \\
            & \qquad + C w_{b-g,\alpha',q}(s,t)^{1/q} (t-s)^{\frac{1}{q'} + \alpha' H} \\
            & \qquad + C [\varphi]_{\mathcal{C}^{\tau,b,\alpha,q}_t L^m_{\omega}([s,t])} w_{b-g,\alpha',q}(s,t)^{1/q} w_{b,\alpha,q}(s,t)^{1/q} (t-s)^{\frac{1}{q'} + (\alpha'-1)H + \tau}.
        \end{split}
    \end{equation}
\end{proposition}

\begin{proof}
    \textbf{Step 1: a resolvent formula and an estimate for the sup.} Let us prove the local supremum inequality (\ref{PropositionI1SecondInequality}). We start by expressing the difference $X_r-\widetilde{Y}_r$ for any $r \in [s,t]$ with respect to the value at the left-end point $s$. We use the fact that the resolvent kernel for the equation solved by $X - \widetilde{Y}$ is exponential.
    
    Denote for $n \in \mathbb{N}$
    \begin{equation*}
        \hat{X}^n_t := x + \int_0^t b^n_t(X_t)dt + B_t^H.
    \end{equation*}
    The following resolvent formula holds for $0 \le s \le r \le 1$
    \begin{equation*}
        \begin{split}
            (\hat{X}^n_r - \widetilde{Y}_r) & = e^{-\lambda(r-s)}(\hat{X}^n_s - \widetilde{Y}_s) + \int_s^r e^{-\lambda(r-u)} (g_u(X_u)-g_u(\widetilde{Y}_u))du \\
            & \qquad + \int_s^r e^{-\lambda(r-u)} (b^n_u(X_u)-g_u(X_u))du + \lambda \int_s^r  e^{-\lambda(r-u)} (\hat{X}_u^n - X_u)du.
        \end{split}
    \end{equation*}
    Moreover,
    \begin{equation*}
        |\lambda \int_s^r  e^{-\lambda(r-u)} (\hat{X}_u^n - X_u)du | \le (1- e^{-\lambda(r-s)}) \| \hat{X}^n - X \|_{\mathcal{C}([0,1])} \xrightarrow[n \longrightarrow  \infty]{} 0 \qquad \text{in probability,}
    \end{equation*}
    so taking a subsequence if necessary and letting $n \longrightarrow \infty$ yields
    \begin{equation*}
        |X_r - \widetilde{Y}_r | \le |X_s - \widetilde{Y}_s|  + \left| \int_s^r e^{-\lambda(r-u)} (g_u(X_u)-g_u(\widetilde{Y}_u))du \right| + \liminf_{n \longrightarrow \infty} \left|\int_s^r e^{-\lambda(r-u)} (b^n_u(X_u)-g_u(X_u))du \right|.
    \end{equation*}
    Taking the $L_m(\Omega)$ norm together with Fatou's lemma gives
    \begin{equation} \label{ProofPropositionI1InequalityVariationOfConstant}
        \begin{split}
            \|X_r - \widetilde{Y}_r \|_{L_m(\Omega)} & \le \|X_s - \widetilde{Y}_s\|_{L_m(\Omega)}  + \left \lVert\int_s^r e^{-\lambda(r-u)} (g_u(X_u)-g_u(\widetilde{Y}_u))du \right \rVert_{L_m(\Omega)} \\
            & \qquad \qquad + \liminf_{n \longrightarrow \infty} \left \lVert \int_s^r e^{-\lambda(r-u)} (b^n_u(X_u)-g_u(X_u))du  \right \rVert_{L_m(\Omega)}.
        \end{split}
    \end{equation}
    \textbf{Step 2: proof of inequality (\ref{PropositionI1SecondInequality}).} Apply (\ref{PropositionI1FirstInequality}) on $[s,r]$ with $v_u = e^{-\lambda(r-u)}$. Since $\|v\|_{\mathcal{C}([s,r])} \le 1$, we have
    \begin{equation*}
         \begin{split}
             & \left\lVert \int_s^r e^{-\lambda(r-u)} \big(\ g_u(X_u) - g_u(\widetilde{Y}_u)\,\big) \,du \right\rVert_{L_m(\Omega)} \\
            & \qquad \le C   w_{g,\alpha',q}(s,t)^{1/q}\,(t-s)^{\frac{1}{q'}+(\alpha'-\mu) H} \sup_{u \in [s,t]}\|X_u - \widetilde{Y}_u\|^{\mu}_{L_m(\Omega)} 
             \\ & \qquad \qquad + C  [\varphi]_{\mathcal{C}^{\tau,b,\alpha,q}_t L^m_{\omega}([s,t])} \  w_{g,\alpha',q}(s,t)^{1/q} \ w_{b,\alpha,q}(s,t)^{1/q} \ (t-s)^{\frac{1}{q'}+ (\alpha'-1)H+ \tau} \\
            & \qquad \qquad + C  [\widetilde{\psi}]_{\mathcal{C}^{\tau,g,\alpha,q}_tL^m_{\omega}([s,t])} \  w_{g,\alpha,q}(s,t)^{1/q} w_{g,\alpha',q}(s,t)^{1/q} \  (t-s)^{\frac{1}{q'}+ (\alpha'-1)H+ \tau} \\
            & \qquad \qquad + C  \ w_{g,\alpha',q}(s,t)^{1/q} (t-s)^{\frac{1}{q'} + (\alpha'-1)H} \lambda \int_s^t \|X_u - \widetilde{Y}_u \|_{L_m(\Omega)} du.
        \end{split}
    \end{equation*}
    Moreover, by Proposition \ref{PropositionI2}, we deduce from (\ref{PropositionI2FirstInequality}) that
    \begin{equation*}
         \begin{split}
             & \liminf_{n \longrightarrow \infty} \left\lVert \int_s^r e^{-\lambda(r-u)}  \big( g_u(X_u) - b^n_u(X_u) \big) \,du \right\rVert_{L_m(\Omega)} \\
            & \qquad \le C   w_{b - g,\alpha',q}(s,t)^{1/q}\,(t-s)^{\frac{1}{q'}+\alpha' H} \\
            & \qquad \qquad + C  [\varphi]_{\mathcal{C}^{\tau,b,\alpha,q}_t L^m_{\omega}([s,t])} \  w_{b-g,\alpha',q}(s,t)^{1/q} w_{b,\alpha,q}(s,t)^{1/q} \  (t-s)^{\frac{1}{q'}+ (\alpha'-1)H+ \tau}, 
        \end{split}
    \end{equation*}
    where we used Lemma \ref{SpaceOnlyGaussianRegProp} and the fact that $b^n \xrightarrow[n \longrightarrow \infty]{} b$ in $L^q_t\mathcal{C}^{\alpha-}_x$. Using those two inequalities above and taking the sup for $r \in [s,t]$ in (\ref{ProofPropositionI1InequalityVariationOfConstant}), we get
    \begin{equation*}
        \begin{split}
            \sup_{r \in [s,t]} \|X_r - \widetilde{Y}_r\|_{L_m(\Omega)} & \le C \|X_s - \widetilde{Y}_s\|_{L_m(\Omega)} +  C  w_{g,\alpha',q}(s,t)^{1/q}\,(t-s)^{\frac{1}{q'}+(\alpha'-\mu) H} \sup_{r \in [s,t]} \|X_r - \widetilde{Y}_r\|_{L_m(\Omega)}^{\mu} \\
            & \qquad + C [\varphi]_{\mathcal{C}^{\tau,b,\alpha,q}_t L^m_{\omega}([s,t])} \  w_{g,\alpha',q}(s,t)^{1/q} \ w_{b,\alpha,q}(s,t)^{1/q} \ (t-s)^{\frac{1}{q'}+ (\alpha'-1)H+ \tau} \\
            & \qquad + C[\widetilde{\psi}]_{\mathcal{C}^{\tau,g,\alpha,q}_tL^m_{\omega}([s,t])} \  w_{g,\alpha,q}(s,t)^{1/q} w_{g,\alpha',q}(s,t)^{1/q} \  (t-s)^{\frac{1}{q'}+ (\alpha'-1)H+ \tau} \\
            & \qquad + C  w_{g,\alpha',q}(s,t)^{1/q} (t-s)^{\frac{1}{q'} + (\alpha'-1)H} \lambda \int_s^t \|X_r - \widetilde{Y}_r \|_{L_m(\Omega)} dr \\
            & \qquad + C w_{b-g,\alpha',q}(s,t)^{1/q} (t-s)^{\frac{1}{q'} + \alpha' H} \\
            & \qquad + C [\varphi]_{\mathcal{C}^{\tau,b,\alpha,q}_t L^m_{\omega}([s,t])} w_{b-g,\alpha',q}(s,t)^{1/q} w_{b,\alpha,q}(s,t)^{1/q} (t-s)^{\frac{1}{q'} + (\alpha'-1)H + \tau}.
        \end{split}
    \end{equation*}
    Recall the following technical lemma: for $a,b,x \ge 0$ and $\mu \in (0,1)$
    \begin{equation*}
        x \le a + b x^{\mu} \implies x \le 2a + (2b)^{\frac{1}{1-\mu}}.
    \end{equation*}
   Taking $x = \sup_{r \in [s,t]} \|X_r - \widetilde{Y}_r\|_{L_m(\Omega)}$ and suitable $a,b$ yields (\ref{PropositionI1SecondInequality}).
\end{proof}

From Proposition \ref{PropositionI1}, we deduce the following corollary giving the effective $\lambda$-exponents in the case of a weight $\exp(-\lambda(t-\cdot))$ for the difference $g(X)-g(\widetilde{Y})$ in $L^{p_H}_t$-time regularity.
\begin{corollary} \label{CorollaryI1}
    Let $\alpha' < 0$ be such that $\alpha' < \alpha$, $\tau \in [0,1]$ and $\mu \in (0,1)$ be such that conditions (\ref{PropositionI1AssumptionBeta1}, \ref{PropositionI1AssumptionBeta2}, \ref{PropositionI1AssumptionTau}, \ref{PropositionI1AssumptionMu}) hold. Introduce
    \begin{equation*}
        I_1(t) := \int_0^t e^{-\lambda (t-r)} \left(  g_r(X_r) - g_r(\widetilde{Y}_r) \right) \ dr.
    \end{equation*}
    Assume furthermore that
    \begin{equation} \label{CorollaryI1AssumptionMuPQ}
        \mu \le 1 - \frac{{p_H}}{q}.
    \end{equation}
    Then there exists $C = C(m,\alpha,\alpha',\mu, \tau) > 0$ such that
    \begin{equation*}
        \begin{split}
            \left\lVert  I_1 \right\rVert_{L^{p_H}_t L^m_{\omega}}  & \le C \lambda^{H-1} |x-y| + C \| g\|_{L_t^q \mathcal{C}_x^{\alpha}} \lambda^{-1-(\alpha'-\mu) H} \| X- \widetilde{Y}\|_{L_t^{p_H} L^m_{\omega}}^{\mu} + C  \| g\|_{L_t^q \mathcal{C}_x^{\alpha}}^{\frac{1}{1-\mu}} \lambda^{- \frac{1 + (\alpha'-\mu)H}{1- \mu}} \\
            &  \qquad + C \| g\|_{L_t^q \mathcal{C}_x^{\alpha}} \left(   \| b\|_{L_t^q \mathcal{C}_x^{\alpha}} [\varphi]_{\mathcal{C}^{\tau,b,\alpha,q}_t L^m_{\omega}([0,1])} + \| g\|_{L_t^q \mathcal{C}_x^{\alpha}} [\widetilde{\psi}]_{\mathcal{C}^{\tau,g,\alpha,q}_tL^m_{\omega}([0,1])} \right) \\
            & \qquad \qquad \qquad \times\lambda^{-\min \left(\frac{1}{{p_H}}, \frac{2}{q} \right) - \frac{1}{q'}-(\alpha'-1) H -\tau  } \\ 
             &  \qquad + C \|g \|_{L_t^q \mathcal{C}_x^{\alpha}} \lambda^{-\frac{1}{q'} - (\alpha'-1) H} \  \|X-\widetilde{Y}\|_{L_t^{p_H} L^m_{\omega}} \\
             & \qquad + C \| b-g\|_{L_t^q \mathcal{C}_x^{\alpha'}} \lambda^{-1-\alpha' H} \\
             & \qquad + C \| b-g\|_{L_t^q \mathcal{C}_x^{\alpha'}} \| b\|_{L_t^q \mathcal{C}_x^{\alpha}} [\varphi]_{\mathcal{C}^{\tau,b,\alpha,q}_t L^m_{\omega}([0,1])} \lambda^{- \min \left(\frac{1}{{p_H}}, \frac{2}{q} \right) - \frac{1}{q'} - (\alpha' - 1)H - \tau}.
        \end{split}
    \end{equation*}
\end{corollary}

\begin{proof}
    Define the adapted process
    \begin{equation*}
        F_t := \int_0^t  \left( g_r(X_r) - g_r(\widetilde{Y}_r) \right) dr.
    \end{equation*}
    Extending $F$ by $0$ over $(- \infty, 0)$ and as in the proof of Corollary \ref{CorollaryI2}, we get
    \begin{equation*}
            \| I_1 \|_{L_t^{p_H} L^m_{\omega}} \le \lambda \int_0^{\infty} e^{- \lambda h} \| F_{\cdot} - F_{\cdot-h}\|_{L_t^{p_H} L^m_{\omega}} dh.
    \end{equation*}
    By assumptions, Proposition \ref{PropositionI1} holds. Insert the local supremum estimate (\ref{PropositionI1SecondInequality}) into the $g(X)-g(\widetilde{Y})$ equation (\ref{PropositionI1FirstInequality}) with $v = 1$ and use the following Young inequality
    \begin{equation*}
        \forall x, y \ge 0, \qquad x y \le  (1- \mu)x^{\frac{1}{1-\mu}} + \mu y^{\frac{1}{\mu}} \le x ^{\frac{1}{1-\mu}} + y^{\frac{1}{\mu}}, 
    \end{equation*}
    and get
    \begin{equation*}
         \begin{split}
             & \left\lVert \int_s^t  \big(\ g_r(X_r) - g_r(\widetilde{Y}_r) \big) \,dr \right\rVert_{L_m(\Omega)} \\
            & \qquad \le C   w_{g,\alpha',q}(s,t)^{1/q}\,(t-s)^{\frac{1}{q'}+(\alpha'-\mu) H} \|X_s - \widetilde{Y}_s\|^{\mu}_{L_m(\Omega)} \\
            & \qquad \qquad + C  \left(w_{g,\alpha',q}(s,t)^{1/q}\,(t-s)^{\frac{1}{q'}+(\alpha'-\mu) H} \right)^{\frac{1}{1-\mu}} \\
             \\ & \qquad \qquad + C  [\varphi]_{\mathcal{C}^{\tau,b,\alpha,q}_t L^m_{\omega}([s,t])} \  w_{g,\alpha',q}(s,t)^{1/q} \ w_{b,\alpha,q}(s,t)^{1/q} \ (t-s)^{\frac{1}{q'}+ (\alpha'-1)H+ \tau} \\
            & \qquad \qquad + C  [\widetilde{\psi}]_{\mathcal{C}^{\tau,g,\alpha,q}_tL^m_{\omega}([s,t])} \  w_{g,\alpha,q}(s,t)^{1/q} w_{g,\alpha',q}(s,t)^{1/q} \  (t-s)^{\frac{1}{q'}+ (\alpha'-1)H+ \tau} \\
            & \qquad \qquad + C \ w_{g,\alpha',q}(s,t)^{1/q} (t-s)^{\frac{1}{q'} + (\alpha'-1)H} \lambda \int_s^t \|X_r - \widetilde{Y}_r \|_{L_m(\Omega)} dr \\
            & \qquad \qquad + C w_{b-g,\alpha',q}(s,t)^{1/q} (t-s)^{\frac{1}{q'} + \alpha' H} \\
            & \qquad \qquad + C [\varphi]_{\mathcal{C}^{\tau,b,\alpha,q}_t L^m_{\omega}([s,t])} w_{b-g,\alpha',q}(s,t)^{1/q} w_{b,\alpha,q}(s,t)^{1/q} (t-s)^{\frac{1}{q'} + (\alpha'-1)H + \tau}.
        \end{split}
    \end{equation*}
    Now taking $s = (t-h) \vee 0$ and integrating with respect to $t$, we get
    \begin{equation} \label{ProofCorollaryI1Inequalityinh}
         \begin{split}
             & \left\lVert F-F_{\cdot-h} \right\rVert_{L_t^{p_H} L^m_{\omega}(\Omega)} \\
            & \qquad \le C h^{1-H} |x-y| + C h^{\frac{1}{q'}+(\alpha'-\mu) H}   \left\lVert w_{g,\alpha',q}(\cdot-h,\cdot)^{1/q}\,\|X_{\cdot - h} - \widetilde{Y}_{\cdot - h}\|^{\mu}_{L_m(\Omega)}   \right\rVert_{L_t^{p_H}} \\
            & \qquad \qquad +C \left \lVert w_{g,\alpha',q}(\cdot-h,\cdot)^{\frac{1}{q(1-\mu)}} \right \rVert_{L_t^{p_H}} \, h^{\frac{1/q'+(\alpha'-\mu) H}{1-\mu}} \\
             & \qquad \qquad + C  [\varphi]_{\mathcal{C}^{\tau,b,\alpha,q}_t L^m_{\omega}([0,1])} h^{\frac{1}{q'}+(\alpha'-1) H +\tau} \left\lVert  w_{g,\alpha',q}(\cdot - h,\cdot)^{1/q}  w_{b,\alpha,q}(\cdot - h,\cdot)^{1/q} \, \right\rVert_{L_t^{p_H}}   \\ 
             & \qquad \qquad + C  [\widetilde{\psi}]_{\mathcal{C}^{\tau,g,\alpha,q}_tL^m_{\omega}([0,1])} h^{\frac{1}{q'}+(\alpha'-1) H +\tau} \left\lVert  w_{g,\alpha,q}(\cdot - h,\cdot)^{1/q} w_{g,\alpha',q}(\cdot - h,\cdot)^{1/q} \, \right\rVert_{L_t^{p_H}}   \\ 
             & \qquad \qquad + C \lambda h^{\frac{1}{q'} + (\alpha'-1) H} \  \left\lVert w_{g,\alpha',q}(\cdot-h,\cdot)^{1/q}  \  \int_{\cdot - h}^{\cdot} \|X_r - \widetilde{Y}_r \|_{L_m(\Omega)} dr  \right \rVert_{L_t^{p_H} } \\
             & \qquad \qquad + C \| b-g\|_{L_t^q \mathcal{C}_x^{\alpha'}} h^{1 + \alpha' H} \\
             & \qquad \qquad + C  [\varphi]_{\mathcal{C}^{\tau,b,\alpha,q}_t L^m_{\omega}([0,1])} h^{\frac{1}{q'} + (\alpha'-1)H + \tau} \left \lVert w_{b-g,\alpha',q}(\cdot - h,\cdot)^{1/q} w_{b,\alpha,q}(\cdot - h,\cdot)^{1/q} \right \rVert_{L_t^{p_H}},
        \end{split}
    \end{equation}
    where we used
    \begin{equation*}
        \|X_{(t-h) \vee 0} - \widetilde{Y}_{(t-h) \vee 0}\|_{L_m(\Omega)} \le \|X_{t-h} - \widetilde{Y}_{t-h}\|_{L_m(\Omega)} + |x-y| \mathbbm{1}_{h > t}
    \end{equation*}
    and Young's  inequality.
    Now, we need to estimate those $L^{p_H}$ norms of controls in the above inequality. 
    For the second term, by assumption (\ref{CorollaryI1AssumptionMuPQ}), we can apply Lemma \ref{technicalLemma1} and we get
    \begin{equation} \label{ProofCorollaryI1FirstTerm}
         \left\lVert w_{g,\alpha',q}(\cdot-h,\cdot)^{1/q}\,\|X_{\cdot - h} - \widetilde{Y}_{\cdot - h}\|^{\mu}_{L_m(\Omega)}   \right\rVert_{L_t^{p_H}} \le h^{1/q} \|g\|_{L_t^q \mathcal{C}^{\alpha}_x} \|X - \widetilde{Y}\|_{L_t^{p_H} L^m_{\omega}}^{\mu}.
    \end{equation} For the third term, apply the following inequality
    \begin{equation} \label{ProofCorollaryI1SecondTerm}
        \left \lVert w_{g,\alpha',q}(\cdot-h,\cdot)^{\frac{1}{q(1-\mu)}} \right \rVert_{L_t^{p_H}} \le h^{\frac{1}{q(1-\mu)}} \|g\|_{L_t^q \mathcal{C}_x^{\alpha}}^{\frac{1}{1-\mu}}.
    \end{equation}
    where we used the fact that $\frac{p_H}{q(1-\mu)} \le 1$ and we applied Jensen's inequality. For the fourth, the fifth and the eighth terms, by Lemma \ref{technicalLemma2} we have
    \begin{align}
        \left\lVert  w_{g,\alpha',q}(\cdot - h,\cdot)^{1/q}  w_{b,\alpha,q}(\cdot - h,\cdot)^{1/q} \, \right\rVert_{L_t^{p_H}} & \le  h^{\min \left(\frac{1}{{p_H}}, \frac{2}{q} \right)} \| b\|_{L_t^q \mathcal{C}_x^{\alpha}} \| g\|_{L_t^q \mathcal{C}_x^{\alpha}}, \label{ProofCorollaryI1ThirdTerm} \\
        \left\lVert w_{g,\alpha,q}(\cdot -h,\cdot)^{1/q} w_{g,\alpha',q}(\cdot -h,\cdot)^{1/q} \right \rVert_{L_t^{p_H} } & \le h^{\min \left(\frac{1}{{p_H}}, \frac{2}{q} \right)} \| g\|_{L_t^q \mathcal{C}_x^{\alpha}}^2, \label{ProofCorollaryI1FourthTerm} \\
        \left\lVert  w_{b-g,\alpha',q}(\cdot - h,\cdot)^{1/q}  w_{b,\alpha,q}(\cdot - h,\cdot)^{1/q} \, \right\rVert_{L_t^{p_H}} & \le h^{\min \left(\frac{1}{{p_H}}, \frac{2}{q} \right)} \| b\|_{L_t^q \mathcal{C}_x^{\alpha}} \|b- g\|_{L_t^q \mathcal{C}_x^{\alpha'}}.\label{ProofCorollaryI1SeventhTerm}
    \end{align}
    For the sixth term, apply Lemma \ref{technicalLemma3} with $z = \| X-\widetilde{Y}\|_{L_m(\Omega)}$ (which is in $L^{p_H}([0,1])$ since $\| \| X-\widetilde{Y}\|_{L_m(\Omega)} \|_{L_t^{p_H}} \le \| X-\widetilde{Y}\|_{\mathcal{C}^0_t L^m_{\omega}(\Omega)} < \infty$ ) and get
    \begin{equation} \label{ProofCorollaryI1FifthTerm}
        \left\lVert w_{g,\alpha',q}(\cdot-h,\cdot)^{1/q}  \  \int_{\cdot - h}^{\cdot} \|X_r - \widetilde{Y}_r \|_{L_m(\Omega)} dr  \right \rVert_{L_t^{p_H} } \le  h \| g\|_{L_t^q \mathcal{C}^{\alpha}_x}  \| X-\widetilde{Y}\|_{L_t^{p_H} L^m_{\omega}}.
    \end{equation}
    Combining (\ref{ProofCorollaryI1FirstTerm}), (\ref{ProofCorollaryI1SecondTerm}), (\ref{ProofCorollaryI1ThirdTerm}), (\ref{ProofCorollaryI1FourthTerm}), (\ref{ProofCorollaryI1SeventhTerm}) and (\ref{ProofCorollaryI1FifthTerm})  inside (\ref{ProofCorollaryI1Inequalityinh}) gives
    \begin{equation*}
         \begin{split}
             & \left\lVert F-F_{\cdot-h} \right\rVert_{L_t^{p_H} L^m_{\omega}(\Omega)} \\
             & \qquad\le C h^{1-H}|x-y| + C \| g\|_{L_t^q \mathcal{C}_x^{\alpha}} h^{1+(\alpha'-\mu) H} \| X- \widetilde{Y}\|_{L_t^{p_H} L^m_{\omega}}^{\mu} + C h^{\frac{1+(\alpha'-\mu)H}{1-\mu}} \|g\|_{L_t^q \mathcal{C}_x^{\alpha}}^{\frac{1}{1-\mu}}\\ 
             & \qquad  \quad + C \| g\|_{L_t^q \mathcal{C}_x^{\alpha}} \left(   \| b\|_{L_t^q \mathcal{C}_x^{\alpha}} [\varphi]_{\mathcal{C}^{\tau,b,\alpha,q}_t L^m_{\omega}([0,1])} + \| g\|_{L_t^q \mathcal{C}_x^{\alpha}} [\widetilde{\psi}]_{\mathcal{C}^{\tau,g,\alpha,q}_tL^m_{\omega}([0,1])} \right)  h^{\min \left(\frac{1}{{p_H}}, \frac{2}{q} \right) + \frac{1}{q'}+(\alpha'-1) H +\tau  }   \\ 
             & \qquad \quad + C \|g \|_{L_t^q \mathcal{C}_x^{\alpha}} \lambda h^{1+\frac{1}{q'} + (\alpha'-1) H} \  \|X-\widetilde{Y}\|_{L_t^{p_H} L^m_{\omega}} \\
             & \qquad \quad + C \|b-g\|_{L_t^q \mathcal{C}_x^{\alpha'}} h^{1 + \alpha' H} + C [\varphi]_{\mathcal{C}^{\tau,b,\alpha,q}_t L^m_{\omega}([0,1])} h^{\min \left(\frac{1}{{p_H}}, \frac{2}{q} \right) + \frac{1}{q'}+(\alpha'-1)H + \tau} \|b\|_{L_t^q \mathcal{C}_x^{\alpha}} \|b-g\|_{L_t^q \mathcal{C}_x^{\alpha'}}.
        \end{split}
    \end{equation*}
    The conclusion follows exactly as in the proof of Corollary \ref{CorollaryI2}.
\end{proof}

\subsection{Closing of the proof} \label{TimeInhomSubsectionClosing}

In this subsection, we close the proof of weak uniqueness. The whole demonstration hinges on the following lemma controlling the Wasserstein distance between the solution of the original equation $X$ and the solution of the approximated equation $Y$. It extends \cite[Lemma 4.1]{butkovskyMytnik}. Let us recall the standing assumptions $H < 1/2$, $2 < q < \infty$ and $\alpha < 0$ such that (\ref{timeInhomogeneousConditionAlpha1}) and (\ref{timeInhomogeneousConditionAlpha2q}) hold.

\begin{lemma} \label{lemma4.1}
    Let $x,y \in \mathbb{R}^d$, $b \in L_t^{q}\mathcal{C}_x^{\alpha}$. Let $g$ be a measurable function in $L_t^{q}\mathcal{C}^{\infty}_x$. Let $(\Omega, \mathcal{F}, \mathbb{P}, \mathbb{F} = (\mathcal{F}_{t})_{t \in [0,1]})$ be a probability space. Let $(X, B^H)$ be any weak solution to \ref{singularSDEtimeInhomo} on this space in the class $\mathcal{V}(b,\alpha,\frac{1+H}{2}-\frac{1}{q},q)$ if $q > \frac{2}{1-H}$ or the class $\mathcal{V}(b,\alpha,H,q)$ if $q \le \frac{2}{1-H}$. Let $(Y,B^H)$ be a strong solution to $SDE(y;g)$ on the same filtered probability space. Then there exist constants $C, \epsilon >0$ which depend only on $\alpha$, $H$, $d$, $q$ such that
    \begin{equation} \label{lemma4.1result}
        W_{\| \cdot\|\wedge 1}(\Law_{\mathbb{P}}(X,B^H), \Law_{\mathbb{P}}(Y,B^H)) \le C \Gamma(\| b-g\|_{L_t^q\mathcal{C}_x^{\alpha - \epsilon}}^{\frac{\epsilon}{8}} + |x-y|^{\frac{\epsilon}{8}}),
    \end{equation}
    for $$\Gamma := \begin{cases}
    \left(1+\| g\|_{{L_t^q\mathcal{C}_x^{\alpha}}}^{\frac{26}{\varepsilon}} + \| b\|_{L_t^q\mathcal{C}_x^{\alpha}}^{\frac{26}{\varepsilon}}\right) ^{\zeta(H,q)}(1+|x|+|y|) \quad \text{if $q > \frac{2}{1-H}$}\\
    \left(1+\| g\|_{{L_t^q\mathcal{C}_x^{\alpha}}}^{\frac{26}{\varepsilon}} + \| b\|_{L_t^q\mathcal{C}_x^{\alpha}}^{\frac{26}{\varepsilon}}\right) ^{q-1}(1+|x|+|y|) \quad \text{if $2 <q \le \frac{2}{1-H}$}.
    \end{cases} $$
    
\end{lemma}

Instead of comparing directly $X$ and $Y$, we compare on the one hand the weak solution $X$ and the generalised coupling process $\widetilde{Y}$ and on the other hand the generalised coupling process $\widetilde{Y}$ and the regular solution $Y$. As in \cite[Lemma 4.3]{butkovskyMytnik}, we use Girsanov's theorem.

\begin{lemma} \label{lemma4.3}
    There exists a constant $C >0$ such that
    \begin{equation} \label{Lemma4.3Conclusion}
        d_{TV}(\Law_{\mathbb{P}}(Y,B^H), \Law_{\mathbb{P}}(\widetilde{Y},\widetilde{B}^H)) \le C \lambda \Big \| \| X-\widetilde{Y}\|_{L_t^{p_H}} \Big \|_{L_2(\Omega)}.
    \end{equation}
\end{lemma}

\begin{proof}
    Fix $N > 0$ and define for $t \in [0,1]$
    \begin{equation*}
        \beta_N(t) := \lambda (X_t - \widetilde{Y}_t) \mathbbm{1}_{|X_t - \widetilde{Y}_t| \le N}, \qquad \widetilde{B}^{H,N}_t : = B_t^H + \int_0^t \beta_N(r) \ dr.
    \end{equation*}
    There exists an equivalent probability measure $\widetilde{\mathbb{P}}^N$ such that the process $\widetilde{B}^{H,N}$ is a $(\mathcal{F}_t)_{t \in [0,1]}$-fractional Brownian motion under this measure and
    \begin{equation*}
        \frac{d\widetilde{\mathbb{P}}^N}{d\mathbb{P}} = \exp \left( - \int_0^1 v_s^N dW_s - \frac{1}{2}\int_0^1 |v_s^N|^2  ds\right),
    \end{equation*}
    where $W$ is a Brownian motion and
    \begin{equation*}
        v_t^N := c_H t^{H-\frac{1}{2}} \ \int_0^t (t-s)^{-H-\frac{1}{2}} s^{\frac{1}{2}-H} \beta_N(s) ds, \qquad t \in [0,1]
    \end{equation*}
    Let $\widetilde{Y}_N$ be a strong solution to $SDE(y;g)$ on the space $(\Omega, \mathcal{F}, \widetilde{\mathbb{P}}^N)$. It exists since $g \in L^q_t \Lip_x$ and strong well-posedness holds. So we still have $\Law_P((Y,B^H)) = \Law_{\widetilde{P}^N}((\widetilde{Y}_N,\widetilde{B}^{H,N}))$.
    We have
    \begin{equation*}
        \begin{split}
            |v_t^N|^2 & \le C_H \left(  \int_0^t \left(\frac{t}{s}\right)^{H-\frac{1}{2}} (t-s)^{-H-\frac{1}{2}} |\beta_N(s)| ds \right)^2 \\
            & \le C_H \left(  \int_0^t (t-s)^{-H-\frac{1}{2}} |\beta_N(s)| ds \right)^2 \\
            & \le C_H \ \lambda^2 \ \left( I_{\frac{1}{2}-H} \left( |X-\widetilde{Y}| \right) (t)  \right)^2 \ \wedge N^2,
        \end{split}
    \end{equation*}
    so that by Lemma \ref{technicalLemmaInequalityHLS}, since $\frac{1}{2} = (1-H) - (\frac{1}{2}-H)$ , we have
    \begin{equation*}
        \begin{split}
            \left(\int_0^1 |v_t^N|^2 dt\right)^\frac{1}{2} & \le C_H \ \lambda \left( \ \left \lVert I_{\frac{1}{2}-H} \left( |X-\widetilde{Y}| \right) \right \rVert_{L^2(0,1)} \wedge N \right) \\
            & \le C_H \ \lambda \ \left( \left \lVert X-\widetilde{Y} \right \rVert_{L^{p_H}(0,1)} \wedge N \right).
        \end{split}
    \end{equation*}
    We deduce
    \begin{equation*}
        d_{TV}(\Law_{\mathbb{P}}(Y,B^H), \Law_{\mathbb{P}}(\widetilde{Y}^N, \widetilde{B}^{H,N})) \le \frac{1}{2} \left( \int_0^1 \mathbb{E}^{\mathbb{P}}|v_s^N|^2 ds \right)^{1/2} \le \frac{C_H}{2} \ \lambda \ \| \| X-\widetilde{Y}\|_{L^{p_H}(0,1)} \|_{L_2(\Omega)},
    \end{equation*}
    where we used the fact that $v^N \in L^{2}([0,1] \times \Omega)$ to conclude that the expected value of the stochastic integral is $0$.

    Moreover, as in \cite[Lemma 4.3]{butkovskyMytnik}, we see that on the set $\{ \|X-\widetilde{Y}\|_{\mathcal{C}([0,1])} \le N \}$, we can apply the Gronwall lemma to $\widetilde{Y} - \widetilde{Y}_N$ (since $g \in L^q_t \Lip_x$) and we have $\widetilde{Y}_N = \widetilde{Y}$. Therefore
    \begin{equation*}
        d_{TV}(\Law_{\mathbb{P}}(\widetilde{Y}_N, \widetilde{B}^{H,N}),\Law_{\mathbb{P}}(\widetilde{Y}, \widetilde{B}^{H})) \le \mathbb{P}(\|X-\widetilde{Y}\|_{\mathcal{C}([0,1])} > N).
    \end{equation*}
    We conclude that
    \begin{equation*}
        \begin{split}
            d_{TV}(\Law_{\mathbb{P}}(Y, B^H),\Law_{\mathbb{P}}(\widetilde{Y}, \widetilde{B}^{H})) & \le  d_{TV}(\Law_{\mathbb{P}}(Y,B^H), \Law_{\mathbb{P}}(\widetilde{Y}^N, \widetilde{B}^{H,N})) + \\ & \qquad + d_{TV}(\Law_{\mathbb{P}}(\widetilde{Y}_N, \widetilde{B}^{H,N}),\Law_{\mathbb{P}}(\widetilde{Y}, \widetilde{B}^{H})) \\
            & \le \frac{C_H}{2} \ \lambda \ \| \| X-\widetilde{Y}\|_{L^{p_H}([0,1])} \|_{L_2(\Omega)} + \mathbb{P}(\|X-\widetilde{Y}\|_{\mathcal{C}([0,1])} > N)
        \end{split}
    \end{equation*}
    and since $ \mathbb{P}(\|X-\widetilde{Y}\|_{\mathcal{C}([0,1])} > N) \longrightarrow_{N \longrightarrow \infty} 0$, we deduce (\ref{Lemma4.3Conclusion}) letting $N \longrightarrow \infty$.
\end{proof}
Now, we show that the window of admissible parameters is non-empty.

\begin{lemma} \label{lemmaConditionsMu}
    There exists $\mu \in (0, \frac{1}{2})$ such that
    \begin{equation} \label{lemmaConditionsMuConditions}
        1  < \frac{1 + (\alpha- \mu)H}{1-\mu}, \qquad \mu  \le 1 - \frac{p_H}{q}, \qquad  \mu  < \alpha + \frac{1}{2H}.
    \end{equation}
\end{lemma}

\begin{proof}
    Recall that $p_H = \frac{1}{1-H}$ and $q > 2$. We see that the first inequality is equivalent to
    \begin{equation*}
        \mu > - \frac{\alpha H}{1-H}.
    \end{equation*}
    Moreover, notice that
    \begin{equation*}
        \alpha > \frac{1}{2} - \frac{1}{2H} \quad  \Longleftrightarrow \quad -\frac{\alpha H}{1-H} < \alpha + \frac{1}{2H} 
    \end{equation*}
    and
    \begin{equation*}
        \alpha > 1 - \frac{1}{q'H} \quad \Longleftrightarrow \quad -\frac{\alpha H}{1-H} < 1 - \frac{p_H}{q}.
    \end{equation*}
    So we can take $\mu > 0$ satisfying conditions (\ref{lemmaConditionsMuConditions}). Moreover, since
    \begin{equation*}
        \alpha > \frac{1}{2} - \frac{1}{2H} \quad  \Longleftrightarrow \quad - \frac{\alpha H}{1-H} < \frac{1}{2},
    \end{equation*}
    such $\mu$ in $(0,\frac{1}{2})$ does exist.
\end{proof}

Such $\mu$ is fixed in the following. The next lemma controls $(X-\widetilde{Y})$ in $L^{p_H}$-time regularity and shows that the exponent over the $\lambda$ term is less than $1$.

\begin{lemma} \label{lemma4.4}
    Let $\varepsilon > 0$ be such that
    \begin{align} 
        6 \varepsilon & < \frac{1 + (\alpha-\mu)H}{1-\mu} -1, \label{lemma4.4ConditionEpsilon1} \\
        6 \varepsilon & < \frac{1}{2} + \left(\alpha - \frac{1}{2} \right)H, \label{lemma4.4ConditionEpsilon3} \\
        6 \varepsilon& < \frac{1}{q'}  + (\alpha - 1)H.  \label{lemma4.4ConditionEpsilon4}
    \end{align}
    Then there exist constants $C = C(\varepsilon)$, $C_0 = C_0(\varepsilon) > 1$ such that for any
    \begin{equation} \label{lemma4.4conditionLambda}
        \lambda > \begin{cases}
            C_0  \left( 1+  \| b\|_{L_t^q \mathcal{C}_x^{\alpha}}^{\frac{6}{\epsilon}} + \| g\|_{L_t^q \mathcal{C}_x^{\alpha}}^{\frac{6}{\epsilon}} \right)^{\zeta(H,q)} \qquad \text{if $q > \frac{2}{1-H}$} \\
            C_0 \left( 1+  \| b\|_{L_t^q \mathcal{C}_x^{\alpha}}^{\frac{6}{\epsilon}} + \| g\|_{L_t^q \mathcal{C}_x^{\alpha}}^{\frac{6}{\epsilon}} \right)^{q-1} \qquad \text{if $q \le \frac{2}{1-H}$}.
        \end{cases}
    \end{equation}
    one has
    \begin{equation}
        \| X- \widetilde{Y}\|_{L_t^{p_H} L^m_{\omega}} \le C \lambda^{-1-\varepsilon/2} + C \lambda^{\varepsilon} (\| b-g \|_{L_t^q \mathcal{C}_x^{\alpha-\varepsilon}} + |x-y|).
    \end{equation}
\end{lemma}

\begin{proof}
   For any $n \in \mathbb{N}$, let $(b^n)_{n \in \mathbb{N}}$ be the regularised sequence as in the beginning of Section \ref{sectionTimeInho}.
   
    \textbf{Step 1: resolvent representation and increment estimate.} Similarly to \cite[proof of Lemma 4.4]{butkovskyMytnik}, we have for $(s,t) \in \Delta_{[0,1]}$ and $\varepsilon > 0$
    \begin{equation} \label{Lemma4.4Step1BM}
        |(X_t-\widetilde{Y}_t) - (X_s-\widetilde{Y}_s)| \le |I_{1}(s,t)| +  \liminf_{n \longrightarrow \infty} |I_{2,n}(s,t)| + \lambda^{\varepsilon} |t-s|^{\varepsilon}|X_s-\widetilde{Y}_s|,
    \end{equation}
    where
    \begin{equation*}
        I_{1}(s,t) = \int_s^t e^{-\lambda(t-r)}(g(X_r) - g(\widetilde{Y}_r)) dr, \qquad I_{2,n}(s,t) =\int_s^t e^{-\lambda(t-r)} (g(X_r) -b^n(X_r) )dr.
    \end{equation*}

    \textbf{Step 2: stochastic-sewing estimates in $L^{p_H}_t L_{\omega}^m$.} Taking $s=0$ in (\ref{Lemma4.4Step1BM}) and passing to the $L_t^{p_H} L^m_{\omega}$ norm, we get :
    \begin{equation*}
        \|X-\widetilde{Y}\|_{L_t^{p_H} L^m_{\omega}}  \le \| I_{1} \|_{L_t^{p_H} L^m_{\omega}} +  \liminf_{n \longrightarrow \infty} \|I_{2,n}\|_{L_t^{p_H} L^m_{\omega}} + 2 \lambda^{\varepsilon} |x-y|.
    \end{equation*}

    Now by Lemma \ref{lemmaConditionsMu}, there exists $\mu \in (0,\frac{1}{2})$ satisfying (\ref{lemmaConditionsMuConditions}). Fix now $\varepsilon >0$ verifying conditions (\ref{lemma4.4ConditionEpsilon1}), (\ref{lemma4.4ConditionEpsilon3}) and (\ref{lemma4.4ConditionEpsilon4}).

    \textit{In the case $2 < q \le \frac{2}{1-H}$ :} we have $\min \left(\frac{1}{{p_H}}, \frac{2}{q} \right) = \frac{1}{p_H}$. Choose $\tau = H$ which satisfies condition (\ref{PropositionI1AssumptionTau}) of Corollary \ref{CorollaryI1} since $-\frac{1}{qH} \le \frac{1}{2}-\frac{1}{2H}< \alpha$. By Corollary \ref{CorollaryI1} with $\alpha' = \alpha - \varepsilon$, we get
    \begin{equation*}
        \begin{split}
            \left\lVert  I_1 \right\rVert_{L_t^{p_H} L^m_{\omega}}  & \le C \lambda^{H-1} |x-y| +  C \| g\|_{L_t^q \mathcal{C}_x^{\alpha}} \lambda^{-1-(\alpha-\varepsilon-\mu) H} \| X- \widetilde{Y}\|_{L_t^{p_H} L^m_{\omega}}^{\mu} +  C \lambda^{-\frac{1+(\alpha-\varepsilon-\mu)H}{1-\mu}} \|g\|_{L_t^q \mathcal{C}_x^{\alpha}}^{\frac{1}{1-\mu}}
             \\ &  \quad + C \| g\|_{L_t^q \mathcal{C}_x^{\alpha}} \left(   \| b\|_{L_t^q \mathcal{C}_x^{\alpha}} [\varphi]_{\mathcal{C}^{H,b,\alpha,q}_t L^m_{\omega}([0,1])} + \| g\|_{L_t^q \mathcal{C}_x^{\alpha}} [\widetilde{\psi}]_{\mathcal{C}^{H,g,\alpha,q}_t L^m_{\omega}([0,1])} \right) \lambda^{-1 -\frac{1}{q'}-(\alpha-\varepsilon-1) H   } \\ 
             &  \quad + C \|g \|_{L_t^q \mathcal{C}_x^{\alpha}} \lambda^{-\frac{1}{q'} - (\alpha-\varepsilon-1) H} \  \|X-\widetilde{Y}\|_{L_t^{p_H} L^m_{\omega}} \\
             & \quad  + C \|b-g\|_{L_t^q \mathcal{C}_x^{\alpha-\varepsilon}} \lambda^{-1 - (\alpha-\varepsilon) H} \\
             & \quad + C [\varphi]_{\mathcal{C}^{\tau,b,\alpha,q}_t L^m_{\omega}([0,1])} \lambda^{-\min \left(\frac{1}{{p_H}}, \frac{2}{q} \right) -\frac{1}{q'}-(\alpha-\varepsilon-1)H - \tau} \|b\|_{L_t^q \mathcal{C}_x^{\alpha}} \|b-g\|_{L_t^q \mathcal{C}_x^{\alpha-\varepsilon}}.
        \end{split}
    \end{equation*}
    Notice that here, unlike \cite{butkovskyMytnik}, we need to take two parameters $\alpha'= \alpha-\varepsilon <  \alpha$ because convergence in $L_t^q \mathcal{C}_x^{\alpha-}$ is weaker than convergence of $\|b-g\|_{L_t^q \mathcal{C}_x^{\alpha}}$. Now, for the second term, we have by Young's inequality and condition (\ref{lemma4.4ConditionEpsilon1})
    \begin{equation*}
        \begin{split}
            \|g\|_{L_t^q \mathcal{C}^{\alpha}_x} \ \lambda^{-1-(\alpha-\varepsilon - \mu)H} \| X- \widetilde{Y}\|_{L_t^{p_H} L^m_{\omega}}^{\mu} & \le \lambda^{-2\varepsilon} \| X- \widetilde{Y}\|_{L_t^{p_H} L^m_{\omega}} + \lambda^{-2\varepsilon} \|g\|_{L_t^q \mathcal{C}_x^{\alpha}}^{\frac{1}{1-\mu}} \lambda^{ - \frac{1 + (\alpha- \mu)H}{1-\mu} + \frac{3 \varepsilon}{1-\mu}}  \\
            & \le \lambda^{-2\varepsilon} \| X- \widetilde{Y}\|_{L_t^{p_H} L^m_{\omega}} + \lambda^{-2\varepsilon} \|g\|_{L_t^q \mathcal{C}_x^{\alpha}}^{\frac{1}{1-\mu}} \lambda^{-1 + \frac{3 \varepsilon}{1-\mu}- 6 \varepsilon} \\
            & \le  \lambda^{-2\varepsilon} \| X- \widetilde{Y}\|_{L_t^{p_H} L^m_{\omega}} + \lambda^{-1 - 2 \varepsilon} \|g\|_{L_t^q \mathcal{C}_x^{\alpha}}^{\frac{1}{1-\mu}} ,
        \end{split}
    \end{equation*}
    where we used the fact that $0 < \mu < \frac{1}{2}$. Then, as in \cite[p.35]{butkovskyMytnik}, we bound $[\varphi]_{\mathcal{C}^{H,b,\alpha,q}_t L^m_{\omega}([0,1])}$ by applying Lemma \ref{lemma3.8General} with $\beta = \alpha$, $\rho = 0$ and $Z = X$. Since $X \in \mathcal{V}(b, \alpha, H,q)$, we get
    \begin{equation} \label{CaseHStep2MajorationPhi}
       [\varphi]_{\mathcal{C}^{H,b,\alpha,q}_t L^m_{\omega}([0,1])} \le [\varphi]_{\mathcal{C}^{\left(\frac{1}{q'} + \alpha H\right),b,\alpha,q}_t L^m_\omega([0,1])}\le C \left(1+ \| b \|_{L_t^q \mathcal{C}_x^\alpha} \right)^{q-1},
    \end{equation}
    since $\alpha > 1-\frac{1}{q'H}$ implies $H < \frac{1}{q'} + \alpha H$. To bound $[\widetilde{\psi}]_{\mathcal{C}^{H,g,\alpha,q}_t L^m_{\omega}([0,1])}$, notice that $[\widetilde{\psi}]_{\mathcal{C}^{H,g,\alpha,q}_t L^m_{\omega}([0,1])} < \infty$ by Lemma \ref{timeInhoPsiTildeFiniteLemma}. So we apply Lemma \ref{lemma3.8General} with $\beta = \alpha$, $\rho = \lambda ( X - \widetilde{Y})$ and $Z = \widetilde{Y}$ and get
    \begin{equation} \label{CaseHStep2MajorationPsiTilde}
        [\widetilde{\psi}]_{\mathcal{C}^{H,g,\alpha,q}_t L^m_{\omega}([0,1])} \le [\widetilde{\psi}]_{\mathcal{C}^{\left(\frac{1}{q'} + \alpha H\right),g,\alpha,q}_t L^m_\omega([0,1])} \le C\left(1 + \| g\|_{L^q_t \mathcal{C}_x^{\alpha}} \right)^{q-1} \left(1 + \lambda \| X-\widetilde{Y}\|_{L_t^{p_H} L^m_{\omega}}\right).
    \end{equation}
    We deduce, using conditions (\ref{lemma4.4ConditionEpsilon1}) and (\ref{lemma4.4ConditionEpsilon4}) that
    \begin{equation} \label{CaseHInequalityI1}
        \begin{split}
            \left\lVert  I_1 \right\rVert_{L^{p_H}_t L^m_{\omega}}  & \le C \lambda^{H-1} |x-y| +C \| g\|_{L_t^q \mathcal{C}_x^{\alpha}}^{\frac{1}{1-\mu}} \lambda^{-1-2 \varepsilon} + C  \| X- \widetilde{Y}\|_{L_t^{p_H} L^m_{\omega}} \lambda^{-2 \varepsilon}  \\ 
            &  \qquad + C \| g\|_{L_t^q \mathcal{C}_x^{\alpha}}  \| b\|_{L_t^q \mathcal{C}_x^{\alpha}} \left(1+\| b\|_{L_t^q \mathcal{C}_x^{\alpha}}\right)^{q-1}  \lambda^{-1 - 2 \varepsilon  }
             \\ &  \qquad + C \| g\|_{L_t^q \mathcal{C}_x^{\alpha}}^2 \left(1+\| g\|_{L_t^q \mathcal{C}_x^{\alpha}}\right)^{q-1} \left(1 + \lambda \| X-\widetilde{Y}\|_{L_t^{p_H} L^m_{\omega}}\right) \lambda^{-1 - 2 \varepsilon   } \\ 
             &  \qquad + C \|g \|_{L_t^q \mathcal{C}_x^{\alpha}} \lambda^{-2 \varepsilon} \  \|X-\widetilde{Y}\|_{L_t^{p_H} L^m_{\omega}} \\
             & \qquad  + C \|b-g\|_{L_t^q \mathcal{C}_x^{\alpha-\varepsilon}} \\\
             & \qquad + C \|b-g\|_{L_t^q \mathcal{C}_x^{\alpha-\varepsilon}} \|b\|_{L_t^q \mathcal{C}_x^{\alpha}} \lambda^{-1-2\varepsilon} \left(1+\| b\|_{L_t^q \mathcal{C}_x^{\alpha}}\right)^{q-1}  \\
             & \le C \Theta \lambda^{- 2\varepsilon} \|X-\widetilde{Y}\|_{L_t^{p_H} L^m_{\omega}} + C \Theta \lambda^{-1-2\varepsilon} +  C \|b-g\|_{L_t^q \mathcal{C}_x^{\alpha-\varepsilon}} + C |x-y|,
        \end{split}
    \end{equation}
    where $\Theta := \left(1 +  \|b \|_{L_t^q \mathcal{C}_x^{\alpha}}^3 +  \|g \|_{L_t^q \mathcal{C}_x^{\alpha}}^3 \right)^{q-1}$ and using conditions (\ref{lemma4.4ConditionEpsilon1}) and (\ref{lemma4.4ConditionEpsilon4}).

    Next we move to $I_{2,n}$. Apply Corollary \ref{CorollaryI2} with still $\tau = H$ and $\alpha' = \alpha - \varepsilon$ which verify condition (\ref{PropositionI2Assumption1}) and (\ref{PropositionI2Assumption2}) since (\ref{lemma4.4ConditionEpsilon3}) and (\ref{lemma4.4ConditionEpsilon4}) hold. For any $n \in \mathbb{N}$,
    \begin{equation*}
        \begin{split}
            \left\lVert  I_{2,n} \right\rVert_{L^{p_H}_t L^m_{\omega}}  & \le C \| b^n - g\|_{L_t^q \mathcal{C}_x^{\alpha - \varepsilon}} \lambda^{-1-\alpha H + \varepsilon} 
             \\ &  \qquad + C  \|b^n - g\|_{L_t^q \mathcal{C}_x^{\alpha - \varepsilon}} \| b\|_{L_t^q \mathcal{C}_x^{\alpha}} [\varphi]_{\mathcal{C}^{H,b,\alpha,q}_t L^m_{\omega}([0,1])}  \lambda^{-1 - \frac{1}{q'}-(\alpha-1) H +\varepsilon }.
        \end{split}
    \end{equation*}
    Now by (\ref{CaseHStep2MajorationPhi}) and using condition (\ref{lemma4.4ConditionEpsilon4}), we deduce
    \begin{equation} \label{CaseHInequalityI2}
        \left\lVert  I_{2,n} \right\rVert_{L^{p_H}_t L^m_{\omega}}  \le C \| b_n - g\|_{L_t^q \mathcal{C}_x^{\alpha - \varepsilon}} + C  \left(\|b_n\|_{L_t^q \mathcal{C}_x^{\alpha}} + \|g\|_{L_t^q \mathcal{C}_x^{\alpha}} \right)  \left(1+ \| b \|_{L_t^q \mathcal{C}_x^\alpha} \right)^{q-1} \| b\|_{L_t^q \mathcal{C}_x^{\alpha}}   \lambda^{-1 - 2 \varepsilon  } .
    \end{equation}
    Then, since $\|b^n\|_{L_t^q \mathcal{C}_x^{\alpha}} \le \|b\|_{L_t^q \mathcal{C}_x^{\alpha}}$ by Lemma \ref{SpaceOnlyGaussianRegProp}, taking inequalities (\ref{CaseHInequalityI1}) and (\ref{CaseHInequalityI2}) together, we get
    \begin{equation} \label{lemma4.4ConclusionStep2}
        \|X-\widetilde{Y}\|_{L_t^{p_H} L^m_{\omega}}   \le C \Theta \lambda^{-2\varepsilon} \| X- \widetilde{Y}\|_{L_t^{p_H} L^m_{\omega}}  + C \Theta \lambda^{-1-2\varepsilon} + C \| b -g\|_{L_t^q \mathcal{C}_x^{\alpha-\varepsilon}} + C \lambda^{\varepsilon} |x-y|.
    \end{equation}

    \textit{In the case $q > \frac{2}{1-H}$}: we have $\min \left(\frac{1}{{p_H}}, \frac{2}{q} \right) = \frac{2}{q}$ and we take $\tau = \frac{1+H}{2} - \frac{1}{q}$. We use condition (\ref{lemma4.4ConditionEpsilon3}) instead of condition (\ref{lemma4.4ConditionEpsilon4}) and therefore inequality (\ref{lemma4.4ConclusionStep2}) also holds in that case too with $\Theta := \left(1 +  \|b \|_{L_t^q \mathcal{C}_x^{\alpha}}^3 +  \|g \|_{L_t^q \mathcal{C}_x^{\alpha}}^3 \right)^{\zeta(H,q)}$.\\

    \textbf{Step 3: closing the $L^{p_H}_t L^m_{\omega}$ estimate.} Choose now $\lambda \ge 1$ such that
    \begin{equation*}
        C \Theta \lambda^{- \varepsilon /2 } \le \frac{1}{2}.
    \end{equation*}
    We deduce
    \begin{equation*}
        \|X-\widetilde{Y}\|_{L_t^{p_H} L^m_{\omega}}  \le \frac{1}{2} \| X- \widetilde{Y}\|_{L_t^{p_H} L^m_{\omega}}  +  \lambda^{-1-\frac{3}{2}\varepsilon} + C \| b -g\|_{L_t^q \mathcal{C}_x^{\alpha-\varepsilon}} + C \lambda^{\varepsilon} |x-y|
    \end{equation*}
    and since $\|X-\widetilde{Y}\|_{L_t^{p_H} L^m_{\omega}} < \infty$, we get by absorption
    \begin{equation*}
        \|X-\widetilde{Y}\|_{L_t^{p_H} L^m_{\omega}} \le C \lambda^{-1-\frac{3}{2}\varepsilon} + C \lambda^{\varepsilon} \left( \| b -g\|_{L_t^q \mathcal{C}_x^{\alpha-\varepsilon}} + |x-y| \right).
    \end{equation*}
\end{proof}

\begin{proof} [Proof of Lemma \ref{lemma4.1}] Take $\varepsilon \in (0,H/2)$ such that conditions (\ref{lemma4.4ConditionEpsilon1}), (\ref{lemma4.4ConditionEpsilon3}) and (\ref{lemma4.4ConditionEpsilon4}) hold. Let $m \ge \frac{2}{\varepsilon}$.

\textbf{Step 1: a deterministic interpolation inequality.} Let us first prove the following deterministic interpolation inequality: \textit{for any real numbers $\gamma, p > 0$ and any $\gamma$-Hölder function $z : [0,1] \longrightarrow \mathbb{R}^d$,}
\begin{equation} \label{lemma4.1DeterministicInterpIneq}
    \| z \|_{\mathcal{C}([0,1])} \le 2 \|z\|_{L^p(0,1)}^{\frac{\gamma p }{1 + \gamma p}} \left( \|z\|_{L^p(0,1)} + [z]_{\mathcal{C}^{\gamma}} \right)^{\frac{1}{1+\gamma p}}.
\end{equation}
Assume $\|z\|_{L^p(0,1)} > 0$, otherwise (\ref{lemma4.1DeterministicInterpIneq}) is obvious by continuity. Fix $t \in [0,1]$ and $r \in (0,1]$. Choose an interval $I_{t,r} \subset [0,1]$ of length $r$ containing $t$. There exists $s \in I_{t,r}$ such that $|z_s| \le r^{-1/p} \|z\|_{L^p(0,1)}$ for otherwise $\int_{I_{t,r}}|z_s|^pds > \|z\|_{L^p(0,1)}^p$. Hence, since $|t-s| \le r$, we get
\begin{equation} \label{lemma4.1InterpolationNormsfProofEquationx}
    |z_t| \le |z_s| + |z_t-z_s|  \le \|z\|_{L^p(0,1)} r^{-1/p} + [z]_{\mathcal{C}^{\gamma}} r^{\gamma}.
\end{equation}
Evaluating with $r = \left( \frac{\|z\|_{L^p(0,1)}}{\|z\|_{L^p(0,1)}+[z]_{\mathcal{C}^{\gamma}}} \right)^{\frac{p}{1+\gamma p}}$ and taking the supremum in $t \in [0,1]$ yields (\ref{lemma4.1DeterministicInterpIneq}).

\textbf{Step 2: a pathwise supremum estimate.} Now we prove an estimate for $\| \|X-\widetilde{Y}\|_{\mathcal{C}_t^0} \|_{L_m(\Omega)}$. Applying inequality (\ref{lemma4.1DeterministicInterpIneq}) with $z = X-\widetilde{Y}$, $p=p_H$, $\gamma = \varepsilon$ and taking the $L_m-$norm yields
\begin{equation} \label{lemma4.1PathwiseEstimate1}
    \Big\| \|X-\widetilde{Y}\|_{\mathcal{C}_t^0} \Big\|_{L_m(\Omega)} \le 2 \Big\| \|X-\widetilde{Y}\|_{L^{p_H}(0,1)} \Big\|_{L_m(\Omega)}^{\frac{\varepsilon p_H }{1 + \varepsilon p_H}} \Big\| \left( \Big\| \|X-\widetilde{Y}\|_{L^{p_H}(0,1)} \Big\|_{L_m(\Omega)} + \Big\|[X-\widetilde{Y}]_{\mathcal{C}^{\varepsilon}}\Big\|_{L_m(\Omega)} \right) ^{\frac{1}{1+\varepsilon {p_H}}},
\end{equation}
where we used Hölder's inequality. Since $m \ge p_H$, Minkowski's integral inequality yields
\begin{equation*}
    \Big\| \|X-\widetilde{Y}\|_{L^{p_H}_t(0,1)} \Big\|_{L_m(\Omega)} \le \|X-\widetilde{Y}\|_{L_t^{p_H} L^m_{\omega}}.
\end{equation*}
Moreover, in the case $2 < q < \frac{2}{1-H}$, we see that (\ref{CaseHStep2MajorationPhi}) and (\ref{CaseHStep2MajorationPsiTilde}) hold, hence for any $(s,t) \in \Delta_{[0,1]}$,
\begin{equation} \label{lemma4.1ProofBoundSemiNorm}
    \begin{split}
        \| (X_t-\widetilde{Y}_t) - (X_s-\widetilde{Y}_s)\|_{L_m(\Omega)} & \le \|\varphi_t - \varphi_s \|_{L_m(\Omega)} + \|\psi_t - \psi_s \|_{L_m(\Omega)} \\
        & \le C \Theta \left(1 + \lambda \| X-\widetilde{Y}\|_{L_t^{p_H} L^m_{\omega}}\right)  (t-s)^{H},
    \end{split}
\end{equation}
where $\Theta := \left(1 +  \|b \|_{L_t^q \mathcal{C}_x^{\alpha}}^3 +  \|g \|_{L_t^q \mathcal{C}_x^{\alpha}}^3 \right)^{q-1}$. In the case $q > \frac{2}{1-H}$, we reason in a similar way and inequality (\ref{lemma4.1ProofBoundSemiNorm}) still holds $\Theta := \left(1 +  \|b \|_{L_t^q \mathcal{C}_x^{\alpha}}^3 +  \|g \|_{L_t^q \mathcal{C}_x^{\alpha}}^3 \right)^{\zeta(H,q)}$. In both cases, since $2\varepsilon < H$, we have
\begin{equation*}
    \begin{split}
        [X-\widetilde{Y}]_{\mathcal{C}^{2\varepsilon} L_m([0,1])} & \le C \Theta \left(1 + \lambda \| X-\widetilde{Y}\|_{L_t^{p_H} L^m_{\omega}}\right).
    \end{split}
\end{equation*}
Then, similarly to \cite[p.36]{butkovskyMytnik}, since $0 < \varepsilon < 2\varepsilon-\frac{1}{m}$ and since the processes $X$ and $\widetilde{Y}$ are continuous, we derive applying Kolmogorov's continuity theorem that
\begin{equation} \label{lemma4.1HolderEstimate}
    \begin{split}
        \Big\|[X-\widetilde{Y}]_{\mathcal{C}^{\varepsilon}}\Big\|_{L_m(\Omega)} & \le C \Theta \left(1 + \lambda \| X-\widetilde{Y}\|_{L_t^{p_H} L^m_{\omega}}\right) .
    \end{split}
\end{equation}
So evaluating (\ref{lemma4.1HolderEstimate}) inside (\ref{lemma4.1PathwiseEstimate1}) yields
\begin{equation} \label{lemma4.1FinalPathwiseEstimate}
     \Big\| \|X-\widetilde{Y}\|_{\mathcal{C}_t^0} \Big\|_{L_m(\Omega)} \le C \Theta \| X-\widetilde{Y}\|_{L_t^{p_H} L^m_{\omega}}^{\frac{\varepsilon p_H }{1 + \varepsilon p_H}} \left(1 + \lambda \| X-\widetilde{Y}\|_{L_t^{p_H} L^m_{\omega}} \right) ^{\frac{1}{1+ \varepsilon {p_H}}}.
\end{equation}

\textbf{Step 3: choice of the coupling parameter.}
Let $C_0 = C_0(\varepsilon)$ be as in Lemma \ref{lemma4.4}. Take now
$$\lambda := \begin{cases}
        (\| b-g \|_{L_t^q \mathcal{C}_x^{\alpha-\varepsilon}} + |x-y|)^{-1/4} + C_0 \left( 1+  \| b\|_{L_t^q \mathcal{C}_x^{\alpha}}^{\frac{6}{\epsilon}} + \| g\|_{L_t^q \mathcal{C}_x^{\alpha}}^{\frac{6}{\epsilon}} \right)^{\zeta(H,q)} \ \text{if $q > \frac{2}{1-H}$} \\
        (\| b-g \|_{L_t^q \mathcal{C}_x^{\alpha-\varepsilon}} + |x-y|)^{-1/4} + C_0  \left( 1+  \| b\|_{L_t^q \mathcal{C}_x^{\alpha}}^{\frac{6}{\epsilon}} + \| g\|_{L_t^q \mathcal{C}_x^{\alpha}}^{\frac{6}{\epsilon}} \right)^{q-1} \ \text{if $q \le \frac{2}{1-H}$},
    \end{cases}$$
so that $\lambda$ satisfies (\ref{lemma4.4conditionLambda}). We get
\begin{equation} \label{lemma4.1LpHLmEstimate}
    \| X- \widetilde{Y}\|_{L_t^{p_H} L^m_{\omega}} \le C \lambda^{-1-\varepsilon/2} + C \lambda^{\varepsilon} (\| b-g \|_{L_t^q \mathcal{C}_x^{\alpha-\varepsilon}} + |x-y|).
\end{equation}

\textbf{Step 4: Wasserstein distance estimate.}
We have
\begin{equation} \label{lemma4.1FirstEquation}
    \begin{split}
        W_{\|\cdot \| \wedge 1} (\Law_{\mathbb{P}}(X, B^H),\Law_{\mathbb{P}}(\widetilde{Y}, \widetilde{B}^H)) & \le \| \|X-\widetilde{Y}\|_{\mathcal{C}_t^0} \|_{L_1(\Omega)} + \| \|B^H-\widetilde{B}^H\|_{\mathcal{C}_t^0} \|_{L_1(\Omega)} \\
        & \le \| \|X-\widetilde{Y}\|_{\mathcal{C}_t^0} \|_{L_m(\Omega)} + \| \|B^H-\widetilde{B}^H\|_{\mathcal{C}_t^0} \|_{L_m(\Omega)}.
    \end{split}
\end{equation}
Since $m \ge 2$, Minkowski's inequality yields
\begin{equation*}
    \| \|B^H-\widetilde{B}^H\|_{\mathcal{C}_t^0} \|_{L_m(\Omega)} =  \lambda \left \lVert \sup_{t \in [0,1]} \int_0^t (X_r - \widetilde{Y}_r)dr \right \rVert_{L_m(\Omega)} \le \lambda \| X - \widetilde{Y}\|_{L_t^{p_H} L^m_{\omega}}.
\end{equation*}
Moreover, by Lemma \ref{lemma4.3}, we have
\begin{equation*}
    d_{TV}(\Law_{\mathbb{P}}(Y,B^H), \Law_{\mathbb{P}}(\widetilde{Y},\widetilde{B}^H)) \le C \lambda \| \| X-\widetilde{Y}\|_{L_t^{p_H}} \|_{L_2(\Omega)} \le C \lambda \| X - \widetilde{Y}\|_{L_t^{p_H} L^m_{\omega}}.
\end{equation*}
Hence using estimate (\ref{lemma4.1FinalPathwiseEstimate}) we deduce that in the case $2 < q < \frac{2}{1-H}$
\begin{equation*}
    \begin{split}
        & W_{\|\cdot \| \wedge 1} (\Law_{\mathbb{P}}(X, B^H),\Law_{\mathbb{P}}(Y, B^H)) \\
        & \qquad \qquad \le W_{\|\cdot \| \wedge 1} (\Law_{\mathbb{P}}(X, B^H),\Law_{\mathbb{P}}(\widetilde{Y}, \widetilde{B}^H)) + d_{TV} (\Law_{\mathbb{P}}(Y, B^H),\Law_{\mathbb{P}}(\widetilde{Y}, \widetilde{B}^H)) \\
        & \qquad \qquad\le C \Theta \lambda^{-\varepsilon/2} + C \Theta \lambda^{2} \left( \|b-g\|_{L_t^q \mathcal{C}_x^{\alpha-\varepsilon}} + |x-y| \right) \\
        & \qquad \qquad \le C \Theta \left(\| b-g \|_{L_t^q \mathcal{C}_x^{\alpha-\varepsilon}} + |x-y| \right)^{\frac{\varepsilon}{8}} \\
        & \qquad \qquad \qquad + C \Theta (\| b-g \|_{L_t^q \mathcal{C}_x^{\alpha-\varepsilon}} + |x-y|)^{\frac{1}{2}} \\
        & \qquad \qquad \qquad + 2 C C_0^2 \Theta \left( 1+  \| b\|_{L_t^q \mathcal{C}_x^{\alpha}}^{\frac{12}{\epsilon}} + \| g\|_{L_t^q \mathcal{C}_x^{\alpha}}^{\frac{12}{\epsilon}} \right)^{q-1} (\| b-g \|_{L_t^q \mathcal{C}_x^{\alpha-\varepsilon}} + |x-y|).
    \end{split}
\end{equation*}
That implies (\ref{lemma4.1result}). The case $q > \frac{2}{1-H}$ is analogous.
\end{proof}

This Lemma \ref{lemma4.1} allows us to prove the main theorem for weak uniqueness, Theorem \ref{theorem2.9}.

\begin{proof} [Proof of Theorem \ref{theorem2.9}]
    The proof adapts the same strategy as the case $\alpha < 0$ of the proof of Theorem \ref{HBIGFracPushTheorem} in Subsection \ref{subsectionHBIGMainThmProof}. Take $(b^n)_n$ a regular sequence converging to $b$ in $L^q_t \mathcal{C}_x^{\alpha-}$, apply Lemma \ref{lemma4.1} with $g = b^n$ and conclude with similar arguments.
\end{proof}

\appendix 
\section{Appendix} \label{sectionAppendix}

\begin{proof}[Proof of Lemma \ref{HBIGLemmaPushedEq}]
    The proof is analogous to the proof of \cite[Lemma 3.9]{butkovskyMytnik}. Denote $R_t := {
    \lambda (I_{0^+}^{H+1/2}X)_t + B^H_t}$ so that equation (\ref{HBIGPushedEqWellPosed}) can be rewritten
    \begin{equation} \label{HBIGLemmaPushedEqIntermEq}
        \widetilde{Y}_t = y + \int_0^t \left( g(\widetilde{Y}_r)- \frac{\lambda}{\Gamma(H+1/2)}(t-r)^{H-1/2}\widetilde{Y_r} \right) dr + R_t.
    \end{equation}
    Introducing the Picard iteration $\xi^0_t :=y$ and 
    $$\xi^{n+1}_t := y + \int_0^t \left( g(\xi^{n}_r + R_r)- \frac{\lambda}{\Gamma(H+1/2)}(t-r)^{H-1/2}(\xi^{n}_r +R_r) \right) dr, \qquad \forall n \in \mathbb{Z}_+$$
    we have
    \begin{equation} \label{HBIGLemmaPushedEqIntermEq2}
        \forall t \in [0,1], \qquad \|\xi^{n+1}_t - \xi^{n}_t\|_{L_m(\Omega)} \le \int_0^t \left([g]_{\Lip} + \frac{\lambda}{\Gamma(H+1/2)} \right) \|\xi^{n}_r - \xi^{n-1}_r\|_{L_m(\Omega)} dr,
    \end{equation}
    which yields
    \begin{equation*}
        \forall t \in [0,1], \qquad\|\xi^{n+1}_t - \xi^{n}_t\|_{L_m(\Omega)} \le \frac{ t^n\left([g]_{\Lip} + \frac{\lambda}{\Gamma(H+1/2)} \right)^n}{n!}\|\xi^{1} - \xi^{0}\|_{\mathcal{C}^0_t L^m_{\omega}([0,1])}.
    \end{equation*}
    We deduce that $(\xi^n)_n$ converges as $n \xrightarrow[]{} \infty$ to an adapted continuous process $\xi$ such that $\widetilde{Y} := \xi + R$ solves (\ref{HBIGLemmaPushedEqIntermEq}). An inequality similar to (\ref{HBIGLemmaPushedEqIntermEq2}) gives uniqueness and a classical argument gives the regularity $[\widetilde{Y}-B^H]_{\mathcal{C}^1_tL^m_{\omega}([0,1])} < \infty$.
\end{proof}

\begin{proof}[Proof of Proposition \ref{PropositionStochasticSewingLemma}]
    The exponents in (\ref{ssLemmaCondition1}) and (\ref{ssLemmaCondition2}) can be absorbed into new controls. Fix
    \begin{equation*}
        0 < \theta_1 < \min \Big \{ \eta_1 + \frac{1}{q_1} - \frac{1}{2}, \eta_1 \Big \}, \qquad 0 < \theta_2 < \min \Big \{ \eta_2 + \frac{1}{q_1} + \frac{1}{q_2} - 1, \eta_2 \Big \},
    \end{equation*}
    and define
    \begin{equation*}
        \begin{split}
            W_1(s,t) & := w_1(s,t)^{2/q_1}(t-s)^{2(\eta_1-\theta_1)}, \\
            W_2(s,t) & := w_1(s,t)^{1/q_1}w_2(s,t)^{1/q_2}(t-s)^{\eta_2-\theta_2}.
        \end{split}
    \end{equation*}
    They are controls as product of nonnegative controls raised to powers with sum at least one (use the generalised Hölder's inequality). The hypothesis becomes
    \begin{equation*}
        \begin{split}
            & \| A_{s,t}\|_{L_m(\Omega)} \le \Gamma_1 W_1(s,t)^{1/2} (t-s)^{\theta_1}, \\
            & \| \mathbb{E}^s\delta A_{s,u,t}\|_{L_m(\Omega)} \le \Gamma_2 W_2(s,t) (t-s)^{\theta_{2}}.
        \end{split}
    \end{equation*}
    This is precisely the conditions for \cite[Lemma 2.5]{GaleatiGerencser_2025}, hence (\ref{ssLemmaConclusion}).
\end{proof}

\begin{proof}[Proof of Proposition \ref{Proposition3.5}]
    Notice that no continuity with respect to time is assumed here. We proceed in the same way as in \cite[proof of Proposition 3.5]{butkovskyMytnik} but taking into account the time variable. For simplicity, write for this proof $Z_r := f_r(B^H_r + \varphi_r)$.

    Since $f$ is jointly measurable and $(t,\omega) \mapsto B_t^H(\omega) + \varphi_r(\omega)$ is jointly measurable, the process $Z$ is also jointly measurable. Since $B^H$ and $\varphi$ are both adapted to the filtration $(\mathcal{F}_t)$, $Z$ is adapted. Moreover, notice that
    \begin{equation*}
        |Z_r| \le \|f_r\|_{L^{\infty}} \le \|f_r\|_{\mathcal{C}^{\varepsilon}},
    \end{equation*}
    so all integrals below are well-defined. Fix $N \in \mathbb{N}$, $(s,t) \in \Delta_{[0,T]}$. Denote the approximation error
    \begin{equation*}
        Err_N := \int_s^t  w_r f_r(B^H_r + \varphi_r)dr - \sum_{i=0}^{k(N)-1} \int_{t_i^N}^{t_{i+1}^N}w_{r} \mathbb{E}^{t_i^N}[f_r(B^H_r + \varphi_{t_i^N})]dr.
    \end{equation*}
    Then, splitting the approximation error as in \cite{butkovskyMytnik} gives
    \begin{align*}
        \mathbb{E}|Err_N| &  \le \mathbb{E} \left| \sum_{i=0}^{k(N)-1} \int_{t_i^N}^{t_{i+1}^N} w_{r} \left(Z_r- \mathbb{E}^{t_i^N}Z_r \right) dr \right| +   \sum_{i=0}^{k(N)-1} \int_{t_i^N}^{t_{i+1}^N} w_{r} \mathbb{E}\left|f_r(B^H_r+\varphi_r)- f_r(B^H_r + \varphi_{t_i^N}) \right| dr \\
        & := \mathbb{E} \left| \sum_{i=0}^{k(N)-1} I_{1,i}\right| + \sum_{i=0}^{k(N)-1} I_{2,i}.
    \end{align*}
     Since $Z$ is adapted and jointly measurable, $(I_{1,i})$ is a martingale difference with respect to the filtration $(\mathcal{G}_i) := (\mathcal{F}_{t_{i+1}^N})$. In particular, $I_{1,i}$ and $I_{1,j}$ are orthogonal in $L^2$ for $i\ne j$. By Cauchy-Schwarz inequality in the time variable, we have
     \begin{equation*}
        \begin{split}
            \mathbb{E}[|I_{1,i}|^2] & \le (t^N_{i+1}-t_i^N) \int_{t_i^N}^{t_{i+1}^N} |w_r|^2 \mathbb{E}[|Z_r - \mathbb{E}[Z_r | \mathcal{F}_{t_i^N}]|^2] dr \\
            & \le 4 \|w\|_{\mathcal{C}([s,t])}^2  |\Pi_N| \int_{t_i^N}^{t_{i+1}^N}\|f_r\|_{L^{\infty}}^2 dr.
        \end{split}
     \end{equation*}
     Therefore,
     \begin{equation*}
         \mathbb{E} \left| \sum_{i=0}^{k(N)-1} I_{1,i}\right|^2 = \sum_{i=0}^{k(N)-1} \mathbb{E}[|I_{1,i}|^2] \le 4 \|w\|_{\mathcal{C}([s,t])}^2 |\Pi_N| \int_s^t \|f_r\|_{L^{\infty}}^2 dr.
     \end{equation*}
     Since $q > 2$, the inclusion $L^q(s,t) \subseteq L^2(s,t)$ yields
     \begin{equation*}
         \mathbb{E} \left| \sum_{i=0}^{k(N)-1} I_{1,i}\right| \le \left \lVert \mathbb{E} \sum_{i=0}^{k(N)-1} I_{1,i} \right \rVert_{L_2(\Omega)} \le 2 \|w\|_{\mathcal{C}([s,t])} |\Pi_N|^{1/2} \|f\|_{L^2([s,t],L^{\infty}) } \xrightarrow[N \longrightarrow \infty]{} 0.
     \end{equation*}
    For the second term, we have by conditional Jensen's inequality
    \begin{equation*} 
        I_{2,i} \le \|w\|_{\mathcal{C}([s,t])} \int_{t_i^N}^{t_{i+1}^N} \| f_r\|_{\mathcal{C}^{\varepsilon}} \mathbb{E}[| \varphi_r - \varphi_{t_i^N} |^{\varepsilon}] dr,\\
    \end{equation*}
    then by concavity of $x \mapsto x^{\varepsilon}$,
    \begin{equation*}
        \mathbb{E}[| \varphi_r - \varphi_{t_i^N} |^{\varepsilon}] \le \mathbb{E}[| \varphi_r - \varphi_{t_i^N} |]^{\varepsilon} \le [\varphi]_{C^{\varepsilon}_tL^1_{\omega}([s,t])}^{\varepsilon} (r-t^N_i)^{\varepsilon^2}.
    \end{equation*}
    Consequently
    \begin{equation*}
        \begin{split}
            \sum_{i=0}^{k(N)-1} I_{2,i} & \le \|w\|_{\mathcal{C}([s,t])}  [\varphi]_{\mathcal{C}^{\varepsilon}_tL^1_{\omega}([s,t])}^{\varepsilon}  |\Pi_N|^{\varepsilon^2} \int_s^t \|f_r\|_{\mathcal{C}^{\varepsilon}} dr \\
            & \le \|w\|_{\mathcal{C}([s,t])}  [\varphi]_{\mathcal{C}^{\varepsilon}_tL^1_{\omega}([s,t])}^{\varepsilon}  |\Pi_N|^{\varepsilon^2}  \|f\|_{L^q([0,T], \mathcal{C}^{\varepsilon})} \xrightarrow[N \longrightarrow \infty]{} 0.
        \end{split}
    \end{equation*}    
\end{proof}

\begin{proof}[Proof of Lemma \ref{lemma4.2}]
    \textbf{Step 1: existence by Picard iteration.} \\
    Proving the existence of a solution is very similar to \cite[p.51]{butkovskyMytnik}. Introduce
    \begin{equation*}
        h_t(x) := g_t(x) - \lambda x, \qquad R_t := \lambda \int_0^t  X_r  dr + B^H_t.
    \end{equation*}
    Notice that $[h]_{L_t^q \Lip_x} := \left( \int_0^1 [h_r]_{\Lip}^q dr \right)^{1/q} < \infty$ and
    \begin{equation*}
        \|R\|_{\mathcal{C}^0_t L^m_{\omega}([0,1])} \le (1 + \lambda) \|B^H\|_{\mathcal{C}^0_t L^m_{\omega}([0,1])} + \lambda \|X-B^H\|_{\mathcal{C}^0_t L^m_{\omega}([0,1])} < \infty.
    \end{equation*}
    Introduce the Picard iteration $\xi^{(0)}_t = y$ and for $n \in \mathbb{Z}_+$,
    \begin{equation*}
        \xi^{(n+1)}_t := y +  \int_0^t h_r \left(\xi^{(n)}_r+R_r \right)dr, \quad t \in [0,1].
    \end{equation*}
    Noticing that for any $n \in \mathbb{N}$,
    \begin{equation*}
        \| \xi^{(n+1)}_t - \xi^{(n)}_t \|_{L_m(\Omega)} \le \int_0^t [h_r]_{\Lip} \| \xi_r^{(n)} - \xi_r^{(n-1)} \|_{L_m(\Omega)}dr,
    \end{equation*}
    we have by induction
    \begin{equation*}
        \| \xi^{(n+1)}_t - \xi^{(n)}_t \|_{L_m(\Omega)} \le \frac{\left( \int_0^t [h_r]_{\Lip} dr\right)^n}{n!} \| \xi^{(1)} - \xi^{(0)} \|_{\mathcal{C}^0_t L^m_{\omega}([0,1])}.
    \end{equation*}
    In particular,
    \begin{equation} \label{Lemma4.2ProofPicardInduction}
        \| \xi^{(n+1)} - \xi^{(n)} \|_{\mathcal{C}^0_t L^m_{\omega}([0,1])} \le \frac{[h]_{L_t^q \Lip_x}^n}{n!} \| \xi^{(1)} - \xi^{(0)} \|_{\mathcal{C}^0_t L^m_{\omega}([0,1])},
    \end{equation}
    so that the Picard iteration converges to a limit $\xi$ in $\mathcal{C}^0_t L^m_{\omega}$. Then
    \begin{equation*}
        \begin{split}
            \left \lVert \int_0^t h_r \left(\xi^{(n)}_r+R_r \right)dr - \int_0^t h_r \left(\xi_r+R_r \right)dr \right \rVert_{L_m(\Omega)} & \le \int_0^t [h_r]_{\Lip} \|\xi^{(n)}_r-\xi_r \|_{L_m(\Omega)} dr \\
            & \le \|\xi^{(n)} - \xi \|_{\mathcal{C}^0_t L^m_{\omega}([0,1])} [h]_{L_t^q \Lip_x} \xrightarrow[n \longrightarrow \infty]{} 0
        \end{split}
    \end{equation*}
    and we deduce that $\xi + R$ is solution of (\ref{SDEcoupling}). Moreover, $\widetilde{Z} := \xi + R$ is $(\mathcal{F}_t)$-adapted as a $L_m(\Omega)$ limit of $(\mathcal{F}_t)$-adapted processes.\\

    \textbf{Step 2: bound for the drift component.}\\
    Further, using (\ref{Lemma4.2ProofPicardInduction}), we have
    \begin{align*}
        \|\xi\|_{\mathcal{C}^0_t L^m_{\omega}([0,1])} & \le \| \xi^{(0)}\|_{\mathcal{C}^0_t L^m_{\omega}([0,1])} +\|\xi^{(1)}-\xi^{(0)} \|_{\mathcal{C}^0_t L^m_{\omega}([0,1])} e^{[h]_{L_t^q \Lip_x}} \\
        & \le |y| + \left( \|g\|_{L_t^q \Lip_x} + [h]_{L_t^q \Lip_x} |y| + [h]_{L_t^q \Lip_x} \| R\|_{\mathcal{C}^0_t L^m_{\omega}([0,1])}  \right) e^{[h]_{L_t^q \Lip_x}},
    \end{align*}
    so that $\| \widetilde{Z}-R\|_{\mathcal{C}^0_t L^m_{\omega}([0,1])}   = \| \xi \|_{\mathcal{C}^0_t L^m_{\omega}([0,1])} < \infty $. Moreover, since $R_t = \lambda \int_0^t X_r dr + B^H_t$,
    \begin{equation*}
        \| R- B^H\|_{\mathcal{C}^{0}_t L^m_{\omega}([0,1])} \le \lambda \| X \|_{\mathcal{C}^0_t L^m_{\omega}([0,1])} \le \lambda \| B^H \|_{\mathcal{C}^0_t L^m_{\omega}([0,1])} + \lambda \| X - B^H \|_{\mathcal{C}^0_t L^m_{\omega}([0,1])} < \infty.
    \end{equation*}
    We conclude that
    \begin{equation*}
            \| \widetilde{Z} - B^H \|_{\mathcal{C}^0_t L^m_{\omega}([0,1])} \le \| \widetilde{Z} - R \|_{\mathcal{C}^0_t L^m_{\omega}([0,1])} + \| R - B^H \|_{\mathcal{C}^0_t L^m_{\omega}([0,1])} < \infty.
    \end{equation*}
\end{proof}

\bibliographystyle{alpha}
\bibliography{sample}

\end{document}